\documentclass[11pt,letterpaper]{amsart}

\usepackage{amsmath,amssymb,amsthm,verbatim,csquotes,mathrsfs,stmaryrd}
\usepackage{hyperref}
\usepackage{xcolor}
\usepackage{esint}
\usepackage{mathtools}
\usepackage{graphicx}
\usepackage{float}
\usepackage{caption}
\mathtoolsset{showonlyrefs}

\usepackage{tikz}
\usepackage{microtype}
\SetSymbolFont{stmry}{bold}{U}{stmry}{m}{n}

\newtheorem{theorem}{Theorem}[section]
\newtheorem{lemma}[theorem]{Lemma}
\newtheorem{proposition}[theorem]{Proposition}
\newtheorem{definition}[theorem]{Definition}

\newtheorem{remark}[theorem]{Remark}

\def\om{\omega}

\def\p{\partial}
\def\ep{\epsilon}
\def\de{\delta}
\def\De{\Delta}

\def\S{{\Sigma}}
\def\<{\langle}
\def\>{\rangle}
\def\div{{\rm div}}
\def\na{\nabla}

\def\ona{\bar{\nabla}}

\def\si{\sigma}
\def\Si{\Sigma}

\providecommand{\abs}[1]{\lvert#1\rvert}
\providecommand{\Abs}[1]{\left\lvert#1\right\rvert}
\providecommand{\bigabs}[1]{\bigl\lvert#1\bigr\rvert}

\providecommand{\norm}[1]{\lVert#1\rVert}

\providecommand{\bignorm}[1]{\bigl\lVert#1\bigr\rVert}

\newcommand{\mbB}{\mathbb{B}}

\newcommand{\mbG}{\mathbb{G}}
\newcommand{\mbH}{\mathbb{H}}

\newcommand{\mbR}{\mathbb{R}}
\newcommand{\mbS}{\mathbb{S}}

\newcommand{\mbZ}{\mathbb{Z}}

\newcommand{\mcA}{\mathcal{A}}
\newcommand{\mcB}{\mathcal{B}}
\newcommand{\mcC}{\mathcal{C}}
\newcommand{\mcD}{\mathcal{D}}
\newcommand{\mcE}{\mathcal{E}}
\newcommand{\mcF}{\mathcal{F}}

\newcommand{\mcH}{\mathcal{H}}

\newcommand{\mcV}{\mathcal{V}}

\newcommand{\rd}{{\rm d}}
\newcommand{\rdt}{{\rm dt}}

\newcommand{\ra}{\rightarrow}

\newcommand{\eq}[1]{\begin{equation}\begin{alignedat}{2} #1 \end{alignedat}\end{equation}}
\numberwithin{equation}{section}

\newcommand{\mfv}{\mathbf{v}}
\newcommand{\one}{\mathbf{1}}

\allowdisplaybreaks[1]
\begin{document}

\title[Spherical and Euclidean multi-bubble]{Spherical and Euclidean Multi-Bubble Problems: Critical Case}
\date{\today}

\author[Lu]{Chenghang Lu}\address[C.L]{Math. Inst.\\
Uni. Freiburg\\
Ernst-Zermelo-Str.1\\
79104, Freiburg\\ Germany}
\email{chenghang.lu@math.uni-freiburg.de}
\thanks{C.L is supported by  DFG,  through
IRTG 3132 (Grant No.~545046569).}

\author[Wang]{Guofang Wang}
\address[G.W]
{Math. Inst.\\
Uni. Freiburg\\
Ernst-Zermelo-Str.1\\
79104, Freiburg\\ Germany}
\email{guofang.wang@math.uni-freiburg.de}

\author[Xia]{Chao Xia}
\address[C.X]
{School of Mathematical Sciences\\
Xiamen University\\
361005, Xiamen, P.R. China}
\email{chaoxia@xmu.edu.cn}
\thanks{C.X is supported by NSFC (Grant No. 12271449, 12671069, 12526203, 12526102) and the Natural Science Foundation of Fujian Province of China (Grant No. 2024J011008).}

\author[Zhang]{Xuwen Zhang}
\address[X.Z]{Math. Inst.\\
Uni. Freiburg\\
Ernst-Zermelo-Str.1\\
79104, Freiburg\\ Germany}
\email{xuwen.zhang@math.uni-freiburg.de}

\begin{abstract}
In this paper we prove that for $n\ge2$ and $2\le q\le n+2$, standard $q$-clusters are the unique perimeter minimizers for prescribed volumes on $\mbS^n$ and in $\mbR^n$, up to isometries and sets of measure zero.
This settles the critical case $q=n+2$ of the multi-bubble conjecture in both spaces.
Our proof relies on a sharp first moment inequality for measurable partitions of $\mbS^n$, which we establish using a Steklov eigenvalue estimate derived from a matrix-weighted Reilly formula on the unit ball.

\end{abstract}

\maketitle
\vspace*{-1.8\baselineskip}
\begingroup
\footnotesize
\setlength{\baselineskip}{10.3pt}
\hypersetup{linkcolor=black}
\tableofcontents
\endgroup

\section{Introduction}\label{sec:introduction}

The classical isoperimetric inequality states that balls minimize perimeter among sets of a given volume in $\mbR^n$ and on $\mbS^n$.
The \emph{multi-bubble problem} asks for the least perimeter needed to enclose and separate several prescribed volumes.
Clusters of soap bubbles provide a physical model for this problem.
Almgren \cite{Almgren76} proved the existence and partial regularity of perimeter-minimizing clusters in $\mbR^n$.
Away from the singular set, the interfaces are smooth, and the first variation shows that each has constant mean curvature.
In $\mbR^3$, Taylor \cite{Taylor76} proved that the singularities are precisely those observed by Plateau.
Three sheets meet at angles of $120^\circ$ along curves, and four such curves meet at isolated points.

Let $M=\mbS^n$ or $\mbR^n$, with $n\ge2$.
A $q$-cluster is a partition of $M$ into $q$ chambers of finite perimeter.
In $\mbR^n$, the first $q-1$ chambers are bubbles of finite volume, and the last is the exterior chamber.

The conjectured minimizers are the \emph{standard clusters} described in Definition \ref{def:standard-cluster}.
In $\mbR^3$, familiar examples include the standard double, triple and quadruple bubbles.
Their interfaces are portions of spheres or planes and meet in threes at angles of $120^\circ$.
To construct a standard cluster on $\mbS^n$, take the Voronoi cells of the vertices of a regular $(q-1)$-simplex inscribed in $\mbS^n$ and centered at the origin.
Such a simplex exists precisely when $q\le n+2$.
The M\"obius images of this partition are exactly the standard clusters on $\mbS^n$.
In $\mbR^n$, standard clusters are obtained by stereographic projection of standard clusters on $\mbS^n$, with the pole in the interior of the chamber that becomes the exterior.
For each admissible volume vector, the standard cluster exists and is unique up to isometries and sets of measure zero \cite{MN25,Amilibia01}.
Our main objective is to prove the following conjecture.

\medskip

\noindent\textbf{Multi-bubble conjecture} (see Sullivan \cite[Problem 2]{SM96} for $\mbR^n$ and Milman-Neeman \cite[Section 1]{MN25} for both spaces).
\emph{For $2\le q\le n+2$, standard $q$-clusters are the unique perimeter minimizers for prescribed volumes in $\mbR^n$ and on $\mbS^n$, up to isometries and sets of measure zero.}

\smallskip

The case $q=2$ is the classical isoperimetric problem.
The first case beyond the classical problem is the double bubble conjecture, corresponding to $q=3$.
Foisy-Alfaro-Brock-Hodges-Zimba \cite{FABHZ93} proved it in $\mbR^2$.
In $\mbR^3$, Hass-Schlafly \cite{HS00} gave a computer-assisted proof for two equal volumes.
Following an idea of White, Hutchings \cite[Corollary 2.9]{Hutchings97} proved that every minimizing double bubble is a hypersurface of revolution.
Using this symmetry, Hutchings-Morgan-Ritor\'e-Ros \cite{HMRR02} proved the general case in $\mbR^3$ by ruling out the nonstandard candidates through an instability argument.
Reichardt-Heilmann-Lai-Spielman \cite{RHLS03} extended this method to $\mbR^4$, and Reichardt \cite{Reichardt08} proved the conjecture in every Euclidean dimension.
Masters \cite{Masters97} proved the double bubble conjecture on $\mbS^2$.
Cotton-Freeman \cite{CF02} and Corneli-Hoffman-Holt-Lee-Leger-Moseley-Schoenfeld \cite{CHHLLMS07} obtained partial results on $\mbS^3$ and in $\mbH^3$.

For three or more bubbles, one can no longer rely on rotational symmetry about an axis.
Wichiramala \cite{Wichiramala04} proved the planar triple bubble conjecture.
Lawlor \cite{Lawlor19} gave a different proof that also applies to $\mbS^2$.
For four planar bubbles of the same prescribed area, Paolini-Tamagnini \cite{PT18} determined the topology of minimizers.
Paolini-Tortorelli \cite{PT20} proved that the minimizer has two perpendicular axes of symmetry and is unique up to isometries, relabeling and changes on sets of measure zero.
This problem lies outside the range of the conjecture, since $q=5$ and $n=2$.

\smallskip

After proving the Gaussian multi-bubble conjecture \cite{MN22}, Milman-Neeman \cite{MN25} developed a structure theory for minimizing clusters in $\mbR^n$ and on $\mbS^n$ using stability under conformal variations.
They proved the multi-bubble conjecture in both spaces for $2\le q\le\min\{5,n+1\}$.
For $q=6$ and $n\ge5$, they proved uniqueness of the standard minimizer on $\mbS^n$ and minimality of the standard cluster in $\mbR^n$ \cite{MN23}.
Under a higher-dimensional analogue of Plateau's laws, they obtained the same conclusions throughout the range $2\le q\le n+1$.
For an account of these developments, see Milman's survey \cite{Milman26}.

Milman-Xu \cite{MX25} proved that standard clusters are stable for $n\ge3$ throughout the range $2\le q\le n+2$.
In the \emph{noncritical range} $2\le q\le n+1$, Wang \cite{Wang26a} proved minimality and uniqueness in both spaces.

The \emph{critical case} $q=n+2$ corresponds to $n+1$ bubbles in $\mbR^n$.
To see the geometric distinction, consider the vectors $a_1,\ldots,a_q$ in Definition \ref{def:standard-cluster}.
When $q\le n+1$, they lie in a hyperplane through the origin, and reflection across this hyperplane preserves each Voronoi cell.
This symmetry plays a key role in the arguments of Milman-Neeman \cite{MN25,MN23}.
When $q=n+2$, the vectors span $\mbR^{n+1}$ and no such reflection preserves each cell.

On $\mbS^n$, the equal-volume case follows from the Gaussian multi-bubble theorem \cite{MN22}.
Indeed, passing from the chambers on $\mbS^n$ to the cones over them in Gaussian space $\mbG^{n+1}$ preserves normalized volumes and multiplies perimeter by a constant depending only on $n$ \cite[Section 1.1]{MN25}.
For arbitrary prescribed volumes, the critical case in dimension two was settled by Wichiramala in the plane and by Lawlor in both spaces \cite{Wichiramala04,Lawlor19}.
The next case, $n=3$ and $q=5$, includes the quadruple bubble problem in $\mbR^3$.

We now state our main result.
We write $P_M(\mcE)$ for the perimeter of a cluster $\mcE$ in $M$ and $I_{\ast,M}(\mfv)$ for the perimeter of the standard cluster with volume vector $\mfv$.
The precise definitions are given in Section \ref{sec:preliminaries}.

\begin{theorem}\label{s1:main}
Let $n\ge2$ and $2\le q\le n+2$.
For $M=\mbS^n$ or $\mbR^n$, every $q$-cluster $\mcE$ in $M$ with positive prescribed volumes satisfies
\eq{\label{s1:perimeter-comparison}
P_M(\mcE)\ge I_{\ast,M}(\mfv(\mcE)).
}
Equality holds if and only if $\mcE$ is standard in the sense of Definition \ref{def:standard-cluster}, up to isometries and sets of measure zero.
\end{theorem}

Theorem \ref{s1:main} establishes the multi-bubble conjecture in both spaces for the full range $2\le q\le n+2$.
In particular, the standard quadruple bubble is the unique perimeter minimizer for four prescribed volumes in $\mbR^3$, up to isometries and sets of measure zero.
Figure \ref{fig:critical-clusters} illustrates the critical case in dimensions two and three.
For $q=6$ and $n\ge5$, the theorem also gives uniqueness in $\mbR^n$, where Milman-Neeman \cite{MN23} proved minimality.
Our proof in the noncritical range is independent of Wang's argument in \cite{Wang26a}.

\smallskip
The proof of Theorem \ref{s1:main} relies on a sharp inequality for the \emph{first moments} of the chambers of a spherical partition.
For a measurable partition $\mcE$ of $\mbS^n$ with volume vector $\mfv\in\mcV_{\mbS^n}$, we set
\eq{
M_i
\coloneqq\int_{\mcE(i)}x\,\rd V\in\mbR^{n+1},\quad
B_{ij}(\mfv)
\coloneqq-\bigl(\na_{\mfv}^2 I_{\ast,\mbS^n}\bigr)_{ij}(\mfv).
}
Here we extend the standard profile to be constant in the direction $\one\coloneqq(1,\ldots,1)\in\mbR^q$, so that $B\one=0$.
By Lemma \ref{s1:param}, $B$ is positive definite on $\one^\perp$.

The key estimate is the following \emph{moment inequality}.

\begin{theorem}\label{s3:sharp}
Let $n\ge2$, $2\le q\le n+2$ and $\mfv\in\mcV_{\mbS^n}$.
Every measurable partition $\mcE$ of $\mbS^n$ with $\mfv(\mcE)=\mfv$ satisfies
\eq{\label{s1:integral}
n^2\sum_{i,j}B_{ij}(\mfv)\big\langle M_i,M_j\big\rangle\
\leq\ (n-1)\,I_{\ast,\mbS^n}(\mfv).
}
Equality holds if and only if $\mcE$ is standard, up to isometries and sets of measure zero.
\end{theorem}

Thus, among all measurable partitions of $\mbS^n$ with prescribed volumes $\mfv$, the standard clusters are precisely the maximizers of the quadratic form in \eqref{s1:integral}.
The critical case $q=n+2$ requires no separate argument.

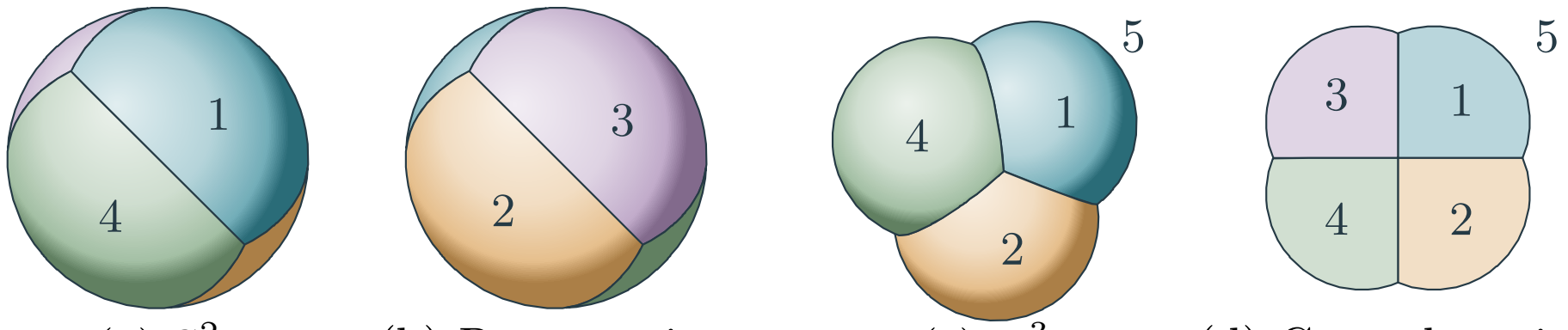
\newcommand{\criticalviews}{%
\begin{tikzpicture}[x=1cm,y=1cm]
\definecolor{sea}{HTML}{368A9A}\definecolor{ochre}{HTML}{DBA35B}
\definecolor{plum}{HTML}{A788B4}\definecolor{fern}{HTML}{7CA47D}\definecolor{ink}{HTML}{253A45}
\pgfdeclareradialshading{clustersea}{\pgfpoint{-7bp}{9bp}}{color(0bp)=(sea!15);color(14bp)=(sea!37);color(22bp)=(sea!70);color(25bp)=(sea!78!black);color(50bp)=(sea!78!black)}
\pgfdeclareradialshading{clusterochre}{\pgfpoint{-7bp}{9bp}}{color(0bp)=(ochre!15);color(14bp)=(ochre!37);color(22bp)=(ochre!70);color(25bp)=(ochre!78!black);color(50bp)=(ochre!78!black)}
\pgfdeclareradialshading{clusterplum}{\pgfpoint{-7bp}{9bp}}{color(0bp)=(plum!15);color(14bp)=(plum!37);color(22bp)=(plum!70);color(25bp)=(plum!78!black);color(50bp)=(plum!78!black)}
\pgfdeclareradialshading{clusterfern}{\pgfpoint{-7bp}{9bp}}{color(0bp)=(fern!15);color(14bp)=(fern!37);color(22bp)=(fern!70);color(25bp)=(fern!78!black);color(50bp)=(fern!78!black)}
\begin{scope}[xshift=0cm]
\begin{scope}
\clip (0.574,-0.577) -- (0.582,-0.577) -- (0.629,-0.551) -- (0.723,-0.491) -- (0.768,-0.451) -- (0.773,-0.451) -- (0.788,-0.433) -- (0.793,-0.433) -- (0.841,-0.385) -- (0.841,-0.380) -- (0.871,-0.350) -- (0.919,-0.282) -- (0.947,-0.232) -- (0.972,-0.171) -- (0.989,-0.108) -- (1.000,-0.043) -- (0.997,0.093) -- (0.984,0.184) -- (0.969,0.252) -- (0.949,0.320) -- (0.911,0.415) -- (0.846,0.536) -- (0.793,0.612) -- (0.743,0.667) -- (0.743,0.672) -- (0.672,0.743) -- (0.667,0.743) -- (0.612,0.793) -- (0.481,0.879) -- (0.415,0.911) -- (0.320,0.949) -- (0.184,0.984) -- (0.060,1.000) -- (-0.043,1.000) -- (-0.133,0.982) -- (-0.204,0.959) -- (-0.269,0.926) -- (-0.320,0.894) -- (-0.360,0.859) -- (-0.365,0.859) -- (-0.380,0.841) -- (-0.385,0.841) -- (-0.433,0.793) -- (-0.433,0.788) -- (-0.451,0.773) -- (-0.451,0.768) -- (-0.491,0.723) -- (-0.551,0.629) -- (-0.577,0.582) -- (-0.577,0.574) -- cycle;
\shade[shading=clustersea] (0.0000,0.0000) circle (1.0020);
\end{scope}
\draw[ink,line width=.35pt,line join=round] (0.574,-0.577) -- (0.582,-0.577) -- (0.629,-0.551) -- (0.723,-0.491) -- (0.768,-0.451) -- (0.773,-0.451) -- (0.788,-0.433) -- (0.793,-0.433) -- (0.841,-0.385) -- (0.841,-0.380) -- (0.871,-0.350) -- (0.919,-0.282) -- (0.947,-0.232) -- (0.972,-0.171) -- (0.989,-0.108) -- (1.000,-0.043) -- (0.997,0.093) -- (0.984,0.184) -- (0.969,0.252) -- (0.949,0.320) -- (0.911,0.415) -- (0.846,0.536) -- (0.793,0.612) -- (0.743,0.667) -- (0.743,0.672) -- (0.672,0.743) -- (0.667,0.743) -- (0.612,0.793) -- (0.481,0.879) -- (0.415,0.911) -- (0.320,0.949) -- (0.184,0.984) -- (0.060,1.000) -- (-0.043,1.000) -- (-0.133,0.982) -- (-0.204,0.959) -- (-0.269,0.926) -- (-0.320,0.894) -- (-0.360,0.859) -- (-0.365,0.859) -- (-0.380,0.841) -- (-0.385,0.841) -- (-0.433,0.793) -- (-0.433,0.788) -- (-0.451,0.773) -- (-0.451,0.768) -- (-0.491,0.723) -- (-0.551,0.629) -- (-0.577,0.582) -- (-0.577,0.574) -- cycle;
\node[font=\footnotesize,text=ink] at (0.403,0.290) {$1$};
\begin{scope}
\clip (0.065,-0.997) -- (0.136,-0.992) -- (0.232,-0.974) -- (0.312,-0.952) -- (0.380,-0.926) -- (0.481,-0.879) -- (0.483,-0.874) -- (0.536,-0.846) -- (0.612,-0.793) -- (0.667,-0.743) -- (0.672,-0.743) -- (0.743,-0.672) -- (0.743,-0.667) -- (0.760,-0.652) -- (0.760,-0.647) -- (0.808,-0.592) -- (0.859,-0.516) -- (0.911,-0.415) -- (0.949,-0.320) -- (0.974,-0.232) -- (0.992,-0.136) -- (0.997,-0.065) -- (0.977,-0.156) -- (0.947,-0.232) -- (0.894,-0.320) -- (0.859,-0.360) -- (0.859,-0.365) -- (0.841,-0.380) -- (0.841,-0.385) -- (0.793,-0.433) -- (0.788,-0.433) -- (0.773,-0.451) -- (0.768,-0.451) -- (0.723,-0.491) -- (0.629,-0.551) -- (0.577,-0.577) -- (0.551,-0.629) -- (0.483,-0.733) -- (0.433,-0.788) -- (0.433,-0.793) -- (0.350,-0.871) -- (0.282,-0.919) -- (0.204,-0.959) -- (0.138,-0.982) -- cycle;
\shade[shading=clusterochre] (0.0000,0.0000) circle (1.0020);
\end{scope}
\draw[ink,line width=.35pt,line join=round] (0.065,-0.997) -- (0.136,-0.992) -- (0.232,-0.974) -- (0.312,-0.952) -- (0.380,-0.926) -- (0.481,-0.879) -- (0.483,-0.874) -- (0.536,-0.846) -- (0.612,-0.793) -- (0.667,-0.743) -- (0.672,-0.743) -- (0.743,-0.672) -- (0.743,-0.667) -- (0.760,-0.652) -- (0.760,-0.647) -- (0.808,-0.592) -- (0.859,-0.516) -- (0.911,-0.415) -- (0.949,-0.320) -- (0.974,-0.232) -- (0.992,-0.136) -- (0.997,-0.065) -- (0.977,-0.156) -- (0.947,-0.232) -- (0.894,-0.320) -- (0.859,-0.360) -- (0.859,-0.365) -- (0.841,-0.380) -- (0.841,-0.385) -- (0.793,-0.433) -- (0.788,-0.433) -- (0.773,-0.451) -- (0.768,-0.451) -- (0.723,-0.491) -- (0.629,-0.551) -- (0.577,-0.577) -- (0.551,-0.629) -- (0.483,-0.733) -- (0.433,-0.788) -- (0.433,-0.793) -- (0.350,-0.871) -- (0.282,-0.919) -- (0.204,-0.959) -- (0.138,-0.982) -- cycle;
\begin{scope}
\clip (-0.997,0.065) -- (-0.977,0.156) -- (-0.947,0.232) -- (-0.894,0.320) -- (-0.859,0.360) -- (-0.859,0.365) -- (-0.841,0.380) -- (-0.841,0.385) -- (-0.793,0.433) -- (-0.788,0.433) -- (-0.773,0.451) -- (-0.768,0.451) -- (-0.723,0.491) -- (-0.629,0.551) -- (-0.577,0.577) -- (-0.551,0.629) -- (-0.483,0.733) -- (-0.433,0.788) -- (-0.433,0.793) -- (-0.350,0.871) -- (-0.282,0.919) -- (-0.204,0.959) -- (-0.138,0.982) -- (-0.065,0.997) -- (-0.136,0.992) -- (-0.232,0.974) -- (-0.312,0.952) -- (-0.380,0.926) -- (-0.481,0.879) -- (-0.483,0.874) -- (-0.536,0.846) -- (-0.612,0.793) -- (-0.667,0.743) -- (-0.672,0.743) -- (-0.743,0.672) -- (-0.743,0.667) -- (-0.760,0.652) -- (-0.760,0.647) -- (-0.808,0.592) -- (-0.859,0.516) -- (-0.911,0.415) -- (-0.949,0.320) -- (-0.974,0.232) -- (-0.992,0.136) -- cycle;
\shade[shading=clusterplum] (0.0000,0.0000) circle (1.0020);
\end{scope}
\draw[ink,line width=.35pt,line join=round] (-0.997,0.065) -- (-0.977,0.156) -- (-0.947,0.232) -- (-0.894,0.320) -- (-0.859,0.360) -- (-0.859,0.365) -- (-0.841,0.380) -- (-0.841,0.385) -- (-0.793,0.433) -- (-0.788,0.433) -- (-0.773,0.451) -- (-0.768,0.451) -- (-0.723,0.491) -- (-0.629,0.551) -- (-0.577,0.577) -- (-0.551,0.629) -- (-0.483,0.733) -- (-0.433,0.788) -- (-0.433,0.793) -- (-0.350,0.871) -- (-0.282,0.919) -- (-0.204,0.959) -- (-0.138,0.982) -- (-0.065,0.997) -- (-0.136,0.992) -- (-0.232,0.974) -- (-0.312,0.952) -- (-0.380,0.926) -- (-0.481,0.879) -- (-0.483,0.874) -- (-0.536,0.846) -- (-0.612,0.793) -- (-0.667,0.743) -- (-0.672,0.743) -- (-0.743,0.672) -- (-0.743,0.667) -- (-0.760,0.652) -- (-0.760,0.647) -- (-0.808,0.592) -- (-0.859,0.516) -- (-0.911,0.415) -- (-0.949,0.320) -- (-0.974,0.232) -- (-0.992,0.136) -- cycle;
\begin{scope}
\clip (-0.060,-1.000) -- (0.043,-1.000) -- (0.108,-0.989) -- (0.204,-0.959) -- (0.282,-0.919) -- (0.365,-0.859) -- (0.451,-0.773) -- (0.529,-0.667) -- (0.577,-0.577) -- (-0.471,0.468) -- (-0.577,0.577) -- (-0.582,0.577) -- (-0.667,0.529) -- (-0.773,0.451) -- (-0.859,0.365) -- (-0.919,0.282) -- (-0.947,0.232) -- (-0.972,0.171) -- (-0.989,0.108) -- (-1.000,0.043) -- (-1.000,-0.060) -- (-0.994,-0.116) -- (-0.984,-0.184) -- (-0.962,-0.279) -- (-0.911,-0.415) -- (-0.869,-0.498) -- (-0.821,-0.574) -- (-0.773,-0.632) -- (-0.773,-0.637) -- (-0.760,-0.647) -- (-0.760,-0.652) -- (-0.743,-0.667) -- (-0.743,-0.672) -- (-0.672,-0.743) -- (-0.667,-0.743) -- (-0.612,-0.793) -- (-0.481,-0.879) -- (-0.355,-0.937) -- (-0.209,-0.979) -- cycle;
\shade[shading=clusterfern] (0.0000,0.0000) circle (1.0020);
\end{scope}
\draw[ink,line width=.35pt,line join=round] (-0.060,-1.000) -- (0.043,-1.000) -- (0.108,-0.989) -- (0.204,-0.959) -- (0.282,-0.919) -- (0.365,-0.859) -- (0.451,-0.773) -- (0.529,-0.667) -- (0.577,-0.577) -- (-0.471,0.468) -- (-0.577,0.577) -- (-0.582,0.577) -- (-0.667,0.529) -- (-0.773,0.451) -- (-0.859,0.365) -- (-0.919,0.282) -- (-0.947,0.232) -- (-0.972,0.171) -- (-0.989,0.108) -- (-1.000,0.043) -- (-1.000,-0.060) -- (-0.994,-0.116) -- (-0.984,-0.184) -- (-0.962,-0.279) -- (-0.911,-0.415) -- (-0.869,-0.498) -- (-0.821,-0.574) -- (-0.773,-0.632) -- (-0.773,-0.637) -- (-0.760,-0.647) -- (-0.760,-0.652) -- (-0.743,-0.667) -- (-0.743,-0.672) -- (-0.672,-0.743) -- (-0.667,-0.743) -- (-0.612,-0.793) -- (-0.481,-0.879) -- (-0.355,-0.937) -- (-0.209,-0.979) -- cycle;
\node[font=\footnotesize,text=ink] at (-0.315,-0.390) {$4$};
\node[font=\footnotesize] at (0,-1.27) {(a) $\mbS^2$};
\end{scope}
\begin{scope}[xshift=2.65cm]
\begin{scope}
\clip (-0.997,0.065) -- (-0.977,0.156) -- (-0.947,0.232) -- (-0.894,0.320) -- (-0.859,0.360) -- (-0.859,0.365) -- (-0.841,0.380) -- (-0.841,0.385) -- (-0.793,0.433) -- (-0.788,0.433) -- (-0.773,0.451) -- (-0.768,0.451) -- (-0.723,0.491) -- (-0.629,0.551) -- (-0.577,0.577) -- (-0.551,0.629) -- (-0.483,0.733) -- (-0.433,0.788) -- (-0.433,0.793) -- (-0.350,0.871) -- (-0.282,0.919) -- (-0.204,0.959) -- (-0.138,0.982) -- (-0.065,0.997) -- (-0.136,0.992) -- (-0.232,0.974) -- (-0.312,0.952) -- (-0.380,0.926) -- (-0.481,0.879) -- (-0.483,0.874) -- (-0.536,0.846) -- (-0.612,0.793) -- (-0.667,0.743) -- (-0.672,0.743) -- (-0.743,0.672) -- (-0.743,0.667) -- (-0.760,0.652) -- (-0.760,0.647) -- (-0.808,0.592) -- (-0.859,0.516) -- (-0.911,0.415) -- (-0.949,0.320) -- (-0.974,0.232) -- (-0.992,0.136) -- cycle;
\shade[shading=clustersea] (0.0000,0.0000) circle (1.0020);
\end{scope}
\draw[ink,line width=.35pt,line join=round] (-0.997,0.065) -- (-0.977,0.156) -- (-0.947,0.232) -- (-0.894,0.320) -- (-0.859,0.360) -- (-0.859,0.365) -- (-0.841,0.380) -- (-0.841,0.385) -- (-0.793,0.433) -- (-0.788,0.433) -- (-0.773,0.451) -- (-0.768,0.451) -- (-0.723,0.491) -- (-0.629,0.551) -- (-0.577,0.577) -- (-0.551,0.629) -- (-0.483,0.733) -- (-0.433,0.788) -- (-0.433,0.793) -- (-0.350,0.871) -- (-0.282,0.919) -- (-0.204,0.959) -- (-0.138,0.982) -- (-0.065,0.997) -- (-0.136,0.992) -- (-0.232,0.974) -- (-0.312,0.952) -- (-0.380,0.926) -- (-0.481,0.879) -- (-0.483,0.874) -- (-0.536,0.846) -- (-0.612,0.793) -- (-0.667,0.743) -- (-0.672,0.743) -- (-0.743,0.672) -- (-0.743,0.667) -- (-0.760,0.652) -- (-0.760,0.647) -- (-0.808,0.592) -- (-0.859,0.516) -- (-0.911,0.415) -- (-0.949,0.320) -- (-0.974,0.232) -- (-0.992,0.136) -- cycle;
\begin{scope}
\clip (-0.060,-1.000) -- (0.043,-1.000) -- (0.138,-0.982) -- (0.232,-0.947) -- (0.320,-0.894) -- (0.360,-0.859) -- (0.365,-0.859) -- (0.380,-0.841) -- (0.385,-0.841) -- (0.463,-0.758) -- (0.529,-0.667) -- (0.559,-0.609) -- (0.564,-0.607) -- (0.577,-0.574) -- (-0.468,0.471) -- (-0.574,0.577) -- (-0.582,0.577) -- (-0.667,0.529) -- (-0.773,0.451) -- (-0.859,0.365) -- (-0.919,0.282) -- (-0.947,0.232) -- (-0.972,0.171) -- (-0.989,0.108) -- (-1.000,0.043) -- (-1.000,-0.060) -- (-0.994,-0.116) -- (-0.984,-0.184) -- (-0.962,-0.279) -- (-0.911,-0.415) -- (-0.869,-0.498) -- (-0.821,-0.574) -- (-0.773,-0.632) -- (-0.773,-0.637) -- (-0.760,-0.647) -- (-0.760,-0.652) -- (-0.743,-0.667) -- (-0.743,-0.672) -- (-0.672,-0.743) -- (-0.667,-0.743) -- (-0.612,-0.793) -- (-0.481,-0.879) -- (-0.355,-0.937) -- (-0.209,-0.979) -- cycle;
\shade[shading=clusterochre] (0.0000,0.0000) circle (1.0020);
\end{scope}
\draw[ink,line width=.35pt,line join=round] (-0.060,-1.000) -- (0.043,-1.000) -- (0.138,-0.982) -- (0.232,-0.947) -- (0.320,-0.894) -- (0.360,-0.859) -- (0.365,-0.859) -- (0.380,-0.841) -- (0.385,-0.841) -- (0.463,-0.758) -- (0.529,-0.667) -- (0.559,-0.609) -- (0.564,-0.607) -- (0.577,-0.574) -- (-0.468,0.471) -- (-0.574,0.577) -- (-0.582,0.577) -- (-0.667,0.529) -- (-0.773,0.451) -- (-0.859,0.365) -- (-0.919,0.282) -- (-0.947,0.232) -- (-0.972,0.171) -- (-0.989,0.108) -- (-1.000,0.043) -- (-1.000,-0.060) -- (-0.994,-0.116) -- (-0.984,-0.184) -- (-0.962,-0.279) -- (-0.911,-0.415) -- (-0.869,-0.498) -- (-0.821,-0.574) -- (-0.773,-0.632) -- (-0.773,-0.637) -- (-0.760,-0.647) -- (-0.760,-0.652) -- (-0.743,-0.667) -- (-0.743,-0.672) -- (-0.672,-0.743) -- (-0.667,-0.743) -- (-0.612,-0.793) -- (-0.481,-0.879) -- (-0.355,-0.937) -- (-0.209,-0.979) -- cycle;
\node[font=\footnotesize,text=ink] at (-0.352,-0.352) {$2$};
\begin{scope}
\clip (0.577,-0.577) -- (0.629,-0.551) -- (0.723,-0.491) -- (0.768,-0.451) -- (0.773,-0.451) -- (0.788,-0.433) -- (0.793,-0.433) -- (0.841,-0.385) -- (0.841,-0.380) -- (0.871,-0.350) -- (0.919,-0.282) -- (0.947,-0.232) -- (0.972,-0.171) -- (0.989,-0.108) -- (1.000,-0.043) -- (0.997,0.093) -- (0.984,0.184) -- (0.969,0.252) -- (0.949,0.320) -- (0.911,0.415) -- (0.846,0.536) -- (0.793,0.612) -- (0.743,0.667) -- (0.743,0.672) -- (0.672,0.743) -- (0.667,0.743) -- (0.612,0.793) -- (0.481,0.879) -- (0.415,0.911) -- (0.320,0.949) -- (0.184,0.984) -- (0.060,1.000) -- (-0.043,1.000) -- (-0.136,0.982) -- (-0.204,0.959) -- (-0.269,0.926) -- (-0.320,0.894) -- (-0.360,0.859) -- (-0.365,0.859) -- (-0.380,0.841) -- (-0.385,0.841) -- (-0.433,0.793) -- (-0.433,0.788) -- (-0.451,0.773) -- (-0.451,0.768) -- (-0.491,0.723) -- (-0.551,0.629) -- (-0.577,0.577) -- cycle;
\shade[shading=clusterplum] (0.0000,0.0000) circle (1.0020);
\end{scope}
\draw[ink,line width=.35pt,line join=round] (0.577,-0.577) -- (0.629,-0.551) -- (0.723,-0.491) -- (0.768,-0.451) -- (0.773,-0.451) -- (0.788,-0.433) -- (0.793,-0.433) -- (0.841,-0.385) -- (0.841,-0.380) -- (0.871,-0.350) -- (0.919,-0.282) -- (0.947,-0.232) -- (0.972,-0.171) -- (0.989,-0.108) -- (1.000,-0.043) -- (0.997,0.093) -- (0.984,0.184) -- (0.969,0.252) -- (0.949,0.320) -- (0.911,0.415) -- (0.846,0.536) -- (0.793,0.612) -- (0.743,0.667) -- (0.743,0.672) -- (0.672,0.743) -- (0.667,0.743) -- (0.612,0.793) -- (0.481,0.879) -- (0.415,0.911) -- (0.320,0.949) -- (0.184,0.984) -- (0.060,1.000) -- (-0.043,1.000) -- (-0.136,0.982) -- (-0.204,0.959) -- (-0.269,0.926) -- (-0.320,0.894) -- (-0.360,0.859) -- (-0.365,0.859) -- (-0.380,0.841) -- (-0.385,0.841) -- (-0.433,0.793) -- (-0.433,0.788) -- (-0.451,0.773) -- (-0.451,0.768) -- (-0.491,0.723) -- (-0.551,0.629) -- (-0.577,0.577) -- cycle;
\node[font=\footnotesize,text=ink] at (0.441,0.252) {$3$};
\begin{scope}
\clip (0.065,-0.997) -- (0.136,-0.992) -- (0.232,-0.974) -- (0.312,-0.952) -- (0.380,-0.926) -- (0.481,-0.879) -- (0.483,-0.874) -- (0.536,-0.846) -- (0.612,-0.793) -- (0.667,-0.743) -- (0.672,-0.743) -- (0.743,-0.672) -- (0.743,-0.667) -- (0.760,-0.652) -- (0.760,-0.647) -- (0.808,-0.592) -- (0.859,-0.516) -- (0.911,-0.415) -- (0.949,-0.320) -- (0.974,-0.232) -- (0.992,-0.136) -- (0.997,-0.065) -- (0.977,-0.156) -- (0.947,-0.232) -- (0.894,-0.320) -- (0.859,-0.360) -- (0.859,-0.365) -- (0.841,-0.380) -- (0.841,-0.385) -- (0.793,-0.433) -- (0.788,-0.433) -- (0.773,-0.451) -- (0.768,-0.451) -- (0.723,-0.491) -- (0.629,-0.551) -- (0.577,-0.577) -- (0.551,-0.629) -- (0.483,-0.733) -- (0.433,-0.788) -- (0.433,-0.793) -- (0.350,-0.871) -- (0.282,-0.919) -- (0.204,-0.959) -- (0.138,-0.982) -- cycle;
\shade[shading=clusterfern] (0.0000,0.0000) circle (1.0020);
\end{scope}
\draw[ink,line width=.35pt,line join=round] (0.065,-0.997) -- (0.136,-0.992) -- (0.232,-0.974) -- (0.312,-0.952) -- (0.380,-0.926) -- (0.481,-0.879) -- (0.483,-0.874) -- (0.536,-0.846) -- (0.612,-0.793) -- (0.667,-0.743) -- (0.672,-0.743) -- (0.743,-0.672) -- (0.743,-0.667) -- (0.760,-0.652) -- (0.760,-0.647) -- (0.808,-0.592) -- (0.859,-0.516) -- (0.911,-0.415) -- (0.949,-0.320) -- (0.974,-0.232) -- (0.992,-0.136) -- (0.997,-0.065) -- (0.977,-0.156) -- (0.947,-0.232) -- (0.894,-0.320) -- (0.859,-0.360) -- (0.859,-0.365) -- (0.841,-0.380) -- (0.841,-0.385) -- (0.793,-0.433) -- (0.788,-0.433) -- (0.773,-0.451) -- (0.768,-0.451) -- (0.723,-0.491) -- (0.629,-0.551) -- (0.577,-0.577) -- (0.551,-0.629) -- (0.483,-0.733) -- (0.433,-0.788) -- (0.433,-0.793) -- (0.350,-0.871) -- (0.282,-0.919) -- (0.204,-0.959) -- (0.138,-0.982) -- cycle;
\node[font=\footnotesize] at (0,-1.27) {(b) Reverse view};
\end{scope}
\begin{scope}[xshift=5.5cm]
\begin{scope}
\clip (0.729,-0.309) -- (0.750,-0.309) -- (0.781,-0.280) -- (0.787,-0.280) -- (0.840,-0.227) -- (0.840,-0.222) -- (0.855,-0.209) -- (0.855,-0.203) -- (0.890,-0.164) -- (0.948,-0.063) -- (0.990,0.053) -- (1.008,0.153) -- (1.011,0.272) -- (0.995,0.380) -- (0.977,0.446) -- (0.953,0.507) -- (0.911,0.586) -- (0.845,0.676) -- (0.750,0.766) -- (0.652,0.829) -- (0.597,0.855) -- (0.531,0.879) -- (0.438,0.900) -- (0.359,0.908) -- (0.304,0.908) -- (0.203,0.895) -- (0.132,0.879) -- (0.042,0.845) -- (-0.026,0.808) -- (-0.092,0.760) -- (-0.074,0.752) -- (-0.061,0.739) -- (-0.032,0.689) -- (-0.005,0.623) -- (0.037,0.483) -- (0.066,0.356) -- (0.100,0.166) -- (0.119,0.024) -- (0.127,-0.087) -- (0.523,-0.243) -- cycle;
\shade[shading=clustersea] (0.3313,0.2274) circle (0.6820);
\end{scope}
\draw[ink,line width=.35pt,line join=round] (0.729,-0.309) -- (0.750,-0.309) -- (0.781,-0.280) -- (0.787,-0.280) -- (0.840,-0.227) -- (0.840,-0.222) -- (0.855,-0.209) -- (0.855,-0.203) -- (0.890,-0.164) -- (0.948,-0.063) -- (0.990,0.053) -- (1.008,0.153) -- (1.011,0.272) -- (0.995,0.380) -- (0.977,0.446) -- (0.953,0.507) -- (0.911,0.586) -- (0.845,0.676) -- (0.750,0.766) -- (0.652,0.829) -- (0.597,0.855) -- (0.531,0.879) -- (0.438,0.900) -- (0.359,0.908) -- (0.304,0.908) -- (0.203,0.895) -- (0.132,0.879) -- (0.042,0.845) -- (-0.026,0.808) -- (-0.092,0.760) -- (-0.074,0.752) -- (-0.061,0.739) -- (-0.032,0.689) -- (-0.005,0.623) -- (0.037,0.483) -- (0.066,0.356) -- (0.100,0.166) -- (0.119,0.024) -- (0.127,-0.087) -- (0.523,-0.243) -- cycle;
\node[font=\footnotesize,text=ink] at (0.541,0.304) {$1$};
\begin{scope}
\clip (0.037,-1.082) -- (0.148,-1.080) -- (0.277,-1.053) -- (0.388,-1.008) -- (0.391,-1.003) -- (0.451,-0.972) -- (0.512,-0.927) -- (0.599,-0.840) -- (0.671,-0.737) -- (0.708,-0.660) -- (0.731,-0.591) -- (0.747,-0.523) -- (0.755,-0.462) -- (0.758,-0.391) -- (0.750,-0.309) -- (0.715,-0.306) -- (0.628,-0.280) -- (0.375,-0.187) -- (0.143,-0.095) -- (0.132,-0.087) -- (0.127,-0.087) -- (0.121,-0.095) -- (0.116,-0.095) -- (0.092,-0.121) -- (0.087,-0.121) -- (0.016,-0.187) -- (0.011,-0.187) -- (0.003,-0.198) -- (-0.003,-0.198) -- (-0.011,-0.209) -- (-0.016,-0.209) -- (-0.024,-0.219) -- (-0.029,-0.219) -- (-0.037,-0.230) -- (-0.042,-0.230) -- (-0.050,-0.240) -- (-0.098,-0.272) -- (-0.124,-0.296) -- (-0.327,-0.428) -- (-0.444,-0.486) -- (-0.512,-0.510) -- (-0.568,-0.515) -- (-0.597,-0.504) -- (-0.578,-0.591) -- (-0.560,-0.647) -- (-0.517,-0.737) -- (-0.449,-0.837) -- (-0.378,-0.911) -- (-0.372,-0.911) -- (-0.359,-0.927) -- (-0.290,-0.977) -- (-0.190,-1.030) -- (-0.063,-1.069) -- cycle;
\shade[shading=clusterochre] (0.0765,-0.4022) circle (0.6820);
\end{scope}
\draw[ink,line width=.35pt,line join=round] (0.037,-1.082) -- (0.148,-1.080) -- (0.277,-1.053) -- (0.388,-1.008) -- (0.391,-1.003) -- (0.451,-0.972) -- (0.512,-0.927) -- (0.599,-0.840) -- (0.671,-0.737) -- (0.708,-0.660) -- (0.731,-0.591) -- (0.747,-0.523) -- (0.755,-0.462) -- (0.758,-0.391) -- (0.750,-0.309) -- (0.715,-0.306) -- (0.628,-0.280) -- (0.375,-0.187) -- (0.143,-0.095) -- (0.132,-0.087) -- (0.127,-0.087) -- (0.121,-0.095) -- (0.116,-0.095) -- (0.092,-0.121) -- (0.087,-0.121) -- (0.016,-0.187) -- (0.011,-0.187) -- (0.003,-0.198) -- (-0.003,-0.198) -- (-0.011,-0.209) -- (-0.016,-0.209) -- (-0.024,-0.219) -- (-0.029,-0.219) -- (-0.037,-0.230) -- (-0.042,-0.230) -- (-0.050,-0.240) -- (-0.098,-0.272) -- (-0.124,-0.296) -- (-0.327,-0.428) -- (-0.444,-0.486) -- (-0.512,-0.510) -- (-0.568,-0.515) -- (-0.597,-0.504) -- (-0.578,-0.591) -- (-0.560,-0.647) -- (-0.517,-0.737) -- (-0.449,-0.837) -- (-0.378,-0.911) -- (-0.372,-0.911) -- (-0.359,-0.927) -- (-0.290,-0.977) -- (-0.190,-1.030) -- (-0.063,-1.069) -- cycle;
\node[font=\footnotesize,text=ink] at (0.185,-0.607) {$2$};
\begin{scope}
\clip (-0.568,-0.515) -- (-0.512,-0.510) -- (-0.457,-0.491) -- (-0.356,-0.444) -- (-0.354,-0.438) -- (-0.282,-0.401) -- (-0.169,-0.327) -- (-0.164,-0.319) -- (-0.143,-0.309) -- (-0.137,-0.301) -- (-0.124,-0.296) -- (-0.098,-0.272) -- (-0.050,-0.240) -- (0.127,-0.090) -- (0.108,0.111) -- (0.061,0.383) -- (0.013,0.568) -- (-0.032,0.689) -- (-0.061,0.739) -- (-0.074,0.752) -- (-0.098,0.763) -- (-0.219,0.795) -- (-0.317,0.803) -- (-0.372,0.803) -- (-0.444,0.795) -- (-0.557,0.766) -- (-0.668,0.715) -- (-0.774,0.642) -- (-0.850,0.565) -- (-0.924,0.459) -- (-0.972,0.356) -- (-1.001,0.251) -- (-1.011,0.166) -- (-1.011,0.077) -- (-1.006,0.026) -- (-0.993,-0.042) -- (-0.972,-0.111) -- (-0.924,-0.214) -- (-0.853,-0.317) -- (-0.771,-0.399) -- (-0.673,-0.467) -- (-0.599,-0.504) -- cycle;
\shade[shading=clusterfern] (-0.3313,0.1226) circle (0.6820);
\end{scope}
\draw[ink,line width=.35pt,line join=round] (-0.568,-0.515) -- (-0.512,-0.510) -- (-0.457,-0.491) -- (-0.356,-0.444) -- (-0.354,-0.438) -- (-0.282,-0.401) -- (-0.169,-0.327) -- (-0.164,-0.319) -- (-0.143,-0.309) -- (-0.137,-0.301) -- (-0.124,-0.296) -- (-0.098,-0.272) -- (-0.050,-0.240) -- (0.127,-0.090) -- (0.108,0.111) -- (0.061,0.383) -- (0.013,0.568) -- (-0.032,0.689) -- (-0.061,0.739) -- (-0.074,0.752) -- (-0.098,0.763) -- (-0.219,0.795) -- (-0.317,0.803) -- (-0.372,0.803) -- (-0.444,0.795) -- (-0.557,0.766) -- (-0.668,0.715) -- (-0.774,0.642) -- (-0.850,0.565) -- (-0.924,0.459) -- (-0.972,0.356) -- (-1.001,0.251) -- (-1.011,0.166) -- (-1.011,0.077) -- (-1.006,0.026) -- (-0.993,-0.042) -- (-0.972,-0.111) -- (-0.924,-0.214) -- (-0.853,-0.317) -- (-0.771,-0.399) -- (-0.673,-0.467) -- (-0.599,-0.504) -- cycle;
\node[font=\footnotesize,text=ink] at (-0.449,0.145) {$4$};
\node[font=\footnotesize,text=ink] at (.99,.81) {$5$};
\node[font=\footnotesize] at (0,-1.27) {(c) $\mbR^3$};
\end{scope}
\begin{scope}[xshift=8.25cm]
\path[fill=sea!35,draw=ink,line width=.35pt,line join=round] (0.000,0.000) -- (0.829,0.000) -- (0.861,0.092) -- (0.876,0.198) -- (0.876,0.282) -- (0.861,0.388) -- (0.834,0.473) -- (0.800,0.546) -- (0.744,0.631) -- (0.689,0.689) -- (0.631,0.744) -- (0.546,0.800) -- (0.473,0.834) -- (0.388,0.861) -- (0.282,0.876) -- (0.198,0.876) -- (0.092,0.861) -- (0.003,0.832) -- cycle;
\node[font=\footnotesize,text=ink] at (0.422,0.383) {$1$};
\path[fill=ochre!35,draw=ink,line width=.35pt,line join=round] (0.198,-0.876) -- (0.282,-0.876) -- (0.388,-0.861) -- (0.473,-0.834) -- (0.546,-0.800) -- (0.610,-0.760) -- (0.655,-0.721) -- (0.660,-0.721) -- (0.734,-0.644) -- (0.800,-0.546) -- (0.842,-0.451) -- (0.871,-0.333) -- (0.876,-0.282) -- (0.876,-0.198) -- (0.861,-0.092) -- (0.829,0.000) -- (0.678,0.000) -- (0.000,0.000) -- (0.000,-0.829) -- (0.092,-0.861) -- cycle;
\node[font=\footnotesize,text=ink] at (0.422,-0.409) {$2$};
\path[fill=plum!35,draw=ink,line width=.35pt,line join=round] (-0.829,0.000) -- (0.000,0.000) -- (0.000,0.829) -- (-0.037,0.845) -- (-0.071,0.853) -- (-0.132,0.869) -- (-0.198,0.876) -- (-0.312,0.874) -- (-0.409,0.855) -- (-0.504,0.821) -- (-0.578,0.781) -- (-0.660,0.721) -- (-0.721,0.660) -- (-0.781,0.578) -- (-0.821,0.504) -- (-0.855,0.409) -- (-0.871,0.333) -- (-0.876,0.282) -- (-0.876,0.198) -- (-0.871,0.148) -- (-0.858,0.082) -- cycle;
\node[font=\footnotesize,text=ink] at (-0.409,0.422) {$3$};
\path[fill=fern!35,draw=ink,line width=.35pt,line join=round] (-0.282,-0.876) -- (-0.198,-0.876) -- (-0.132,-0.869) -- (-0.045,-0.847) -- (0.000,-0.829) -- (0.000,0.000) -- (-0.594,0.000) -- (-0.832,-0.003) -- (-0.861,-0.092) -- (-0.876,-0.198) -- (-0.876,-0.282) -- (-0.871,-0.333) -- (-0.842,-0.451) -- (-0.800,-0.546) -- (-0.760,-0.610) -- (-0.721,-0.655) -- (-0.721,-0.660) -- (-0.631,-0.744) -- (-0.546,-0.800) -- (-0.473,-0.834) -- (-0.388,-0.861) -- cycle;
\node[font=\footnotesize,text=ink] at (-0.409,-0.409) {$4$};
\node[font=\footnotesize,text=ink] at (.99,.81) {$5$};
\node[font=\footnotesize] at (0,-1.27) {(d) Central section};
\end{scope}
\end{tikzpicture}%
}
\begin{figure}[!ht]
\centering
\resizebox{.98\linewidth}{!}{\criticalviews}
\caption{Panels (a) and (b) show four chambers of equal area on $\mbS^2$.
Panels (c) and (d) show an exterior view and a central section of four bubbles of equal volume in $\mbR^3$, with exterior chamber $5$.}
\label{fig:critical-clusters}
\end{figure}

\noindent\textbf{Strategy of the proof.} 
The link between Theorems \ref{s1:main} and \ref{s3:sharp} comes from varying the ambient metric conformally.
The key observation is that the deficit in the first moment inequality \eqref{s1:integral} can be recovered by taking the Laplacian of the standard perimeter with respect to the conformal parameters.

Let $\lambda$ be the largest constant such that $P_M\ge\lambda I_{\ast,M}$ holds simultaneously in both spaces $M=\mbR^n$ and $M=\mbS^n$ for clusters with at least two and at most $q$ nonempty chambers.
By Proposition \ref{prop:attainment}, $\lambda>0$ and equality is attained.
Fix any cluster $\mcE$ attaining equality. After omitting chambers of zero volume, we again denote by $q$ the number of remaining chambers.
In $\mbR^n$, we label the exterior chamber by $q$ and note that the finite-volume chambers of such a minimizer are bounded up to $\mcH^n$-negligible sets by \cite[Theorem 2.3(ii)]{MN25}.

We use a single family of conformal metrics on $\mbR^n$ to treat both cases.
For $\theta=(a,z)\in\mbR^n\times\mbR^n$ and $\rho=\abs{z}$, set
\eq{
Q_\theta(x)=1+\<a,x\>+\tfrac14(\abs{a}^2+\rho^2)\abs{x}^2,\qquad
g_\theta=Q_\theta^{-2}g_{\mbR^n}.
}
Wherever $Q_\theta>0$, the metric $g_\theta$ has constant sectional curvature $\rho^2$.
For $\rho>0$, the following chart identifies $(\mbR^n,\rho^2g_\theta)$ with the punctured unit sphere:
\eq{
\iota_\theta(x)
=\rho D_{(a,\rho)}\log\frac{Q_\theta(x)}{\rho},\quad
\iota_\theta^*g_{\mbS^n}
=\rho^2g_\theta.
}

In the Euclidean case we start at $\theta=0$, where $g_0=g_{\mbR^n}$.
In the spherical case we start at $\theta_+=(0,e_1)$ and pull the chambers back to $\mbR^n$ by the fixed stereographic chart $\iota_{\theta_+}$.
In either case we keep the chambers fixed in these coordinates as $\theta$ varies.
For $\rho>0$, let $\widehat{\mcE}_\theta$ be their image under $\iota_\theta$, with the omitted point assigned to chamber $q$.
Let $P_\theta$ and $\mfv(\theta)=(v_i(\theta))_{i<q}$ denote the perimeter of the fixed cluster and the volumes of its first $q-1$ chambers in the metric $g_\theta$, respectively.
For $\kappa>0$, we write $I_{\ast,\kappa}$ for the standard perimeter profile on $\kappa^{-1/2}\mbS^n$, viewed as a function of the first $q-1$ chamber volumes.
Setting $I_{\ast,0}=I_{\ast,\mbR^n}$, Proposition \ref{s4:density-id} gives the following comparison.
\begin{itemize}
\item Near the original metric, $P_\theta$ is harmonic in $\theta$.
For $\rho>0$, the Laplacian of the standard perimeter recovers the deficit in \eqref{s1:integral} via the identity
\eq{\label{eq:intro-profile-laplacian}
&\rho^{n+1}\De_\theta I_{\ast,\rho^2}(\mfv(\theta))\\
=&(n-1)I_{\ast,\mbS^n}(\widehat{\mfv})-n^2\sum_{i,j}B_{ij}(\widehat{\mfv})\<\widehat M_i,\widehat M_j\>,
}
where $\widehat{\mfv}=(\widehat v_i)_{i=1}^q$ is the volume vector of $\widehat{\mcE}_\theta$ and $\widehat M_i$ is the first moment of its $i$th chamber.
\end{itemize}
Writing $\rho$ as the norm of an $n$-dimensional vector makes the perimeter density $Q_\theta(x)^{1-n}$ a multiple of the Newtonian kernel in $\mbR^{2n}$ with pole at $(-2x/\abs{x}^2,0)$ for each fixed $x\ne0$.
For $\rho>0$, scaling the perimeter and differentiating the volume density $(\rho/Q_\theta)^n$ give
\eq{
I_{\ast,\rho^2}(\mfv(\theta))
=\rho^{1-n}I_{\ast,\mbS^n}(\widehat{\mfv}),\quad
D_{(a,\rho)}\widehat v_i=-\frac n\rho\widehat M_i.
}
Since $\widehat v_i$ depends on $z$ only through $\rho$, the second identity gives
\eq{
\<\na_\theta\widehat v_i,\na_\theta\widehat v_j\>
=\frac{n^2}{\rho^2}\<\widehat M_i,\widehat M_j\>.
}
A further computation with the volume density yields
\eq{
\De_\theta(\rho^{1-n}\widehat v_i)
=\widehat v_i\De_\theta\rho^{1-n}.
}
Thus when we apply $\De_\theta$ to $\rho^{1-n}I_{\ast,\mbS^n}(\widehat{\mfv})$, all terms involving first derivatives of $I_{\ast,\mbS^n}$ cancel.
Using $\De_\theta\rho^{1-n}=(n-1)\rho^{-n-1}$ and $\na_{\mfv}^2 I_{\ast,\mbS^n}=-B$, we obtain \eqref{eq:intro-profile-laplacian}.

We set $F(\theta)=P_\theta-\lambda I_{\ast,\rho^2}(\mfv(\theta))$.
For $\rho>0$, rescaling to the unit sphere and using the definition of $\lambda$ give
\eq{
\rho^{n-1}F(\theta)
=P_{\mbS^n}(\widehat{\mcE}_\theta)-\lambda I_{\ast,\mbS^n}(\widehat{\mfv})\ge0.
}
In the Euclidean case, boundedness of the finite-volume chambers and Lemma \ref{s4:flat-limit} ensure continuity of $F$ across $\{z=0\}$ near the origin.
Thus $F$ is nonnegative in a neighborhood of the original metric and attains its minimum of zero there by our choice of $\mcE$.

Since $P_\theta$ is harmonic, \eqref{eq:intro-profile-laplacian} and Theorem \ref{s3:sharp} imply that $F$ is superharmonic wherever $\rho>0$ in this neighborhood.
In the spherical case, $\rho=1$ at $\theta_+$.
In the Euclidean case, a logarithmic barrier and the mean value property for harmonic functions show that $F$ vanishes on every sufficiently small sphere centered at the origin.
Thus in either case $F$ attains a local minimum of zero at a point with $\rho>0$.
At this point $\De_\theta F=0$, so equality holds in \eqref{s1:integral}.
The rescaled cluster is therefore standard, which forces $\lambda=1$ and yields rigidity for the original cluster (Proposition \ref{s4:contact}).

To prove Theorem \ref{s3:sharp}, we fix $\mfv$ and consider the support functional
\eq{
\mathscr F_{\mfv}(A)
=\sup_{\mfv(\mcE)
=\mfv}\sum_i\< A_i,M_i(\mcE)\>,
\quad A_i\in\mbR^{n+1},\quad\sum_i A_i=0.
}
By orthogonal invariance, $\mathscr F_{\mfv}(A)$ depends only on the Gram matrix $G=(\< A_i,A_j\>)$.
Completing the square shows that \eqref{s1:integral} is equivalent to
\eq{\label{s1:support}
2n\,\mathscr F_{\mfv}(A)
\le I_{\ast,\mbS^n}(\mfv)+(n-1)\sum_{i,j}L_{ij}G_{ij},
}
where $L=B^{-1}$ on $\one^\perp$.
The right-hand side of \eqref{s1:support} is affine in $G$, and the two sides agree at the Gram matrix $G^*$ of the standard cluster with volume vector $\mfv$.
Along the segment $G(t)=(1-t)G^*+tG$, it therefore suffices to show that the two sides have the same initial slope and that the left-hand side is concave in $t$.
Since $G^*$ is positive definite on $\one^\perp$, so is $G(t)$ for $0\le t<1$.
As $q-1\le n+1$ even in the critical case, we can write
\eq{
G(t)=A(t)A(t)^{\mathsf T},
}
where $A(t)$ is a $q\times(n+1)$ matrix depending smoothly on $t\in[0,1)$ and continuously on $t\in[0,1]$.

Motivated by Brendle's approximation argument \cite{Brendle24}, we replace $\max_i y_i$ in the dual formulation of $\mathscr F_{\mfv}$ by the smooth maximum $\phi_\beta(y)=\beta^{-1}\log\sum_i e^{\beta y_i}$ for $\beta>0$ and consider
\eq{
h_\beta(t)=\min_{\gamma\in\one^\perp}\left\{
\int_{\mbS^n}\phi_\beta(A(t)x-\gamma)\,\rd V+\<\gamma,\mfv\>\right\}.
}
Since $0\le\phi_\beta(y)-\max_i y_i\le(\log q)/\beta$, we have $h_\beta(t)\ra\mathscr F_{\mfv}(A(t))$ uniformly on $[0,1]$ as $\beta\ra\infty$.
Let $\gamma(t)$ be the minimizer and set $M_\beta(x)=\na^2\phi_\beta(A(t)x-\gamma(t))$.
For $0\le t<1$, differentiating the volume constraints $\int_{\mbS^n}\na\phi_\beta(A(t)x-\gamma(t))\,\rd V=\mfv$ gives
\eq{
\int_{\mbS^n}M_\beta(A'(t)x-\gamma'(t))\,\rd V
=0.
}
Since each squared distance $\abs{A_i(t)-A_j(t)}^2$ is affine in $t$, the divergence theorem and the Rayleigh principle give
\eq{
h_\beta''(t)
&=\int_{\mbS^n}\bignorm{M_\beta^{1/2}(A'(t)x-\gamma'(t))}^2\,\rd V-\int_{\mbB}\bignorm{M_\beta^{1/2}A'(t)}^2\,\rd x\\
&\le\left(\frac{1}{\si_1}-1\right)\int_{\mbB}\bignorm{M_\beta^{1/2}A'(t)}^2\,\rd x,
}
where $\si_1$ is the first positive eigenvalue of the $\one^\perp$-valued Steklov problem on the unit ball $\mbB\subset\mbR^{n+1}$
\eq{
\begin{cases}
\div(M_\beta Dv)=0\quad&\text{in }\mbB,\\
\p_\nu v=\si v\quad&\text{on }\mbS^n.
\end{cases}
}

Let $v$ be an eigenfunction corresponding to $\si_1$ and set $T=Dv\,A(t)^{\mathsf T}+A(t)(Dv)^{\mathsf T}$.
Applying our crucial matrix-weighted Reilly formula (Proposition \ref{s2:reilly-prop}) to $v$ gives
\eq{
&(\si_1-1)\int_{\mbB}\<M_\beta Dv,Dv\>\,\rd x\\
=&\int_{\mbB}\frac{1-\abs{x}^2}{2}\left(\bignorm{M_\beta^{1/2}D^2v}^2+\frac{\beta}{2}\bignorm{M_\beta^{1/2}TM_\beta^{1/2}}^2\right)\,\rd x
\geq0.
}
The key point is that the terms arising from differentiating $M_\beta$ combine into the second nonnegative square.
Since $v$ is nonconstant and $M_\beta$ is positive definite on $\one^\perp$, we obtain the sharp bound $\si_1\ge1$ (see Theorem \ref{s2:steklov}) and hence $h_\beta''(t)\le0$.

By concavity, $h_\beta(1)\le h_\beta(0)+h_\beta'(0)$.
Using the Minkowski identities (Proposition \ref{s3:minkowski}) and the convergence of the initial slopes
\eq{
2nh_\beta'(0)\ra(n-1)\sum_{i,j}L_{ij}(G_{ij}-G_{ij}^*),
}
we obtain \eqref{s1:support} by letting $\beta\ra\infty$.
For each fixed $G\ne G^*$, a suitable perturbation of the affine map $x\mapsto A'(t)x-\gamma'(t)$ preserving its boundary values yields $h_\beta''(t)\le-c<0$ near $t=0$, uniformly for all sufficiently large $\beta$.
Thus \eqref{s1:support} is strict unless $G=G^*$. For a partition $\mcE$ attaining equality in \eqref{s1:integral}, set $A_i=\frac{n}{n-1}\sum_j B_{ij}M_j$.
Then $G=G^*$ and $\mcE$ attains the supremum defining $\mathscr F_{\mfv}(A)$.
By uniqueness of the maximizing partition (Lemma \ref{s3:maximizer}), $\mcE$ agrees with the standard cluster up to an orthogonal transformation and $\mcH^n$-negligible sets.

\medskip

After posting the first version on arXiv, we learned that Wang \cite{Wang26b} and Xu \cite{Xu26} had independently proved the same result.
A key difference is that we derive the concavity of $\mathscr F_{\mfv}$ 
from the sharp Steklov eigenvalue bound $\si_1\ge1$, which we establish using a matrix-weighted Reilly formula.
The Minkowski identities (Proposition \ref{s3:minkowski}) are used to determine the value and the initial slope of $\mathscr F_{\mfv}$ at $G^*$, and concavity yields \eqref{s1:support}.
A second difference lies in the passage to perimeters. Both \cite{Wang26b} and \cite{Xu26} argue by induction on $q$ along M\"obius orbits on $\mbS^n$ and then deduce the Euclidean case, while we treat $\mbS^n$ and $\mbR^n$ simultaneously, without induction on $q$, through the optimal ratio $\lambda$ and the conformal parameters $\theta\in\mbR^{2n}$.

\medskip

\noindent\textbf{AI disclosure.}
A publicly available large language model (LLM) was used for proof exploration, literature search, and editing help in the first version. 
ChatGPT Astra 6.3 was used to simplify the proof in this version. 
The authors reviewed and revised all mathematical statements, proofs, and exposition and take full responsibility for the final manuscript.

\section{Preliminaries}\label{sec:preliminaries}

Let $\mbB$ be the open unit ball in $\mbR^{n+1}$, $\mbS^n=\p\mbB$, and write $\om_n$ for the volume of the unit ball in $\mbR^n$. We denote by $\<\cdot,\cdot\>$ and $\ona$ the Euclidean scalar product and connection on $\mbR^{n+1}$, respectively. On $\mbS^n$ we write $\rd V$ for the volume element and $\rd A$ for the induced area element on hypersurfaces. We use $\abs{E}$ for the volume or area of $E$ when the dimension is clear from the context.

For a family $(y_i)_{i=1}^q$ indexed by the chambers of $\mcE=\bigcup_i\mcE(i)$, we use the shorthand $y_{ij}=y_i-y_j$, see e.g. $b_{ij}$ and $c_{ij}$ used in \eqref{eq:nu_ij-H_ij} below. We adopt the Einstein summation convention for repeated
indices in contractions.

\subsection{Clusters and standard profiles}

Let $M=\mbS^n$ or $\mbR^n$, with $n\ge2$. For a $q$-cluster, that is, a finite-perimeter partition $\mcE=(\mcE(i))_{i=1}^q$ of $M$, its perimeter is given by
\eq{
P_M(\mcE)
=\tfrac12\sum_{i=1}^q\abs{D\chi_{\mcE(i)}}(M),
}
and its corresponding volume vector is given by
\eq{
\mfv(\mcE)
=
\begin{cases}
(\abs{\mcE(i)})_{i=1}^q,&M=\mbS^n,\\
(\abs{\mcE(i)})_{i=1}^{q-1},&M=\mbR^n.
\end{cases}
}
In particular, when $M=\mbR^n$, $\mcE(q)$ is the exterior chamber and $\abs{\mcE(i)}<\infty$ for all $i<q$.

We let $\S_{ij}=\p^*\mcE(i)\cap\p^*\mcE(j)$ be the interface between the $i$-th chamber and $j$-th chamber, where $\p^\ast$ denotes the reduced boundary.
We denote by $\nu_{ij}$ the outer unit normal of $\mcE(i)$ along $\Si_{ij}$.
With respect to a Riemannian metric $g$ on $M$, the perimeter is given
by
\eq{
P_g(\mcE)
=\tfrac12\sum_{i=1}^q\abs{D\chi_{\mcE(i)}}_g(M)
=\sum_{i<j}\mcH_g^{n-1}(\S_{ij}).
}

\begin{definition}
\normalfont
For a prescribed volume vector $\mfv$, set
\eq{
I_M(\mfv)
=\inf\{P_M(\mcE):\mfv(\mcE)=\mfv\}.
}
A $q$-cluster is called \emph{minimizing} if it attains the infimum.
\end{definition}

We record here the description of standard clusters due to Milman-Neeman.
\begin{definition}[Standard cluster {\cite[Definition 1.1]{MN25}}]\label{def:standard-cluster}
\normalfont
For $2\leq q\leq n+2$, choose $a_1,\ldots,a_q\in\mbR^{n+1}$ with $\sum_i a_i=0$ and $\< a_i,a_j\>=\tfrac12(\de_{ij}-1/q)$. The chambers of equal volume are given by
\eq{
\mcC(i)
=\{x\in\mbS^n:\< a_i,x\><\< a_j,x\>\ \text{for every }j\neq i\}.
}
A cluster $\mcE$ is called {\em standard} if there exists a M\"obius transformation $T$ of $\mbS^n$ such that, up to $\mcH^n$-negligible sets,
\eq{
M
=\mbS^n:\quad &\mcE(i)=T(\mcC(i)),\\
M
=\mbR^n:\quad &\mcE(i)=\pi_N\bigl(T(\mcC(i))\setminus\{N\}\bigr),\qquad N\in T(\mcC(q)),
}
where $\pi_N:\mbS^n\setminus\{N\}\ra\mbR^n$ is stereographic projection.
\end{definition}

We write $I_{*,\mbS^n}$ and $I_{*,\mbR^n}$ respectively for the perimeters of the standard clusters with prescribed volumes in
\eq{
\mcV_{\mbS^n}
=\{\mfv\in(0,\infty)^q:\textstyle\sum_i v_i=\abs{\mbS^n}\},
\qquad
\mcV_{\mbR^n}
=(0,\infty)^{q-1}.
}
Recall that for each admissible positive volume vector, a standard cluster exists and is unique up to isometries and $\mcH^n$-negligible sets on $\mbS^n$ \cite[Corollary 10.12]{MN25} and in $\mbR^n$ \cite[Theorems 2.1 and 4.2]{Amilibia01}.

\begin{lemma}\label{lem:standard-geometry}
Let $\mcE_*$ be a standard $q$-cluster on $\mbS^n$. There exist
$c_i\in\mbR^{n+1}$ and $b_i\in\mbR$ with $\sum_i c_i=0$ and $\sum_i b_i=0$
such that, writing $f_i(x)=\< c_i,x\>+b_i$, we have the chamber representation $\mcE_*(i)=\{x\in\mbS^n:f_i(x)<f_j(x),\quad\forall j\neq i\}$ for each $i$, and the Gram identity
\eq{\label{eq:MN-Gram-identity}
\<c_i,c_j\>-b_i b_j
=\tfrac12(\de_{ij}-1/q).
}
Set $\mathbf b=(b_1,\ldots,b_q)$. Then for
\eq{\label{eq:standard-a}
a\coloneqq-\frac{\sum_{i=1}^q b_i c_i}{\tfrac12+\abs{\mathbf b}^2}\in\mbB\subset\mbR^{n+1},
}
there holds
\eq{\label{eq:standard-a-2}
\< c_i,a\>
=-b_i,\qquad
\abs{a}^2
=\frac{\abs{\mathbf b}^2}{\tfrac12+\abs{\mathbf b}^2}
<1.
}
On each interface $\Si_{ij}^*$,
\eq{\label{eq:nu_ij-H_ij}
\nu_{ij}
=\na_{\mbS^n}(f_i-f_j)
=c_{ij}+b_{ij}x,\qquad
H_{ij}
=\div_{\S_{ij}^*}\nu_{ij}
=(n-1)b_{ij}.
}
\end{lemma}
\begin{proof}
The chamber representation of $\mcE_\ast$ follows from \cite[Definition 1.4, Corollary 10.3]{MN25}, and the Gram identity \eqref{eq:MN-Gram-identity} follow from \cite[Proposition 10.10]{MN25}.
Since $\sum_j b_j=0$, we obtain from \eqref{eq:MN-Gram-identity} that 
$\sum_j b_j\< c_i,c_j\>=(\tfrac12+\abs{\mathbf b}^2)b_i$.
Thus $\< c_i,a\>=-b_i$. Taking the scalar product of $a$ with its defining expression in \eqref{eq:standard-a} yields the last identity in \eqref{eq:standard-a-2}.

On $\Si_{ij}^*$ we have $f_i(x)=f_j(x)$, which readily implies that $\< c_{ij},x\>=-b_{ij}$.
By \eqref{eq:MN-Gram-identity} we have $\abs{c_i}^2=\frac12(1-\frac1q)+b_i^2$, $\big\langle c_i,c_j\big\rangle=-\frac1{2q}+b_ib_j$ whenever $i\neq j$, and hence
\eq{
\abs{c_{ij}}^2
=\abs{c_i-c_j}^2
=\abs{c_i}^2+\abs{c_j}^2-2\big\langle c_i,c_j\big\rangle
=1+b_{ij}^2.
}
It follows that
\eq{
\na_{\mbS^n}(f_i-f_j)
=\bar\na(f_i-f_j)-\big\langle \bar\na(f_i-f_j),x\big\rangle x
=c_{ij}+b_{ij}x
}
has unit length, and points out of $\mcE_*(i)$ (since $f_i-f_j<0$ in $\mcE_\ast(i)$).
Taking the trace of $\ona_\tau\nu_{ij}=\ona_\tau(c_{ij}+b_{ij}x)=b_{ij}\tau$ over $T_x\Si_{ij}^*$ gives $H_{ij}=(n-1)b_{ij}$. We complete the proof.
\end{proof}

We call the vector $\mathbf b$ in Lemma \ref{lem:standard-geometry} the \emph{curvature parameter} of $\mcE_\ast$.

\subsection{Derivatives of the spherical profile}

Following \cite{WX19}, for $u\in\mbR^{n+1}$ we define the weight function $V_u(x)=\<x,u\>$ on $\mbR^{n+1}$. With $a$ as in \eqref{eq:standard-a}, we set the weighted area $w_{ij}^*=\int_{\Si_{ij}^*}(1-V_a)\,\rd A$ for $i\ne j$ and define
\eq{\label{defn:L_ij}
(n-1)L_{ij}
=\begin{cases}
\sum_{k\ne i}w_{ik}^*,& i=j,\\ -w_{ij}^*,&i\neq j.
\end{cases}
}
We extend $I_{*,\mbS^n}$ constantly in the direction $\one=(1,\ldots,1)$, and notice that the tangent space to $\mcV_{\mbS^n}$ at each $\mfv$ is exactly
$W=\one^\perp=\{\xi\in\mbR^q:\sum_i\xi_i=0\}$.
The next Lemma shows the geometric meaning of \eqref{defn:L_ij}.

\begin{lemma}\label{s1:param}
The volume map $\mathbf b\mapsto\mfv$ is a diffeomorphism from $W$ onto $\mcV_{\mbS^n}$. The profile $I_{*,\mbS^n}$ is smooth, and $w_{ij}^*>0$ for $i\ne j$. Let $\mathbf b(t)\in W$ be a smooth curve. For each $t$, let $v_i(t)$ be the volume of chamber $i$ of the standard cluster with parameters $\mathbf b(t)$. Then
\eq{\label{s1:standard-first}
\p_t v_i
=-(n-1)\sum_j L_{ij}\,\p_t b_j,\qquad
\frac{\rd}{\rdt}I_{*,\mbS^n}(\mfv(t))
=(n-1)\sum_i b_i\,\p_t v_i.
}
For $0\ne\xi\in W$ one has $B_{ij}\xi_i\xi_j>0$, and
\eq{\label{s1:B-inverse}
\sum_k B_{ik}L_{kj}=\de_{ij}-1/q,\qquad \sum_j B_{ij}=\sum_j L_{ij}=0.
}
Here $B_{ij}=-(\na_{\mfv}^2 I_{*,\mbS^n})_{ij}(\mfv)$.
\end{lemma}
\begin{proof}
By \cite[Corollaries~10.11 and~10.12]{MN25}, the volume map
$\mathbf b\mapsto\mfv$ is a bijection from $W$ onto $\mcV_{\mbS^n}$.
By \cite[proofs of Propositions~4.2 and~7.25]{MN23}, the standard
profile $I_{*,\mbS^n}$ is smooth and satisfies
\eq{
\na_{\mfv}I_{*,\mbS^n}
=(n-1)\mathbf b,\quad
\na_{\mfv}^2 I_{*,\mbS^n}
<0\quad\text{on }W.
}
Thus $B$ is positive definite on $W$, and the inverse map $\mfv\mapsto\mathbf b$ is smooth with differential $-B/(n-1)$ on $W$.
The inverse function theorem shows that the volume map is a diffeomorphism. The second identity in \eqref{s1:standard-first} follows from the gradient formula by the chain rule.

Every pair of chambers in Definition \ref{def:standard-cluster} shares an interface of positive area. Indeed, for $q>2$ the direction $-(a_i+a_j)/\abs{a_i+a_j}$ belongs to the relative interior of the common interface (before the M\"obius transformation). Since $\abs{a}<1$ by \eqref{eq:standard-a}, we obtain
\eq{
w_{ij}^*
\geq(1-\abs{a})\abs{\Si_{ij}^*}
>0.
}

In view of Lemma \ref{lem:standard-geometry}, up to a common orthogonal transformation at each $t$, we may choose
\eq{\label{eq:p_tc_i}
\p_t c_i
=-(\p_t b_i)a.
}
Indeed, by \eqref{eq:standard-a}, the prescribed Gram matrix $G_{ij}(t)\coloneqq\frac12(\de_{ij}-\frac1q)+b_i(t)b_j(t)$ satisfies the linear ODE
\eq{
\p_t\big\langle c_i,c_j\big\rangle
=\frac{\p_tb_i\sum_kb_k\big\langle c_k,c_j\big\rangle+\p_tb_j\sum_kb_k\big\langle c_i,c_k\big\rangle}{\frac12+\abs{\mathbf b}^2}
}
induced by this choice with the same initial data.

Along $x(t)\in\Si_{ij}^*(t)$ we have $f_i(t,x(t))=f_j(t,x(t))$.
Differentiating and using \eqref{eq:p_tc_i} and
$\na_{\mbS^n}(f_i-f_j)=\nu_{ij}$, we obtain
\eq{
0
=\frac{\rd}{\rdt}(f_i-f_j)(t,x(t))
=(1-V_a)\p_t b_{ij}+\<\nu_{ij},\p_t x\>.
}
Integrating over the interfaces $\Si_{ij}^*(t)$ gives the first
identity in \eqref{s1:standard-first},
\eq{\label{eq:p_tv_i}
\p_t v_i
=\sum_{j\neq i}\int_{\S^\ast_{ij}}\big\langle \nu_{ij},\p_tx\big\rangle\rd A
=-\sum_{j\ne i}w_{ij}^*\p_t b_{ij}
=-(n-1)\sum_jL_{ij}\p_t b_j.
}

Applying the differential of $\mfv\mapsto\mathbf b$ to
\eqref{eq:p_tv_i}, we obtain
\eq{
\p_t\mathbf b
=-\frac1{n-1}B\,\p_t\mfv
=BL\,\p_t\mathbf b.
}
Since $\p_t\mathbf b$ is arbitrary in $W$, $BL$ is the identity on $W$. Moreover, $L\one=0$ by \eqref{defn:L_ij}, and $B\one=0$ by the constant extension of $I_{*,\mbS^n}$ in the direction $\one$. Hence $BL$ is the orthogonal projection onto $W=\one^\perp$, which proves \eqref{s1:B-inverse}.
\end{proof}

\subsection{Affine partitions with prescribed volumes}\label{sec:affine-geometry}

Fix $\mfv\in\mcV_{\mbS^n}$. Recall that
$M_i(\mcE)=\int_{\mcE(i)}x\,\rd V$ and $\sum_i M_i(\mcE)=0$.
For vectors $A_1,\ldots,A_q\in\mbR^{n+1}$ with $\sum_iA_i=0$, we define
\eq{\label{s3:assignment}
\mathscr F_{\mfv}(A)
=\sup_{\mfv(\mcE)=\mfv}\sum_i\big\langle A_i,M_i(\mcE)\big\rangle,
}
where the supremum is taken over all measurable partitions of $\mbS^n$.
Note that $\mathscr F_{\mfv}$ is the {\em support function} of the set of first moment matrices of partitions with prescribed volumes $\mfv$.

We say that the $A_i$ are \emph{affinely independent} if $\sum_i\xi_i A_i=0$ for $\xi\in W$ implies $\xi=0$. For $\gamma\in W$, set
\eq{\label{eq:E_gamma(i),q_i}
q_i(x)
=-\<A_i,x\>+\gamma_i,\quad
\mcE_\gamma(i)
=\{x\in\mbS^n:q_i(x)
=\min_j q_j(x)\},
}
and define
\eq{\label{defn:mcJ_A}
\mathcal J_A(\gamma)
=\int_{\mbS^n}\min_i q_i\,\rd V-\<\gamma,\mfv\>.
}
Since the pointwise minimum of affine functions is concave, $\mathcal J_A$ is concave on $W$.

\begin{lemma}\label{s3:maximizer}
Suppose that the $A_i$ are affinely independent. There is a unique $\gamma^*\in W$ for which the affine partition $\mcE_{\gamma^*}$ has volumes $\mfv$. This partition is the unique maximizer in
\eqref{s3:assignment} up to $\mcH^n$-negligible sets. Moreover,
\eq{
\mathscr F_{\mfv}(A)
=-\max_{\gamma\in W}\mathcal J_A(\gamma)
=-\mathcal J_A(\gamma^*),
}
and $\gamma^*$ is the unique maximizer of $\mathcal J_A$ on $W$.
\end{lemma}
\begin{proof}
We first record a bound valid for every $A$. Choose $j$ with $\gamma_j=\min_i\gamma_i$. Integrating $\min_i q_i\le q_j$ and using $\int_{\mbS^n}x\,\rd V=0$ and $\sum_i v_i=\abs{\mbS^n}$, we obtain
\eq{\label{eq:dual-bound}
\mathcal J_A(\gamma)
\leq -\sum_i v_i(\gamma_i-\gamma_j)
\leq -(\min_i v_i)(\max_i\gamma_i-\gamma_j)
\leq -\frac{\min_i v_i}{\sqrt q}\abs{\gamma}.
}
The last inequality follows from $\abs{\gamma}/\sqrt q\le\norm{\gamma}_\infty\le\max_i\gamma_i-\gamma_j$ for $\gamma\in W$. Since all $v_i>0$, the continuous function $\mathcal J_A$ attains a maximum on $W$.

Since the $A_i$ are distinct, each set $\{q_i=q_j\}$ with $i\ne j$ is $\mcH^n$-negligible on $\mbS^n$. Thus the sets in
\eqref{eq:E_gamma(i),q_i} form a partition up to null sets. Fix $\xi\in W$. For almost every $x$ the minimum is attained at a
unique index $k(x)$. Since there are only finitely many indices, $k(x)$ also minimizes $q_j(x)+t\xi_j$ for all sufficiently small
$\abs{t}$, depending on $x$. Hence
\eq{
\lim_{t\to0}\frac{\min_j(q_j(x)+t\xi_j)-\min_j q_j(x)}{t}
=\xi_{k(x)}=\sum_i\xi_i\chi_{\mcE_\gamma(i)}(x).
}
Since $\abs{t\xi_j}\le\abs{t}\norm{\xi}_\infty$ for every $j$, we have
\eq{
\Abs{\min_j(q_j(x)+t\xi_j)-\min_j q_j(x)}
\leq\abs{t}\norm{\xi}_\infty.
}
Thus the difference quotients are bounded by the integrable constant
$\norm{\xi}_\infty$ on $\mbS^n$. By \eqref{defn:mcJ_A} and dominated
convergence,
\eq{
D_\xi\mathcal J_A(\gamma)
&=\lim_{t\to0}\int_{\mbS^n}\frac{\min_j(q_j(x)+t\xi_j)-\min_j q_j(x)}{t}\,\rd V-\<\xi,\mfv\>\\
&=\int_{\mbS^n}\sum_i\xi_i\chi_{\mcE_\gamma(i)}(x)\,\rd V-\sum_i\xi_i v_i\\
&=\sum_i\xi_i\bigl(\abs{\mcE_\gamma(i)}-v_i\bigr).
}
At any maximizer $\gamma^*\in W$ this derivative vanishes for every $\xi\in W$. Since the chamber volumes sum to $\abs{\mbS^n}$, we obtain
\eq{\label{eq:J_A-W-W^perp}
\bigl(\abs{\mcE_{\gamma^*}(i)}-v_i\bigr)_{i=1}^q
\in W^\perp\cap W=\{0\}.
}

For any $\gamma\in W$ and any partition $\mcE$ with $\mfv(\mcE)=\mfv$,
\eq{
-\mathcal J_A(\gamma)-\sum_i\<A_i,M_i(\mcE)\>
=\sum_i\int_{\mcE(i)}\bigl(q_i-\min_j q_j\bigr)\,\rd V
\geq0.
}
Equality holds precisely when $\mcE=\mcE_\gamma$ up to null sets. For $\gamma=\gamma^*$, \eqref{eq:J_A-W-W^perp} shows that $\mcE_{\gamma^*}$ has the prescribed volumes and hence attains equality. This proves the dual formula and the uniqueness of the maximizing partition.

Finally, if $\gamma,\widetilde\gamma\in W$ both give the prescribed volumes, the same identity shows that both partitions maximize
\eqref{s3:assignment} and hence agree almost everywhere. The continuous function
\eq{
x\mapsto
\min_i(\widetilde\gamma_i-\<A_i,x\>)-\min_i(\gamma_i-\<A_i,x\>)
}
therefore takes values in the finite set
$\{\widetilde\gamma_i-\gamma_i:1\le i\le q\}$ on a dense set, hence everywhere. It is constant by connectedness of $\mbS^n$.
Since every chamber has positive volume, all $\widetilde\gamma_i-\gamma_i$ are equal. Their sum is zero because $\gamma,\widetilde\gamma\in W$, so $\widetilde\gamma=\gamma$. By \eqref{eq:J_A-W-W^perp} this also proves uniqueness of the maximizer of $\mathcal J_A$.
\end{proof}

\subsection{Minkowski identities for the standard cluster}\label{sec:minkowski-formulas}

For the standard cluster $\mcE_*$ with volumes $\mfv$, we put $M_i^*=M_i(\mcE_*)$, $A_i^*=-c_i$ and
\eq{
G_{ij}^*
=\< A_i^*,A_j^*\>
=\tfrac12(\de_{ij}-1/q)+b_i b_j.
}
Since $G^*$ is positive definite on $W$, we know that the $A_i^*$ are affinely independent.
We also recall that for $\gamma=\mathbf b$, \eqref{eq:E_gamma(i),q_i} gives a unique $\mcE_*$, up to $\mcH^n$-negligible sets.

\begin{proposition}[Minkowski identities]\label{s3:minkowski}
For the standard spherical cluster $\mcE_\ast$ we have
\eq{\label{s3:standard-integral}
nM_i^*
=(n-1)\sum_jL_{ij}A_j^*,
}
and also
\eq{\label{s3:trace}
n\mathscr F_{\mfv}(A^*)
=(n-1)\sum_{i,j}L_{ij}G_{ij}^*
=I_{*,\mbS^n}(\mfv).
}
\end{proposition}
\begin{proof}
For $u\in\mbR^{n+1}$, let $X_u$ be the restriction to $\mbS^n$ of the conformal vector field of Wang-Xia \cite[(3.1)]{WX19}.
More precisely, with $a$ as in \eqref{eq:standard-a}, we set
\eq{
X_u
\coloneqq V_u x-u,\qquad
Y_u
\coloneqq-X_u+V_u a-V_a u
=(1-V_a)u+V_u(a-x).
}
Note that both fields are tangent to $\mbS^n$, and for any $\tau\in T_x\mbS^n$,
\eq{
\<\ona_\tau X_u,\tau\>
=-\<\ona_\tau Y_u,\tau\>
=V_u\abs{\tau}^2.
}
Taking trace we get $\div_{\mbS^n}X_u
=-\div_{\mbS^n}Y_u=nV_u$.
On $\Si_{ij}^*$ we have $\< c_{ij},a\>=\< c_{ij},x\>=-b_{ij}$, thus
\eq{\label{eq:Y_u-nu_ij}
\<Y_u,\nu_{ij}\>
\overset{\eqref{eq:nu_ij-H_ij}}{=}&\big\langle Y_u,c_{ij}\big\rangle+b_{ij}\underbrace{\big\langle Y_u,x\big\rangle}_{=0}
=\< (1-V_a)u+V_u(a-x),c_{ij}\>\\
=&(1-V_a)\big\langle u,c_{ij}\big\rangle+V_u\underbrace{\big\langle a-x,c_{ij}\big\rangle}_{=0}
=-(1-V_a)\< A_{ij}^*,u\>,
}
where we have used $A_i^\ast=-c_i$ so that $A_{ij}^\ast=-c_{ij}$ for the last equality.
Integrating $-\div_{\mbS^n}Y_u$ over $\mcE_*(i)$ and using the Gauss-Green theorem (cf. \cite[Theorem 15.9]{Maggi12}), we find
\eq{
n\< M_i^*,u\>
=n\int_{\mcE_\ast(i)}V_u\rd V
=&-\int_{\mcE_\ast(i)}{\rm div}_{\mbS^n}Y_u\rd V
=-\sum_{j\neq i}\int_{\S^\ast_{ij}}\big\langle Y_u,\nu_{ij}\big\rangle\rd A\\
\overset{\eqref{eq:Y_u-nu_ij}}{=}&\sum_{j\ne i}w_{ij}^*\< A_{ij}^*,u\>
=(n-1)\sum_j L_{ij}\< A_j^*,u\> ,
}
which proves \eqref{s3:standard-integral}.

By Lemma \ref{s3:maximizer}, $\mathscr F_{\mfv}(A^*)=\sum_i\< A_i^*,M_i^*\>$.
Taking inner product both sides of \eqref{s3:standard-integral} with $A_i^*$ and then summing over $i$, we get
\eq{
n\mathscr F_{\mfv}(A^*)
=n\sum_i\big\langle A_i^\ast,M_i^\ast\big\rangle
=(n-1)\sum_{i,j}L_{ij}\big\langle A_i^\ast,A_j^\ast\big\rangle
=(n-1)\sum_{i,j}L_{ij}G_{ij}^\ast,
}
which proves the first equality in \eqref{s3:trace}. For the second, we integrate $\div_{\mbS^n}X_{A_i^*}$, by the Gauss-Green theorem again we find
\eq{
n\big\langle A_i^\ast,M_i^\ast\big\rangle
=\int_{\mcE_\ast(i)}{\rm div}_{\mbS^n}X_{A^\ast_i}\rd V
=\sum_{j\neq i}\int_{\S_{ij}^\ast}\big\langle X_{A^\ast_i},\nu_{ij}\big\rangle.
}
Summing over $i$ and noticing that (since $\nu_{ij}=-\nu_{ji}$ and $X_u$ is linear on $u$)
\eq{
\big\langle X_{A^\ast_i},\nu_{ij}\big\rangle+\big\langle X_{A^\ast_j},\nu_{ji}\big\rangle
=\big\langle X_{A^\ast_i}-X_{A^\ast_j},\nu_{ij}\big\rangle
=\big\langle X_{A^\ast_{ij}},\nu_{ij}\big\rangle,
}
and also that $X_{A_{ij}^*}=b_{ij}x+c_{ij}=\nu_{ij}$ on $\Si_{ij}^*$, we thus obtain
\eq{
n\sum_i\< A_i^*,M_i^*\>
=\sum_{i<j}\int_{\S^\ast_{ij}}1\rd A
=\sum_{i<j}\abs{\Si_{ij}^*}
=I_{*,\mbS^n}(\mfv),
}
which proves \eqref{s3:trace} and completes the proof.
\end{proof}

\section{The moment inequality}\label{s3:section}

Fix $\mfv\in\mcV_{\mbS^n}$. Throughout this section, $A$ denotes the $q\times(n+1)$ matrix whose $i$th row is $A_i^{\mathsf T}$, such that $\sum_i A_i=0$. We write $\langle A,C\rangle=\operatorname{tr}(A^{\mathsf T}C)$ for the Frobenius inner product.

\subsection{Smooth approximation of the support functional}\label{sec:smoothing}
For $\gamma\in W$, let $q_i(x)=-\< A_i,x\>+\gamma_i$ be as in \eqref{eq:E_gamma(i),q_i}. Motivated by Brendle's approximation of convex polytopes
by smooth domains \cite[Section 3]{Brendle24}, we regularize $-\mathcal J_A(\gamma)$ in \eqref{defn:mcJ_A} by replacing $-\min_i q_i$ with a smooth maximum. More precisely, for $\beta>0$, we set
\eq{\label{s3:smooth-support}
J_\beta(A,\gamma)
\coloneqq\int_{\mbS^n}\frac1\beta\log\sum_i e^{-\beta q_i(x)}\,\rd V
+\<\gamma,\mfv\>.
}
Factoring out $e^{-\beta\min_i q_i}$, we get $\frac1\beta\log\sum_ie^{-\beta q_i(x)}=-\min_iq_i(x)+\frac1\beta\log\sum_ie^{-\beta(q_i-\min_iq_i(x))}$. Since $q_i-\min_iq_i(x)\geq0$ and there exists at least some $k$ such that $q_k(x)=\min_iq_i(x)$, we have $1\leq\sum_ie^{-\beta(q_i-\min_iq_i)}\leq q$. It follows that
\eq{
0
\leq\frac1\beta\log\sum_ie^{-\beta q_i}+\min_iq_i
\leq\frac{\log q}\beta.
}
Integrating over $\mbS^n$, we thus find
\eq{\label{s3:approx}
0
\leq J_\beta(A,\gamma)+\mathcal J_A(\gamma)
\leq\frac{\abs{\mbS^n}\log q}{\beta}.
}
On $\overline{\mbB}$, we define the weights $p_i>0$ and the $q\times q$ matrix $M_\beta$ by letting
\eq{\label{s2:weight}
p_i(x)
\coloneqq\frac{e^{-\beta q_i(x)}}{\sum_j e^{-\beta q_j(x)}},\qquad
M_\beta
\coloneqq\beta\big({\rm diag}(p)-pp^{\mathsf T}\big).
}
For $z\in\mbR^q$, ${\rm diag}(z)$ denotes the diagonal matrix with diagonal entries $z_1,\ldots,z_q$. Clearly, $\sum_i p_i=1$. For any $x\in\mbS^n$ at which $q_k(x)<q_j(x)$ for all $j\ne k$, we have
\eq{
p_i(x)
=\frac{e^{-\beta(q_i(x)-q_k(x))}}{1+\sum_{j\ne k}e^{-\beta(q_j(x)-q_k(x))}}
\ra\de_{ik}\quad\text{as }\beta\ra\infty.
}
Thus $p_i$ provides a smooth approximation of the indicator function $\chi_{\mcE_\gamma(i)}$ away from points where the minimum is attained more than once.

For $z\in\mbR^q$ set $\phi_\beta(z)\coloneqq\frac1\beta\log\sum_i e^{\beta z_i}$. Since $(Ax-\gamma)_i=-q_i(x)$, we obtain
\eq{\label{eq:p-M-grad-Hess}
p(x)
=\na_z\phi_\beta(Ax-\gamma),\quad
M_\beta(x)
=\na_z^2\phi_\beta(Ax-\gamma).
}
Equivalently, we can write the Hessian as
\eq{\label{s3:pair}
M_\beta
=\beta\sum_{i<j}p_i p_j(e_i-e_j)(e_i-e_j)^{\mathsf T}.
}
In particular, for any $z\in\mbR^q$ we have $\big\langle M_\beta z,z\big\rangle=\beta\sum_{i<j}p_ip_j(z_i-z_j)^2$, so that $\ker M_\beta=\mbR\one$, and $M_\beta$ is positive definite on $W$.

\begin{lemma}\label{s3:assignment-variations}
For each $\beta>0$, there exists a unique $\gamma\in W$ such that the weights $p_i$ defined in \eqref{s2:weight} satisfy
\eq{\label{s3:constraint}
\int_{\mbS^n}p_i\,\rd V
=v_i,\quad i=1,\ldots,q.
}
We denote this $\gamma$ by $\gamma_\beta(A)$.
It is the unique minimizer of $J_\beta(A,\cdot)$ on $W$ and depends smoothly on $A$. Moreover, $\gamma_\beta(A)\ra\mathbf b$ as $(\beta,A)\ra(\infty,A^*)$.
\end{lemma}

\begin{proof}
By \eqref{eq:dual-bound} and \eqref{s3:approx}, we have
\eq{
J_\beta(A,\gamma)
\geq\frac{\min_i v_i}{\sqrt{q}}\abs{\gamma},\qquad \gamma\in W.
}
Thus $J_\beta(A,\cdot)$ is coercive on $W$, uniformly in $A$ and $\beta$, and attains its minimum there. Differentiating with respect to $\gamma$ and using \eqref{eq:p-M-grad-Hess}, we obtain
\eq{
\na_\gamma J_\beta=\mfv-\int_{\mbS^n}p\,\rd V\in W,\qquad
\na_\gamma^2 J_\beta=\int_{\mbS^n}M_\beta\,\rd V.
}
By \eqref{s3:pair}, $\na_\gamma^2 J_\beta$ is positive definite on $W$.
Hence $J_\beta(A,\cdot)$ is strictly convex on $W$ and its minimizer is unique.
As in \eqref{eq:J_A-W-W^perp}, at the minimizer we have $\na_\gamma J_\beta\in W\cap W^\perp=\{0\}$, which gives
\eqref{s3:constraint} componentwise.
Conversely, any $\gamma\in W$ satisfying \eqref{s3:constraint} is a critical point of $J_\beta(A,\cdot)$ and hence coincides with the minimizer.

The map $(A,\gamma)\mapsto\na_\gamma J_\beta(A,\gamma)$ is smooth and takes values in $W$. Its derivative with respect to $\gamma$ is the restriction of $\na_\gamma^2 J_\beta$ to $W$, which is positive definite and hence invertible as a linear map from $W$ to itself.
Applying the implicit function theorem to
$\na_\gamma J_\beta(A,\gamma)=0$, we conclude that $\gamma_\beta(A)$ depends smoothly on $A$.

Finally, since $\gamma_\beta(A)$ is the minimizer, we have
\eq{
-\mathcal J_A(\gamma_\beta(A))
\overset{\eqref{s3:approx}}{\leq}J_\beta(A,\gamma_\beta(A))
\leq J_\beta(A,\mathbf b)
\overset{\eqref{s3:approx}}{\leq}-\mathcal J_A(\mathbf b)+\frac{\abs{\mbS^n}\log q}{\beta}.
}
Thus \eqref{eq:dual-bound} implies that $\gamma_\beta(A)$ remains bounded as $(\beta,A)\ra(\infty,A^*)$.
Let $\bar\gamma$ be any limit point of $\gamma_\beta(A)$ as $(\beta,A)\ra(\infty,A^*)$.
By continuity of $\mathcal J_A(\gamma)$ in $(A,\gamma)$, passing to the limit along a corresponding sequence gives
\eq{\label{ineq:J_A-bar-gamma-b}
\mathcal J_{A^*}(\bar\gamma)
\geq\mathcal J_{A^*}(\mathbf b).
}

For the reverse inequality in \eqref{ineq:J_A-bar-gamma-b}, recall that
$A_i^*=-c_i$ and $\abs{\mcE_\ast(i)}=v_i$. Thus, for any $\gamma\in W$,
\eq{
\mathcal J_{A^\ast}(\gamma)
=\sum_i\int_{\mcE_\ast(i)}\left(\min_j\left(\big\langle c_j,x\big\rangle+\gamma_j\right)-\gamma_i\right)\rd V
\leq\sum_i\int_{\mcE_\ast(i)}\big\langle c_i,x\big\rangle\rd V
=\mathcal J_{A^\ast}(\mathbf b),
}
where the last equality follows from the fact that $\min_j\left(\big\langle c_j,x\big\rangle+b_j\right)=\big\langle c_i,x\big\rangle+b_i$ on $\mcE_\ast(i)$.
By Lemma \ref{s3:maximizer}, $\mathbf b$ is the unique maximizer of $\mathcal J_{A^*}$ on $W$. Thus every limit point equals $\mathbf b$, and hence $\gamma_\beta(A)\ra\mathbf b$ as $(\beta,A)\ra(\infty,A^*)$.
\end{proof}

\subsection{Concavity along a segment of Gram matrices}\label{sec:gram-path}

We let $G=AA^{\mathsf T}$ and $G^*=A^*(A^*)^{\mathsf T}$. For $t\in[0,1]$, set
\eq{
G(t)
=(1-t)G^*+tG.
}
Note that $G(t)\one=0$ and by \eqref{eq:MN-Gram-identity}, we have for any $\xi\in W$ that
\eq{
\xi^{\mathsf T}G(t)\xi
=(1-t)\left(\tfrac12\abs{\xi}^2+\<\mathbf b,\xi\>^2\right)+t\abs{A^{\mathsf T}\xi}^2
\geq\frac{1-t}{2}\abs{\xi}^2.
}
Thus $G(t)$ is positive definite on $W$ for $t<1$.

Regarding $A^*$ as a linear map from $\mbR^{n+1}$ to $W$, we can then define
\eq{\label{defn:A(t)}
A(t)
\coloneqq G(t)^{1/2}(G^*)^{-1/2}A^*,
}
where all matrix powers are taken on $W$, and consider the functional
\eq{
h(t)
\coloneqq\mathscr F_{\mfv}(A(t)).
}
Our goal is to prove that $h$ is concave on $[0,1]$, or equivalently, that $\mathscr F_{\mfv}$ is concave along the segment of Gram matrices from $G^*$ to $G$. Before we prove this fact, let us first collect some basic properties of $A(t)$ and $h(t)$.

First of all, it is clear that $A(t)$ is smooth on $[0,1)$ and continuous on $[0,1]$.
Moreover, we have $A(0)=A^*$ and
\eq{
A(t)A(t)^{\mathsf T}
=G(t)^{1/2}(G^*)^{-1/2}G^*(G^*)^{-1/2}G(t)^{1/2}
=G(t).
}
In particular, for $t<1$ and $0\ne\xi\in W$, we have
\eq{
\Abs{\sum_i\xi_i A_i(t)}^2
=\abs{A(t)^{\mathsf T}\xi}^2
=\xi^{\mathsf T}G(t)\xi>0.
}
Thus the vectors $A_i(t)$ are affinely independent.

At $t=1$ the two families $A(1)$ and $A$ have the same Gram matrix, so they differ by an orthogonal transformation. Rotating the partitions in \eqref{s3:assignment} now gives $h(1)=\mathscr F_{\mfv}(A)$.
Moreover, $\abs{M_i(\mcE)}\le v_i$ implies readily that
\eq{
\abs{\mathscr F_{\mfv}(A)-\mathscr F_{\mfv}(\widehat A)}
\leq\sum_i v_i\abs{A_i-\widehat A_i},
}
and in turn, we see that $h$ is continuous on $[0,1]$.

For a fixed $\beta>0$, along the path \eqref{defn:A(t)} we write for simplicity
\eq{
\gamma(t)
=\gamma_\beta(A(t)),\qquad h_\beta(t)=J_\beta(A(t),\gamma(t)).
}
By Lemma \ref{s3:assignment-variations}, $h_\beta$ is smooth for $t<1$ and continuous at $1$. For $t<1$, the dual formula in Lemma~\ref{s3:maximizer} gives $h(t)=-\max_{\gamma\in W}\mathcal J_{A(t)}(\gamma)$.
Taking the minima of the lower and upper bounds for $J_\beta$ in \eqref{s3:approx} and using continuity at $1$, we thus obtain
\eq{\label{s3:uniform}
0
\leq h_\beta(t)-h(t)
\leq\frac{\abs{\mbS^n}\log q}{\beta}
\quad\forall 0\leq t\leq1.
}

Since $G(t)$ is affine in $t$, we have
$\abs{A_{ij}(t)}^2=(1-t)\abs{A_{ij}^*}^2+t\abs{A_{ij}}^2$.
Differentiating for $0\le t<1$, we obtain
\eq{\label{eq:squared-distances}
2\<A_{ij}(t),A_{ij}'(t)\>
=\abs{A_{ij}}^2-\abs{A_{ij}^*}^2,\qquad
\<A_{ij}(t),A_{ij}''(t)\>
=-\abs{A_{ij}'(t)}^2.
}

Along the path \eqref{defn:A(t)}, for $0\le t<1$ and $x\in\overline{\mbB}$, by \eqref{eq:p-M-grad-Hess} we have
\eq{
p(t,x)
=\na_z\phi_\beta(A(t)x-\gamma(t)),\quad
M_\beta(t,x)
=\na_z^2\phi_\beta(A(t)x-\gamma(t)).
}
By \eqref{defn:A(t)}, $A(t)$ maps $\mbR^{n+1}$ into $W$, and by Lemma \ref{s3:assignment-variations}, $\gamma(t)\in W$. Thus, for each fixed $x$, the curve $t\mapsto A(t)x-\gamma(t)$
takes values in $W$, and so does its derivative $A'(t)x-\gamma'(t)$.

Suppressing the arguments $(t,x)$ of $p$ and $M_\beta$, we obtain by the chain rule
\eq{\label{eq:p_tp-D_xp}
\p_t p
=M_\beta\big(A'(t)x-\gamma'(t)\big),\quad
D_xp
=M_\beta A(t).
}
Differentiating the volume constraints \eqref{s3:constraint} with respect to $t$ gives
\eq{\label{s3:volume-constraint}
\int_{\mbS^n}M_\beta\big(A'(t)x-\gamma'(t)\big)\,\rd V
=\int_{\mbS^n}\p_t p\,\rd V=0.
}
We write $D$ for the spatial derivative.
For a smooth $W$-valued map $v$ on $\overline{\mbB}$, we set
\eq{
\mcB_\beta(v)
=\int_{\mbS^n}\<M_\beta v,v\>\,\rd V,\quad
\mcD_\beta(v)
=\int_{\mbB}\<M_\beta Dv,Dv\>\,\rd x.
}

When we differentiate \eqref{s3:smooth-support} along the path, the terms involving $\gamma'(t)$ cancel by \eqref{s3:constraint}.
For the second derivative, we use \eqref{s3:volume-constraint} to write
\eq{
\int_{\mbS^n}\<A'(t)x,\p_t p\>\,\rd V
=\int_{\mbS^n}\<A'(t)x-\gamma'(t),\p_t p\>\,\rd V
=\mcB_\beta\big(A'(t)x-\gamma'(t)\big).
}
Thus
\eq{\label{s3:second}
h_\beta'(t)
&=\int_{\mbS^n}\<A'(t)x,p\>\,\rd V,\\
h_\beta''(t)
&=\int_{\mbS^n}\<A''(t)x,p\>\,\rd V+\mcB_\beta\big(A'(t)x-\gamma'(t)\big).
}
By the divergence theorem, $Dp=M_\beta A(t)$ and \eqref{s3:pair}, we have
\eq{
\int_{\mbS^n}\<A''(t)x,p\>\,\rd V
&=\int_{\mbB}\<A''(t),M_\beta A(t)\>\,\rd x\\
&=\beta\int_{\mbB}\sum_{i<j}p_i p_j\<A_{ij}''(t),A_{ij}(t)\>\,\rd x\\
&\overset{\eqref{eq:squared-distances}}{=}-\beta\int_{\mbB}\sum_{i<j}p_i p_j\abs{A'_{ij}(t)}^2\,\rd x
=-\mcD_\beta\big(A'(t)x\big).
}
Substituting into \eqref{s3:second}, we obtain
\eq{\label{s3:smooth-concavity}
h_\beta''(t)
=\mcB_\beta\big(A'(t)x-\gamma'(t)\big)-\mcD_\beta\big(A'(t)x\big).
}
Since $\gamma'(t)$ is independent of $x$, subtracting it does not change
the Dirichlet energy. Thus, by \eqref{s3:volume-constraint}, to prove
concavity it suffices to show that $\mcB_\beta(v)\le\mcD_\beta(v)$
whenever $\int_{\mbS^n}M_\beta v\,\rd V=0$.

\subsection{The first Steklov eigenvalue and a sharp trace inequality}\label{s2:section}

Fix $A$ as above, $\gamma\in W$ and $\beta>0$. For $M_\beta$ given by \eqref{s2:weight}, we consider the $W$-valued Steklov problem
\eq{\label{defn:steklov-pb}
\begin{cases}
\div(M_\beta Dv)
=0\quad&\text{in }\mbB,\\
\p_\nu v
=\si v\quad&\text{on }\mbS^n.
\end{cases}
}
Integrating by parts, we see that the weak formulation of \eqref{defn:steklov-pb} is
\eq{
\int_{\mbB}\<M_\beta Dv,D\varphi\>\,\rd x
=\si\int_{\mbS^n}\<M_\beta v,\varphi\>\,\rd V,\quad\forall\varphi\in H^1(\mbB;W).
}
Letting $\varphi=v$, we obtain $\mcD_\beta(v)=\si\mcB_\beta(v)$. Since $M_\beta$ is uniformly positive definite on $W$, the zero eigenspace consists precisely of the constant maps. For $\si>0$, taking $\varphi=\xi$ be a constant map yields
\eq{
\big\langle \int_{\mbS^n}M_\beta v\,\rd V,\xi\big\rangle
=0\quad\forall\xi\in W,
}
and hence $\int_{\mbS^n}M_\beta v\,\rd V=0$ since $M_\beta v\in W$. Thus, along the path \eqref{defn:A(t)}, the constraint \eqref{s3:volume-constraint} means precisely that the affine map $x\mapsto A'(t)x-\gamma'(t)$ is orthogonal to the zero eigenspace in the $M_\beta$-weighted boundary inner product.

Let $v\in H^1(\mbB;W)$ satisfy $\int_{\mbS^n}M_\beta v\,\rd V=0$ and set
$\bar v=\fint_{\mbB}v\,\rd x\in W$. Then
\eq{
\left(\int_{\mbS^n}M_\beta\,\rd V\right)\bar v
=-\int_{\mbS^n}M_\beta(v-\bar v)\,\rd V.
}
Since the matrix on the left is positive definite on $W$ and $M_\beta$ is bounded,
the Cauchy--Schwarz inequality, the trace theorem and the usual Poincar\'e
inequality on $\mbB$ give
\eq{
\abs{\bar v}
\leq C\norm{v-\bar v}_{L^2(\mbS^n)}
\leq C\norm{v-\bar v}_{H^1(\mbB)}
\leq C\norm{Dv}_{L^2(\mbB)}.
}
By the triangle inequality and the uniform positivity of $M_\beta$ on $W$,
\eq{
\norm{v}_{H^1(\mbB)}
\leq\norm{v-\bar v}_{H^1(\mbB)}+\abs{\mbB}^{1/2}\abs{\bar v}
\leq C\norm{Dv}_{L^2(\mbB)}
\leq C\mcD_\beta(v)^{1/2}.
}
Here $C$ may depend on $M_\beta$. This coercivity estimate and compactness of the trace into $L^2(\mbS^n;W)$ yield the Rayleigh--Ritz characterization of the first positive eigenvalue
\eq{\label{defn:steklov-sigma_1}
\si_1
=\min\left\{\frac{\mcD_\beta(v)}{\mcB_\beta(v)}: v\in H^1(\mbB;W),\quad
\mcB_\beta(v)>0,\quad
\int_{\mbS^n}M_\beta v\,\rd V=0\right\}.
}

\begin{theorem}\label{s2:steklov}
For the $W$-valued Steklov problem \eqref{defn:steklov-pb}, one has $\si_1\ge1$.
\end{theorem}

We prove Theorem \ref{s2:steklov} by excluding eigenvalues in $(0,1)$ via the following matrix-weighted Reilly formula.

\begin{proposition}\label{s2:reilly-prop}
Suppose that $u\in C^\infty(\overline{\mbB};W)$ solves $\div(M_\beta Du)=0$ in $\mbB$. Set $\Phi(x)=(1-\abs{x}^2)/2$ and $T=Du\,A^{\mathsf T}+A(Du)^{\mathsf T}$. Then
\eq{\label{s2:harmonic-reilly}
\mcB_\beta(\p_\nu u)-\mcD_\beta(u)
=\int_{\mbB}\Phi\left(
\bignorm{M_\beta^{1/2}D^2u}^2
+\tfrac{\beta}{2}\bignorm{M_\beta^{1/2}TM_\beta^{1/2}}^2
\right)\,\rd x,
}
where $\norm{\cdot}$ denotes the Hilbert--Schmidt norm and $(M_\beta^{1/2}D^2u)(\xi,\eta)=M_\beta^{1/2}\big(D^2u(\xi,\eta)\big)$.
\end{proposition}

\begin{proof}
Recall that Qiu-Xia \cite{QX15} extended Reilly's formula \cite[(14)]{Reilly77} to include a scalar weight. Our proof is motivated by the way Xia-Xiong \cite{XX24} applied this weighted formula to the Steklov problem.

We test $\div(M_\beta Du)=0$ with $(Du)x$.
Since $(Du)x=\p_\nu u$ on $\mbS^n$, integration by parts gives
\eq{
\int_{\mbB}\<M_\beta Du,D((Du)x)\>\,\rd x
=\int_{\mbS^n}\<M_\beta\p_\nu u,(Du)x\>\,\rd V
=\mcB_\beta(\p_\nu u).
}
Since $D((Du)x)=Du+D^2u(x,\cdot)$ and $\na\Phi=-x$, we obtain
\eq{\label{s2:general}
\mcB_\beta(\p_\nu u)-\mcD_\beta(u)
=-\int_{\mbB}\<Du,M_\beta D^2u(\na\Phi,\cdot)\>\,\rd x.
}

Fix $\xi\in\mbR^{n+1}$ and write $D_\xi u=(Du)\xi$. By \eqref{s2:weight} and $Dp=M_\beta A$,
\eq{
M_\beta
=\beta{\rm diag}(p)(I_q-\one p^{\mathsf T}),\quad
D_\xi p=M_\beta A\xi
=\beta{\rm diag}(p)\big(A\xi-\<p,A\xi\>\one\big).
}
Differentiating the first identity in the direction $\xi$ and using the second, we obtain
\eq{
D_\xi M_\beta
&=\beta{\rm diag}(D_\xi p)(I_q-\one p^{\mathsf T})
-\beta p(D_\xi p)^{\mathsf T}\\
&=\beta\big({\rm diag}(A\xi)-\<p,A\xi\>I_q-p(A\xi)^{\mathsf T}\big)M_\beta.
}
We now differentiate $\div(M_\beta Du)=0$ along $\xi$. Since ${\rm diag}(A\xi)$ is constant, we find
\eq{
\div\big(M_\beta D(D_\xi u)\big)
&=-\div\big((D_\xi M_\beta)Du\big)\\
&=\beta\div\big(\<p,A\xi\>M_\beta Du\big)
+\beta\div\big(p(A\xi)^{\mathsf T}M_\beta Du\big).
}
Since $M_\beta$ is symmetric and $\div(M_\beta Du)=0$, the product rule gives
\eq{
\div\big(\<p,A\xi\>M_\beta Du\big)
&=M_\beta Du\,\na\<p,A\xi\>+\<p,A\xi\>\div(M_\beta Du)
=M_\beta Du(Dp)^{\mathsf T}A\xi,\\
\div\big(p(A\xi)^{\mathsf T}M_\beta Du\big)
&=Dp(Du)^{\mathsf T}M_\beta A\xi+p(A\xi)^{\mathsf T}\div(M_\beta Du)
=Dp(Du)^{\mathsf T}M_\beta A\xi.
}
Substituting these expressions and using $Dp=M_\beta A$, we obtain
\eq{\label{s2:operator}
\div\big(M_\beta D(D_\xi u)\big)
&=\beta\big(M_\beta Du(Dp)^{\mathsf T}+Dp(Du)^{\mathsf T}M_\beta\big)A\xi\\
&=\beta M_\beta\big(Du\,A^{\mathsf T}+A(Du)^{\mathsf T}\big)M_\beta A\xi
=\beta M_\beta TM_\beta A\xi.
}

We then test \eqref{s2:operator} with $\Phi D_\xi u$. Since $\Phi=0$ on $\mbS^n$ and $D(D_\xi u)=D^2u(\cdot,\xi)$, integration by parts gives
\eq{
-\int_{\mbB}\<D_\xi u,M_\beta D^2u(\na\Phi,\xi)\>\,\rd x
=\int_{\mbB}\Phi\bignorm{M_\beta^{1/2}D(D_\xi u)}^2\,\rd x+\beta\int_{\mbB}\Phi\<D_\xi u,M_\beta TM_\beta A\xi\>\,\rd x.
}
Summing over $\xi$ in an arbitrary orthonormal basis of $\mbR^{n+1}$ and using \eqref{s2:general}, we obtain
\eq{
\mcB_\beta(\p_\nu u)-\mcD_\beta(u)
=\int_{\mbB}\Phi\left(\bignorm{M_\beta^{1/2}D^2u}^2+\beta\<Du,M_\beta TM_\beta A\>\right)\,\rd x.
}
Finally, since $M_\beta TM_\beta$ is symmetric,
\eq{
\<Du,M_\beta TM_\beta A\>
=\<M_\beta TM_\beta,Du\,A^{\mathsf T}\>
=\tfrac12\<M_\beta TM_\beta,T\>
=\tfrac12\bignorm{M_\beta^{1/2}TM_\beta^{1/2}}^2,
}
which in turn implies \eqref{s2:harmonic-reilly}.
This completes the proof.
\end{proof}

\begin{proof}[Proof of Theorem \ref{s2:steklov}]
Let $v$ be an eigenfunction corresponding to $\si_1$. Since $M_\beta$ is smooth and uniformly positive definite on $W$, standard elliptic regularity for the Robin problem gives $v\in C^\infty(\overline{\mbB};W)$.
Using $\p_\nu v=\si_1v$ and $\mcD_\beta(v)=\si_1\mcB_\beta(v)$ in Proposition \ref{s2:reilly-prop}, we obtain
\eq{
0\le\mcB_\beta(\p_\nu v)-\mcD_\beta(v)
=\si_1^2\mcB_\beta(v)-\mcD_\beta(v)
=(\si_1-1)\mcD_\beta(v).
}
Since $v$ is nonconstant, $\mcD_\beta(v)>0$, and hence $\si_1\ge1$.
\end{proof}

\begin{remark}
\normalfont
If $A\ne0$, we choose orthonormal coordinates in $\mbR^{n+1}$ such that $Ae_1\ne0$ and set $v(x)=x_1Ae_2-x_2Ae_1$. Since $Dp=M_\beta A$, we have
\eq{
\div(M_\beta Dv)
=\p_1(M_\beta Ae_2)-\p_2(M_\beta Ae_1)
=\p_1\p_2p-\p_2\p_1p
=0.
}
If $A=0$, then $M_\beta$ is constant and $v(x)=x_1\xi$ solves the same equation for any $0\ne\xi\in W$. In both cases $v$ is a nonzero linear map, so $\p_\nu v=v$ on $\mbS^n$. Thus $1$ is an eigenvalue of
\eqref{defn:steklov-pb}, and Theorem \ref{s2:steklov} gives $\si_1=1$.
\end{remark}

\subsection{The tangent at the standard cluster}\label{sec:tangent}

\begin{proposition}\label{s3:support}
For all vectors $A_i\in\mbR^{n+1}$ with $\sum_i A_i=0$,
\eq{\label{s3:support-formula}
2n \mathscr F_{\mfv}(A)
\leq I_{*,\mbS^n}(\mfv)+(n-1)\sum_{i,j}L_{ij}\big\langle A_i,A_j\big\rangle.
}
Equality holds if and only if $\big\langle A_i,A_j\big\rangle=G^*_{ij}$ for every $i,j$.
\end{proposition}

\begin{proof}
For $0\le t<1$, the map $v(x)=A'(t)x-\gamma'(t)$ satisfies $\int_{\mbS^n}M_\beta v\,\rd V=0$ by \eqref{s3:volume-constraint}.
Hence Theorem \ref{s2:steklov} yields
\eq{
\mcB_\beta\big(A'(t)x-\gamma'(t)\big)
=\mcB_\beta(v)\le\mcD_\beta(v)=\mcD_\beta\big(A'(t)x\big).
}
By \eqref{s3:smooth-concavity} and continuity at $1$, $h_\beta$ is concave on $[0,1]$, and so is $h$ by \eqref{s3:uniform}. In particular,
\eq{\label{s3:tangent}
h_\beta(1)
\leq h_\beta(0)+h_\beta'(0).
}

To compute the limiting slope, we recall from Lemma \ref{lem:standard-geometry} and \eqref{eq:standard-a-2} that
\eq{
f_i(a)
=\<c_i,a\>+b_i=0,\quad i=1,\ldots,q.
}
Since each $f_i$ is affine, for $x\in\mbS^n$ and $0<s\leq1$ we have
\eq{
f_i\big(a+s(x-a)\big)
=(1-s)f_i(a)+s f_i(x)=s f_i(x).
}
Thus the same indices attain the minimum at $a+s(x-a)$ as at $x$. The resulting partition of $\mbB$ is the radial extension of $\mcE_*$ with vertex $a$. Its cells and relatively open common faces are given by
\eq{\label{s3:radial-cells}
C_i
&=\{x\in\mbB:f_i(x)<f_j(x)\ \text{for all }j\neq i\},\\
F_{ij}
&=\{x\in\mbB:f_i(x)=f_j(x),\quad
f_i(x)<f_k(x)\ \text{for all }k\notin\{i,j\}\}.
}

As $(t,\beta)\ra(0,\infty)$, we have $A(t)\ra A^*$ and by Lemma \ref{s3:assignment-variations}, $\gamma_\beta(A(t))\ra\mathbf b$. Since $A_i^*=-c_i$, it follows that $q_i(x)=-\<A_i(t),x\>+\gamma_i(t)\ra f_i(x)$. For each $i\ne j$, the set $\{f_i=f_j\}$ is an affine hyperplane. Hence the minimum of the $f_i$ is attained at a unique index almost everywhere in $\mbB$ and on $\mbS^n$.
At each such point $x$, if $k$ is the minimizing index, then $q_j(x)-q_k(x)\ra f_j(x)-f_k(x)>0$ for every $j\ne k$. It follows from \eqref{s2:weight} that
\eq{\label{s3:indicator-limit}
p_i\ra\chi_{C_i}\quad\text{a.e.\ in }\mbB,\quad
p_i\ra\chi_{\mcE_*(i)}\quad\text{a.e.\ on }\mbS^n.
}

Fix $i$. Taking the $i$th row of the second identity in \eqref{eq:p_tp-D_xp} and using \eqref{s2:weight}, we obtain
\eq{\label{s3:weight-gradient}
\na p_i
=\beta p_i\big(A_i(t)-\sum_j p_j A_j(t)\big)
=\sum_{j\ne i}\beta p_i p_j A_{ij}(t).
}
Let $\zeta\in C^\infty(\overline{\mbB})$. Multiplying \eqref{s3:weight-gradient} by $\zeta$ and integrating by parts, we obtain
\eq{\label{s3:gradient-limit}
\sum_{j\ne i}A_{ij}(t)\int_{\mbB}\zeta\,\beta p_i p_j\,\rd x
&=\int_{\mbB}\zeta\,\na p_i\,\rd x\\
&=\int_{\mbS^n}\zeta p_i x\,\rd V-\int_{\mbB}p_i\na\zeta\,\rd x\\
&\ra\int_{\mcE_*(i)}\zeta x\,\rd V-\int_{C_i}\na\zeta\,\rd x,
}
where the limit follows from \eqref{s3:indicator-limit} and the dominated
convergence theorem since $0\le p_i\le1$.

By \eqref{s3:radial-cells}, $\p C_i$ consists of $\mcE_*(i)$ and the faces $F_{ij}$, $j\ne i$, up to an $\mcH^n$-null set. The outer unit normal is $x$ on $\mcE_*(i)$, while on $F_{ij}$ it is $c_{ij}/\abs{c_{ij}}=-A_{ij}^*/\abs{A_{ij}^*}$, since $f_i-f_j<0$ in $C_i$ and $\na(f_i-f_j)=c_{ij}$. The divergence theorem on $C_i$ therefore gives
\eq{\label{s3:cell-divergence}
\int_{C_i}\na\zeta\,\rd x
=\int_{\mcE_*(i)}\zeta x\,\rd V-\sum_{j\ne i}\frac{A_{ij}^*}{\abs{A_{ij}^*}}\int_{F_{ij}}\zeta\,\rd\mcH^n.
}
Substituting \eqref{s3:cell-divergence} into \eqref{s3:gradient-limit} cancels the spherical boundary term. Taking inner products with $A_{ik}(t)$, $k\ne i$, gives a linear system with coefficient matrix
$\big(\<A_{ij}(t),A_{ik}(t)\>\big)_{j,k\ne i}$. Since the $A_i^*$ are affinely independent, the vectors $A_{ij}^*$,
$j\ne i$, are linearly independent. Hence this Gram matrix has an invertible limit, and continuity of matrix inversion gives
\eq{\label{s3:face-limit}
\int_{\mbB}\zeta\,\beta p_i p_j\,\rd x
\ra\frac1{\abs{A_{ij}^*}}\int_{F_{ij}}\zeta\,\rd\mcH^n .
}
Taking $\zeta=1$ in \eqref{s3:cell-divergence} and using \eqref{s3:standard-integral} and \eqref{defn:L_ij}, we find
\eq{\label{s3:face-moments}
\sum_{j\neq i}\frac{\mcH^n(F_{ij})}{\abs{A_{ij}^*}}A_{ij}^*
=M_i^*=\frac1n\sum_{j\ne i}w_{ij}^*A_{ij}^*.
}
Comparing coefficients in \eqref{s3:face-moments} gives the first identity in
\eqref{s3:weight-limits}. For the second, we integrate \eqref{s3:pair} over $\mbB$ and apply \eqref{s3:face-limit} with $\zeta=1$.
\eq{\label{s3:weight-limits}
\frac{\mcH^n(F_{ij})}{\abs{A_{ij}^*}}
=\frac{w_{ij}^*}{n}\quad\forall i<j,\text{ and }\int_{\mbB}M_\beta\,\rd x\ra\frac{n-1}{n}L.
}

Applying the divergence theorem to the first identity in \eqref{s3:second} and using \eqref{eq:p_tp-D_xp}, we obtain
\eq{\label{s3:slope-limit}
2h_\beta'(t)
=2\int_{\mbB}\<M_\beta A(t),A'(t)\>\,\rd x
=\Big\langle \int_{\mbB}M_\beta\,\rd x,G-G^*\Big\rangle
\ra\frac{n-1}{n}\<L,G-G^*\>,
}
where we used the symmetry of $M_\beta$, $(A(t)A(t)^{\mathsf T})'=G-G^*$ and \eqref{s3:weight-limits}. Letting $\beta\ra\infty$ in \eqref{s3:tangent} and using \eqref{s3:uniform} and \eqref{s3:slope-limit} at $t=0$, we thus obtain
\eq{
2nh(1)\leq 2nh(0)+(n-1)\<L,G-G^*\>
\overset{\eqref{s3:trace}}{=}I_{*,\mbS^n}(\mfv)+(n-1)\<L,G\>.
}
Since $h(1)=\mathscr F_{\mfv}(A)$, this proves \eqref{s3:support-formula}.

To study the equality case, we perturb the affine map in the interior of $\mbB$ while keeping its boundary values fixed. For any
$\eta\in C_c^\infty(\mbB)$, set
\eq{
\psi(x)
=\eta(x)(A^*x-\mathbf b),\quad
v(x)
=A'(t)x-\gamma'(t)+\psi(x).
}
Since $\psi=0$ on $\mbS^n$, \eqref{s3:volume-constraint} gives $\int_{\mbS^n}M_\beta v\,\rd V=0$. Applying Theorem \ref{s2:steklov} to $v$, we obtain
\eq{
\mcB_\beta\big(A'(t)x-\gamma'(t)\big)
=\mcB_\beta(v)\le\mcD_\beta(v)=\mcD_\beta\big(A'(t)x+\psi\big).
}
By \eqref{s3:smooth-concavity} and \eqref{s3:pair},
\eq{
h_\beta''(t)
&\leq\mcD_\beta\big(A'(t)x+\psi\big)-\mcD_\beta\big(A'(t)x\big)\\
&=\sum_{i<j}\int_{\mbB}\beta p_i p_j
\big(2\<A_{ij}'(t),\na\psi_{ij}\>+\abs{\na\psi_{ij}}^2\big)\,\rd x .
}
By \eqref{s3:radial-cells}, $\big\langle A_{ij}^*,x\big\rangle=b_{ij}$ on $F_{ij}$, so $\na\psi_{ij}=\eta A_{ij}^*$. Since $A_{ij}'(t)\ra A_{ij}'(0)$, we apply \eqref{s3:face-limit} to the components of $\na\psi_{ij}$ and to $\abs{\na\psi_{ij}}^2$. Using \eqref{eq:squared-distances}, we obtain
\eq{
\limsup_{(t,\beta)
\ra(0,\infty)}h_\beta''(t)
\leq\sum_{i<j}\frac1{\abs{A_{ij}^*}}\int_{F_{ij}}\Big(\eta\big(\abs{A_{ij}}^2-\abs{A_{ij}^*}^2\big)+\eta^2\abs{A_{ij}^*}^2\Big)\,\rd\mcH^n .
}
The faces $F_{ij}$ are disjoint, and the restrictions of $C_c^\infty(\mbB)$ are dense in $L^2(\bigcup_{i<j}F_{ij},\mcH^n)$.
We may therefore approximate the minimizing value $-(\abs{A_{ij}}^2-\abs{A_{ij}^*}^2)/(2\abs{A_{ij}^*}^2)$
on each face simultaneously. By \eqref{s3:weight-limits}, this gives
\eq{\label{s3:strict-concavity}
\limsup_{(t,\beta)\ra(0,\infty)}h_\beta''(t)
\leq -\frac1{4n}\sum_{i<j}\frac{w_{ij}^*}{\abs{A_{ij}^*}^2}\big(\abs{A_{ij}}^2-\abs{A_{ij}^*}^2\big)^2.
}

If $G\ne G^*$, then $\abs{A_{ij}}\ne\abs{A_{ij}^*}$ for some $i<j$, since the pairwise distances determine the Gram matrix of a centered family. By Lemma \ref{s1:param}, $w_{ij}^*>0$. Hence \eqref{s3:strict-concavity} gives $h_\beta''\le-c$ on $[0,\de]$ for some $c>0$, $0<\de<1$ and all sufficiently large $\beta$.
By concavity on $[0,1]$ and integration on $[0,\de]$,
\eq{
h_\beta(1)-h_\beta(0)
\leq\frac{h_\beta(\de)-h_\beta(0)}{\de}
\leq h_\beta'(0)-\frac{c\de}{2}.
}
Letting $\beta\ra\infty$ and using \eqref{s3:uniform} and \eqref{s3:slope-limit} at $t=0$, we obtain strict inequality in \eqref{s3:support-formula}.

If $G=G^*$, then \eqref{defn:A(t)} gives $A(t)=A^*$, so equality follows from \eqref{s3:trace}.
\end{proof}

\begin{remark}\label{s3:sharp-dilation}
\normalfont
The constant $1/(4n)$ in \eqref{s3:strict-concavity} is sharp. Indeed, take $A=\sqrt{2}\,A^*$. Then $G=2G^*$ and $A(t)=\sqrt{1+t}\,A^*$ by \eqref{defn:A(t)}.
Since $A''(t)=-A'(t)/(2(1+t))$ and $\mcB_\beta$ is nonnegative, \eqref{s3:second} and \eqref{s3:slope-limit} give
\eq{
h_\beta''(t)
\geq-\frac{h_\beta'(t)}{2(1+t)}
\ra -\frac{h(0)}4\quad\text{as }(t,\beta)\ra(0,\infty).
}
By \eqref{defn:L_ij} and \eqref{s3:trace},
$\sum_{i<j}w_{ij}^*\abs{A_{ij}^*}^2=nh(0)$.
Hence the right-hand side of \eqref{s3:strict-concavity} is also $-h(0)/4$. It follows that $h_\beta''(t)\ra-h(0)/4$ as $(t,\beta)\ra(0,\infty)$.
\end{remark}

We are now ready to prove Theorem \ref{s3:sharp}.

\begin{proof}[Proof of Theorem \ref{s3:sharp}]
We define $A_i=\frac n{n-1}\sum_jB_{ij}M_j$. Since $B$ is symmetric with $B\one=0$, we have $\sum_iA_i=0$, and by the transpose of \eqref{s1:B-inverse} ($B$ and $L$ are symmetric) and $\sum_kM_k=0$,
\eq{
(n-1)\sum_jL_{ij}A_j
=n\sum_k\Bigl(\de_{ik}-\frac1q\Bigr)M_k
=nM_i.
}
Hence $X:=\sum_i\big\langle A_i,M_i\big\rangle=\frac n{n-1}\sum_{i,j}B_{ij}\big\langle M_i,M_j\big\rangle$ satisfies $(n-1)\sum_{i,j}L_{ij}\big\langle A_i,A_j\big\rangle=nX$. By the definition of $\mathscr F_{\mfv}$ and Proposition \ref{s3:support},
\eq{
2nX
\leq2n\,\mathscr F_{\mfv}(A)
\leq I_{*,\mbS^n}(\mfv)+nX,
}
so $nX\le I_{*,\mbS^n}(\mfv)$, which is \eqref{s1:integral}.

Equality in \eqref{s1:integral} forces equality in both inequalities above. By Proposition~\ref{s3:support} and the definition of $\mathscr F_{\mfv}$, we obtain
\eq{
\big\langle A_i,A_j\big\rangle=\big\langle A_i^*,A_j^*\big\rangle
\quad\text{for all }i,j,\quad
\sum_i\big\langle A_i,M_i\big\rangle
=\mathscr F_{\mfv}(A).
}
The first identity gives $A_i=OA_i^*$ for some $O\in O(n+1)$ and all $i$. By the second, $\mcE$ attains the supremum in \eqref{s3:assignment} for $A$, so $O^{-1}(\mcE)$ attains it for $A^*$. By uniqueness in Lemma \ref{s3:maximizer}, $\mcE=O(\mcE_*)$ up to $\mcH^n$-negligible sets.

Conversely, if $\mcE=O(\mcE_*)$ up to $\mcH^n$-negligible sets, then $M_i=OM_i^*$. By \eqref{s3:standard-integral} and \eqref{s1:B-inverse}, $A_i=OA_i^*$. Hence \eqref{s3:trace} gives
\eq{
nX
=n\sum_i\<A_i^*,M_i^*\>
=n\mathscr F_{\mfv}(A^*)
=I_{*,\mbS^n}(\mfv),
}
which is equality in \eqref{s1:integral}.
\end{proof}

\section{The optimal perimeter ratio}\label{s5:section}

In this section we show that the ratio $I_M/I_{\ast,M}$ attains a positive minimum when $M=\mbR^n$ or $\mbS^n$. Since a minimizing sequence of normalized volume vectors may converge to the boundary of the simplex, we allow some chambers to have zero volume.

When evaluating $I_M$ and $I_{\ast,M}$, we omit the empty chambers and the corresponding zero entries of the volume
vector. In $\mbR^n$ the exterior chamber is always counted. If only one chamber remains, both profiles are zero. We consider their ratio only when at least two chambers have positive volume.

\begin{proposition}\label{prop:attainment}
Given $n\ge2$ and $2\le q\le n+2$, there exists $0<\lambda\le1$ such that every cluster $\mcF$ in $M=\mbS^n$ or $M=\mbR^n$ with volumes $\mathbf w$ and at least two and at most $q$ nonempty chambers satisfies
\eq{\label{s5:global-comparison}
P_M(\mcF)
\geq I_M(\mathbf w)
\geq\lambda I_{\ast,M}(\mathbf w).
}
Equality is attained by some such cluster in one of the two spaces.
\end{proposition}

\subsection{Normalizing the volumes}\label{sec:normalize-volumes}

In the spherical case, we label a chamber of maximal volume by $q$ and write the volume vector as $(\varepsilon\mathbf a,\abs{\mbS^n}-\varepsilon)$, where $\varepsilon>0$ and
\eq{\label{defn:mcA_q-1}
\mathbf a\in\mcA_{q-1}
\coloneqq\bigl\{(a_i)_{i<q}: a_i\geq0,\ \textstyle\sum_{i<q}a_i=1\bigr\}.
}
Chamber $q$ has maximal volume precisely when
$\varepsilon\max_{i<q}a_i\le\abs{\mbS^n}-\varepsilon$.

In the Euclidean case, the dilation $x\mapsto s^{1/n}x$ multiplies volumes by $s$ and perimeters by $s^{(n-1)/n}$, and maps standard clusters to standard clusters. Thus both profiles satisfy the same scaling law
\eq{\label{s5:euclidean-scaling}
\left(I_{\mbR^n}(s\mathbf a), I_{\ast,\mbR^n}(s\mathbf a)\right)
=s^{(n-1)/n}\left(I_{\mbR^n}(\mathbf a), I_{\ast,\mbR^n}(\mathbf a)\right),\quad s>0.
}
Taking $\mathbf a=\mfv/\sum_{i<q}v_i\in\mcA_{q-1}$, we obtain
\eq{
\frac{I_{\mbR^n}(\mfv)}{I_{\ast,\mbR^n}(\mfv)}
=\frac{I_{\mbR^n}(\mathbf a)}{I_{\ast,\mbR^n}(\mathbf a)}.
}

We represent the Euclidean case with normalized volumes $\mathbf a$ by $(0,\mathbf a)$. The two cases thus give the common parameter set
\eq{\label{defn:parameter-set}
\left\{(\varepsilon,\mathbf a)\in[0,\abs{\mbS^n}]\times\mcA_{q-1}:
\varepsilon\bigl(1+\max_{i<q}a_i\bigr)\le\abs{\mbS^n}\right\}.
}
Since $\mathbf a\mapsto\max_{i<q}a_i$ is continuous, this set is closed in $[0,\abs{\mbS^n}]\times\mcA_{q-1}$ and hence compact. On this set we define
\eq{\label{s5:ratio}
R(\varepsilon,\mathbf a)
\coloneqq
\begin{cases}
\displaystyle\frac{I_{\mbS^n}(\varepsilon\mathbf a,\abs{\mbS^n}-\varepsilon)}{I_{\ast,\mbS^n}(\varepsilon\mathbf a,\abs{\mbS^n}-\varepsilon)},
&\varepsilon>0,\\[6pt]
\displaystyle\frac{I_{\mbR^n}(\mathbf a)}{I_{\ast,\mbR^n}(\mathbf a)},
&\varepsilon=0.
\end{cases}
}

\subsection{The Euclidean limit of the standard profile}

For $\kappa>0$, let $I_{*,\kappa}(\mfv)$ denote the perimeter of the standard cluster on the sphere $\kappa^{-1/2}\mbS^n$ with chamber volumes $(\mfv,v_q)$, where
\eq{
\mfv
=(v_1,\ldots,v_{q-1}),\quad
v_q
=\kappa^{-n/2}\abs{\mbS^n}-\sum_{i=1}^{q-1}v_i.
}
Scaling the unit sphere gives
\eq{\label{eq:profile-scaling}
I_{*,\kappa}(\mfv)
=\kappa^{-(n-1)/2}I_{*,\mbS^n}\!\left(\kappa^{n/2}(\mfv,v_q)\right).
}

\begin{lemma}\label{s4:flat-limit}
Let $2\le q\le n+2$. The Euclidean standard profile $I_{*,\mbR^n}$ is continuous on $[0,\infty)^{q-1}$, and for every $L>0$,
\eq{
\lim_{\kappa\downarrow0}\;\sup_{\mfv\in[0,L]^{q-1}}\bigabs{I_{*,\kappa}(\mfv)-I_{*,\mbR^n}(\mfv)}
=0.
}
\end{lemma}
\begin{proof}
We fix $L>0$ and take $\kappa$ so small that $\kappa^{-n/2}\abs{\mbS^n}>2(q-1)L$. With such a choice, chamber $q$ occupies more than half the sphere for every $\mfv\in[0,L]^{q-1}$. For positive volumes, we rescale the standard cluster to $\mbS^n$.
If $b_{iq}\leq0$ for some $i<q$, then by Lemma \ref{lem:standard-geometry} the rescaled chamber $q$ is contained in
\eq{
\{x\in\mbS^n:f_q(x)<f_i(x)\}
=\{x\in\mbS^n:\<c_{iq},x\> >-b_{iq}\}
\subseteq\{x\in\mbS^n:\<c_{iq},x\> >0\},
}
where the last set is a hemisphere, contradicting $\kappa^{n/2}v_q>\tfrac12\abs{\mbS^n}$. Thus $b_{iq}>0$ for all $i<q$.

For $i<q$, set $p=-c_{iq}/\abs{c_{iq}}$. Since $\cos d_{\mbS^n}(p,x)=\<p,x\>$, the cap
$\{f_i<f_q\}=\{x\in\mbS^n:\<p,x\> >b_{iq}/\abs{c_{iq}}\}$ is a geodesic ball centered at $p$. By \eqref{eq:MN-Gram-identity} and the positivity of $b_{iq}$, its radius is
\eq{
\arccos\frac{b_{iq}}{\abs{c_{iq}}}
=\arccos\frac{b_{iq}}{\sqrt{1+b_{iq}^2}}
=\arctan\frac1{b_{iq}}.
}
Scaling back to $\kappa^{-1/2}\mbS^n$, we see that chamber $i$ lies in a geodesic ball of radius $\kappa^{-1/2}\arctan(1/b_{iq})\leq(\sqrt\kappa\,b_{iq})^{-1}$.
Comparing the volume of this ball with that of a Euclidean ball of the same radius and using \eqref{s1:standard-first} and \eqref{eq:profile-scaling}, we obtain
\eq{
0<\frac{\p I_{*,\kappa}}{\p v_i}
=(n-1)\sqrt\kappa\,b_{iq}
\leq(n-1)(\om_n/v_i)^{1/n}.
}
For $\mfv,\mathbf w\in(0,L]^{q-1}$, integration along the segment $\mfv(t)=(1-t)\mathbf w+t\mfv$, $0\le t\le1$, gives
\eq{\label{s4:modulus}
\abs{I_{*,\kappa}(\mfv)-I_{*,\kappa}(\mathbf w)}
&=\Abs{\int_0^1\sum_{i<q}\frac{\p I_{*,\kappa}}{\p v_i}(\mfv(t))(v_i-w_i)\,\rdt}\\
&\leq(n-1)\om_n^{1/n}\sum_{i<q}\abs{v_i-w_i}\int_0^1 v_i(t)^{-1/n}\,\rdt\\
&=(n-1)\om_n^{1/n}\sum_{i<q}\Abs{\int_{w_i}^{v_i}s^{-1/n}\,\rd s}\\
&=n\om_n^{1/n}\sum_{i<q}\abs{v_i^{(n-1)/n}-w_i^{(n-1)/n}}.
}
By continuity of the spherical standard profile on the closed simplex (cf. \cite[proof of Proposition~4.2]{MN23}), \eqref{s4:modulus} extends to all $\mfv,\mathbf w\in[0,L]^{q-1}$.

Fix $0\ne\mfv\in[0,L]^{q-1}$ and let $\mcE_*$ be the Euclidean standard cluster with volumes $\mfv$, and with possible empty chambers. Its inverse stereographic image on $\kappa^{-1/2}\mbS^n$ is standard.
In stereographic coordinates the metric is
$g_\kappa=(1+\kappa\abs{x}^2/4)^{-2}g_{\mbR^n}$. Hence, for each $i<q$,
\eq{
0
\leq(\mfv_\kappa)_i
\coloneqq\abs{\mcE_*(i)}_{g_\kappa}
=\int_{\mcE_*(i)}(1+\kappa\abs{x}^2/4)^{-n}\,\rd x
\leq v_i.
}
In particular, $\mfv_\kappa\in[0,L]^{q-1}$. By dominated convergence,
\eq{
\mfv_\kappa
\ra\mfv,\quad
I_{*,\kappa}(\mfv_\kappa)
=P_{g_\kappa}(\mcE_*)\ra I_{*,\mbR^n}(\mfv).
}
It follows from \eqref{s4:modulus} that
\eq{
\abs{I_{*,\kappa}(\mfv)-I_{*,\kappa}(\mfv_\kappa)}
\ra0,
}
and hence $I_{*,\kappa}(\mfv)\ra I_{*,\mbR^n}(\mfv)$. When $\mfv=0$, only chamber $q$ is nonempty, and hence $I_{*,\kappa}(0)=I_{*,\mbR^n}(0)=0$.

Passing to the limit in \eqref{s4:modulus} for fixed $\mfv,\mathbf w\in[0,L]^{q-1}$, we see that $I_{*,\mbR^n}$ satisfies the same estimate and is therefore continuous. For any $\kappa_j\downarrow0$ and $\mfv_j\ra\mfv$ in $[0,L]^{q-1}$,
we have
\eq{
I_{*,\kappa_j}(\mfv_j)
&\overset{\eqref{s4:modulus}}{=}I_{*,\kappa_j}(\mfv)+o(1)\\
&=I_{*,\mbR^n}(\mfv)+o(1)
=I_{*,\mbR^n}(\mfv_j)+o(1),
}
where the last two equalities follow from pointwise convergence and continuity, respectively. Since every sequence in $[0,L]^{q-1}$ has a convergent subsequence, the convergence is uniform on $[0,L]^{q-1}$.
\end{proof}

\subsection{Comparison near the Euclidean face}

\begin{lemma}\label{s5:vertex}
Uniformly for $\mathbf a\in\mcA_{q-1}$, the ratio in \eqref{s5:ratio} satisfies
\eq{
R(\varepsilon,\mathbf a)
\geq R(0,\mathbf a)-o(1)\text{ as }\varepsilon
\searrow0.
}
\end{lemma}
\begin{proof}
Let $\mcE$ be any competitor on $\mbS^n$ with volumes $(\varepsilon\mathbf a,\abs{\mbS^n}-\varepsilon)$. We identify each chamber with its set of points of density one in $\mbS^n$. Then $U=\bigcup_{i<q}\mcE(i)$ has volume $\varepsilon$. For any fixed $\de>0$, the coarea formula (cf. \cite[Theorem~18.8]{Maggi12}) gives
\eq{\label{s5:coordinate-cuts}
\frac1\de\int_0^\de\sum_{j\in\mbZ}\mcH^{n-1}(U\cap\{x_\alpha=t+j\de\})\,\rdt
=\frac1\de\int_U\abs{\na_{\mbS^n}x_\alpha}\,\rd V
\leq\frac{\varepsilon}{\de},\quad \forall 1\leq\alpha\leq n+1.
}

Now let $\mathscr G_\de=\{\,\de k+[0,\de)^{n+1}:k\in\mbZ^{n+1}\,\}$ be the standard cubic grid in $\mbR^{n+1}$. For $y\in[0,\de)^{n+1}$, the translated grid consists of the cubes $C+y$ with $C\in\mathscr G_\de$. Its faces lie on the hyperplanes $x_\alpha=y_\alpha+j\de$, where $1\le\alpha\le n+1$ and $j\in\mbZ$. Summing \eqref{s5:coordinate-cuts} over $\alpha$ and averaging over $y$, we obtain
\eq{\label{ineq:slicing}
\frac{1}{\de^{n+1}}\int_{[0,\de)^{n+1}}\mcH^{n-1}\!\big(U\cap\bigcup_{C\in\mathscr G_\de}\p(C+y)\big)\,\rd y
\leq\frac{(n+1)\varepsilon}{\de}.
}
Let $G_y=\mbS^n\cap\bigcup_{C\in\mathscr G_\de}\p(C+y)$. The complement of $\bigcup_i\mcE(i)$ in $\mbS^n$ has zero volume. Applying the coarea argument in \eqref{s5:coordinate-cuts} to this complement, we see that for almost every $y$, $\mcH^{n-1}$-almost every point of $G_y$
has density one in exactly one chamber.

By \eqref{ineq:slicing} we may therefore fix such a $y_*$ with
\eq{
\mcH^{n-1}(U\cap G_{y_*})
\leq\frac{(n+1)\varepsilon}{\de}.
}
For each cube $C\in\mathscr G_\de+y_*$, define the cluster $\mcE|_C$ by
\eq{
(\mcE|_C)(i)
=\mcE(i)\cap C \quad \text{if }i<q,\quad
(\mcE|_C)(q)
=\mcE(q)\cup(\mbS^n\setminus C).
}
The original interfaces meet $G_{y_*}$ in an $\mcH^{n-1}$-negligible set.
Thus by \cite[Theorem 16.3]{Maggi12},
\eq{
P_{\mbS^n}(\mcE|_C)
=\sum_{i<j}\mcH^{n-1}(\Si_{ij}\cap C)
+\mcH^{n-1}(U\cap\p C).
}
Since $\mcH^{n-1}$-almost every point of $G_{y_*}$ belongs to the boundaries of exactly two cubes, summing over $C$ yields
\eq{\label{s5:grid-perimeter}
\sum_C P_{\mbS^n}(\mcE|_C)-P_{\mbS^n}(\mcE)
=\sum_C\mcH^{n-1}(U\cap\p C)
=2\mcH^{n-1}(U\cap G_{y_*})
\leq\frac{2(n+1)\varepsilon}{\de}.
}

For $x,x'\in C\cap\mbS^n$, it is easy to see that
\eq{
d_{\mbS^n}(x,x')
=2\arcsin\left(\abs{x-x'}/2\right)
\leq\tfrac\pi2 \abs{x-x'}
\leq\tfrac\pi2\sqrt{n+1}\de.
}
For $\de$ sufficiently small and any cube $C$ meeting $\mbS^n$, we fix $p\in C\cap\mbS^n$ and identify $T_p\mbS^n$ isometrically with $\mbR^n$. In geodesic polar coordinates about $p$, set $\Phi_p(\exp_p(t\om))=r(t)\om$, where $r(0)=0$ and, for $t>0$, we choose $r(t)>0$ so that the spherical ball of radius $t$ and
the Euclidean ball of radius $r(t)$ have the same volume, i.e.,
\eq{\label{defn:r(t)}
\frac{r(t)^n}{n}
=\int_0^t\sin^{n-1}s\,\rd s.
}
Differentiating for $t>0$, we obtain $r(t)^{n-1}r'(t)=\sin^{n-1}t$, so the volume Jacobian of $\Phi_p$ is one. Moreover, since
$g_{\mbS^n}=\rdt^2+\sin^2 t\,g_{\mbS^{n-1}}$ and $\Phi_p^*g_{\mbR^n}=r'(t)^2\,\rdt^2+r(t)^2\,g_{\mbS^{n-1}}$, we see that
\eq{
\abs{\rd\Phi_p(\p_t)}
=r'(t),\quad
\abs{\rd\Phi_p(v)}
=\frac{r(t)}{\sin t}\,\abs{v}\quad\text{for }v\perp\p_t.
}

Substituting $\sin^{n-1}s=s^{n-1}+O(s^{n+1})$ into \eqref{defn:r(t)}, we get
\eq{
r(t)^n
=n\int_0^t \bigl(s^{n-1}+O(s^{n+1})\bigr)\,\rd s
=t^n+O(t^{n+2}),
}
which implies $r(t)/t=1+O(t^2)$.
Dividing by $\sin t/t=1+O(t^2)$ then yields $r(t)/\sin t=1+O(t^2)$, which in turn shows that $r'(t)=(\sin t/r(t))^{n-1}=1+O(t^2)$. Hence we deduce
\eq{\label{s5:radial-distortion}
r'(t)\left(\frac{r(t)}{\sin t}\right)^{n-1}
=1,\quad
r'(t)
=1+O(\de^2),\quad
\frac{r(t)}{\sin t}
=1+O(\de^2),\quad 0<t\leq C_n\de,
}
where $C_n$ denotes a constant depending only on $n$ and may change from line to line.

For each cube $C$ meeting $\mbS^n$, let $\Phi_C$ denote the radial map constructed above. Since there are finitely many such cubes and their images are bounded, we may choose translations $\tau_C$ so that the sets $\tau_C(\Phi_C(C\cap\mbS^n))$ are at positive distance from one another. We can now define the Euclidean cluster $\mcF$ by letting
\eq{
\mcF(i)
\coloneqq\bigcup_C\tau_C\bigl(\Phi_C(\mcE(i)\cap C)\bigr)\quad\forall i<q,\quad
\mcF(q)
\coloneqq\mbR^n\setminus\bigcup_{i<q}\mcF(i).
}
By \eqref{s5:radial-distortion} and \eqref{s5:grid-perimeter}, we find
\eq{\label{s5:cut-bound}
\abs{\mcF(i)}
&=\sum_C \abs{\mcE(i)\cap C}=\varepsilon a_i,\quad \forall 1\leq i<q,\\
P_{\mbR^n}(\mcF)
&\leq(1+C_n\de^2)\sum_C P_{\mbS^n}(\mcE|_C)
\leq(1+C_n\de^2)\left(P_{\mbS^n}(\mcE)+C_n\varepsilon/\de\right).
}
Since $P_{\mbR^n}(\mcF)\ge I_{\mbR^n}(\varepsilon\mathbf a)$, we may thus use \eqref{s5:euclidean-scaling} in \eqref{s5:cut-bound} and take the infimum among all competitors to obtain that
\eq{\label{s5:rescaled-competitor-bound}
\frac{I_{\mbS^n}(\varepsilon\mathbf a,\abs{\mbS^n}-\varepsilon)}{\varepsilon^{(n-1)/n}}
\geq\frac{I_{\mbR^n}(\mathbf a)}{1+C_n\de^2}-C_n\frac{\varepsilon^{1/n}}{\de}.
}

For $\kappa=\varepsilon^{2/n}$, by \eqref{eq:profile-scaling} and Lemma \ref{s4:flat-limit}, we have uniformly in $\mathbf a$ that
\eq{\label{s5:model-vertex}
\frac{I_{\ast,\mbS^n}(\varepsilon\mathbf a,\abs{\mbS^n}-\varepsilon)}{\varepsilon^{(n-1)/n}}
=I_{\ast,\varepsilon^{2/n}}(\mathbf a)
=I_{\ast,\mbR^n}(\mathbf a)+o(1).
}

For any Euclidean cluster $\mcE$ with finite volumes $\mathbf a$, by the Euclidean isoperimetric inequality, we get
\eq{
P_{\mbR^n}(\mcE)\ge P_{\mbR^n}\!\big(\bigcup_{i<q}\mcE(i)\big)
\geq n\om_n^{1/n}\!\big(\sum_{i<q}a_i\big)^{(n-1)/n}
=n\om_n^{1/n}.
}
Taking infimum (among competitors with volumes $\mathbf a$) and using the standard cluster as a competitor, we obtain
\eq{\label{s5:unit-volume-bound}
0
<n\om_n^{1/n}
\leq I_{\mbR^n}(\mathbf a)
\leq I_{\ast,\mbR^n}(\mathbf a).
}
Take $\de=\varepsilon^{1/(2n)}$, so $\varepsilon^{1/n}/\de=\de$. By \eqref{s5:unit-volume-bound} the error in \eqref{s5:model-vertex} is also $o(1)$ relative to $I_{\ast,\mbR^n}(\mathbf a)$, uniformly in $\mathbf a$. Dividing \eqref{s5:rescaled-competitor-bound} by \eqref{s5:model-vertex} gives
\eq{
R(\varepsilon,\mathbf a)
\geq\frac1{1+o(1)}
\left(\frac{R(0,\mathbf a)}{1+C_n\de^2}-\frac{C_n\de}{I_{\ast,\mbR^n}(\mathbf a)}\right)
\geq R(0,\mathbf a)-o(1),
}
where the last estimate is uniform by \eqref{s5:unit-volume-bound} and $R(0,\mathbf a)\le1$.
This completes the proof.
\end{proof}

\subsection{Attainment of the minimum}
\begin{proof}[Proof of Proposition~\ref{prop:attainment}]

We first show that the ratio in \eqref{s5:ratio} attains its minimum. For spherical volume vectors $\mathbf w_j\ra\mathbf w$ in the closed simplex, as in \cite[proof of Proposition~4.2]{MN23} we have
\eq{
\liminf_j I_{\mbS^n}(\mathbf w_j)
\geq I_{\mbS^n}(\mathbf w),\quad
\lim_j I_{\ast,\mbS^n}(\mathbf w_j)
=I_{\ast,\mbS^n}(\mathbf w).
}
For $\varepsilon>0$, at least two chambers have positive volume, so $I_{\ast,\mbS^n}(\mathbf w)>0$. Hence $R$ is lower semicontinuous where $\varepsilon>0$.

When $\varepsilon=0$ in \eqref{s5:ratio}, we consider any sequence $\mathbf a^{(j)}\ra\mathbf a$ and set $J=\{i<q:a_i>0\}$. Merging all chambers with indices outside $J$ into the exterior does not increase perimeter. Since $(a_i^{(j)})_{i\in J}\ra(a_i)_{i\in J}\in(0,\infty)^{\abs{J}}$, by interior continuity (c.f. \cite[Theorem 5]{ResendeDeOliveira23}),
\eq{
\liminf_j I_{\mbR^n}(\mathbf a^{(j)})
\geq\lim_j I_{\mbR^n}((a_i^{(j)})_{i\in J})
=I_{\mbR^n}((a_i)_{i\in J})
=I_{\mbR^n}(\mathbf a),
}
where the last equality follows by omitting chambers that are empty. By Lemma \ref{s4:flat-limit} and \eqref{s5:unit-volume-bound}, the denominator $I_{\ast,\mbR^n}(\mathbf a^{(j)})$ in \eqref{s5:ratio} converges to $I_{\ast,\mbR^n}(\mathbf a)>0$. Hence
\eq{\label{s5:euclidean-ratio-liminf}
\liminf_jR(0,\mathbf a^{(j)})
=\frac{\liminf_jI_{\mbR^n}(\mathbf a^{(j)})}{I_{\ast,\mbR^n}(\mathbf a)}
\geq\frac{I_{\mbR^n}(\mathbf a)}{I_{\ast,\mbR^n}(\mathbf a)}
=R(0,\mathbf a).
}
For $(\varepsilon_j,\mathbf a^{(j)})\ra(0,\mathbf a)$, Lemma \ref{s5:vertex} and \eqref{s5:euclidean-ratio-liminf} now give
\eq{
\liminf_j R(\varepsilon_j,\mathbf a^{(j)})
\geq\liminf_j R(0,\mathbf a^{(j)})
\geq R(0,\mathbf a).
}
Thus $R$ is positive and lower semicontinuous on the compact parameter set \eqref{defn:parameter-set}. In particular,
\eq{
\lambda
\coloneqq\min_{(\varepsilon,\mathbf a)}R(\varepsilon,\mathbf a)
>0.
}
Since $I_M\le I_{\ast,M}$, we also have $\lambda\le1$. We can now take a parameter $(\bar\varepsilon,\bar{\mathbf a})$ at which $R=\lambda$ is attained, and let $M=\mbS^n$ if $\bar\varepsilon>0$, $=\mbR^n$ if $\bar\varepsilon=0$, and also let $\mfv$ be the corresponding volume vector. We omit any empty chambers. By \cite[Theorem 2.3(i),(ii)]{MN25}, there exists a perimeter minimizer $\mcE$ with volumes $\mfv$, such that
\eq{\label{eq:mmmzer-E-final-proof}
P_M(\mcE)
=I_M(\mfv)
=\lambda I_{\ast,M}(\mfv).
}

By the normalization in Section \ref{sec:normalize-volumes}, every ratio
$I_M(\mathbf w)/I_{\ast,M}(\mathbf w)$ in the proposition is a value of $R$, after adding empty chambers if necessary. Thus it is at least $\lambda$, which proves \eqref{s5:global-comparison} with equality for the cluster in \eqref{eq:mmmzer-E-final-proof}.
\end{proof}

\section{Perimeter comparison and rigidity}\label{s4:section}

\subsection{Conformal variations}

We now apply Theorem~\ref{s3:sharp} to conformal variations of a cluster.
The resulting comparison principle will determine the constant in Proposition \ref{prop:attainment} and the equality cases.
For $\theta=(a,z)\in\mbR^n\times\mbR^n$ and $\rho=\abs{z}$, we write
\eq{\label{s5:conformal-metric}
Q_\theta(x)
=1+\big\langle a,x\big\rangle+\tfrac14(\abs{a}^2+\rho^2)\abs{x}^2,\quad
g_\theta
=Q_\theta^{-2}g_{\mbR^n}\quad\text{where }Q_\theta
>0.
}
At $\theta=0$ we have $g_\theta=g_{\mbR^n}$. For $\rho>0$, we consider a chart of $\mbS^n$ as follows:
\eq{\label{s4:spherical-chart}
\iota_\theta(x)
=\left(\frac{\rho(x+\tfrac12\abs{x}^2a)}{Q_\theta},\frac{\rho^2\abs{x}^2}{2Q_\theta}-1\right)\in\mbS^n,\quad
\iota_\theta^*g_{\mbS^n}
=\rho^2g_\theta.
}
Let $N=(0,1)$ be the {\em north pole} of $\mbS^n$ and $\pi_{-N}$ the stereographic projection from $-N$. By \eqref{s4:spherical-chart}, $\iota_\theta(0)=-N$ and $\iota_\theta(x)=\pi_{-N}^{-1}((a+2x/\abs{x}^2)/\rho)$ for $x\ne0$. Thus $\iota_\theta$ maps $\mbR^n$ diffeomorphically onto $\mbS^n$ with the single point $\pi_{-N}^{-1}(a/\rho)$ removed.

For a spherical cluster we use the parameter $\theta_+=(0,e_1)$, where $\abs{e_1}=1$. Substituting $a=0$ and $\rho=1$ into \eqref{s5:conformal-metric} and \eqref{s4:spherical-chart}, we obtain
\eq{\label{s5:round-base-metric}
Q_\theta
=1+\frac{\abs{x}^2}{4},\quad
g_\theta
=\left(1+\frac{\abs{x}^2}{4}\right)^{-2}g_{\mbR^n}
=\iota_{\theta_+}^{*}g_{\mbS^n}.
}
Thus $\iota_{\theta_+}(x)=\pi_N^{-1}(x/2)$ is a stereographic chart of $\mbS^n\setminus\{N\}$.

For a {\em spherical cluster} (namely, a cluster on $\mbS^n$), we represent its chambers in $\mbR^n$ using the fixed chart $\iota_{\theta_+}$. For a {\em Euclidean cluster} (namely, a cluster on $\mbR^n$), we use its original coordinates. In either case, we write
\eq{
\rd P
=\tfrac12\sum_i\,\rd\abs{D\chi_{\mcE(i)}}
}
for the locally finite Euclidean perimeter measure of the chambers in these coordinates. By \eqref{s5:conformal-metric} we have ${\rm det}(g_\theta)=Q^{-2n}_\theta$, so the perimeter and the first $q-1$ chamber volumes in $g_\theta$ satisfy
\eq{\label{s5:metric-integrals}
P_\theta
=\int Q_\theta^{1-n}\,\rd P,\quad
v_i(\theta)
=\int_{\mcE(i)}Q_\theta^{-n}\,\rd x,\quad
\mfv(\theta)
=(v_i(\theta))_{i<q}.
}
For $\rho>0$, let $\widehat{\mcE}_\theta$ be the image of $\mcE$ under $\iota_\theta$, with the omitted point $p$ assigned to chamber $q$.
We note that this point contributes neither volume nor first moment, and the perimeter on $\mbS^n$ agrees with that on the punctured sphere. Indeed, by \eqref{s4:spherical-chart} and \eqref{s5:metric-integrals}, the perimeter on the punctured sphere is $\rho^{n-1}P_\theta$. Let $\mcE_r$ be obtained from $\widehat{\mcE}_\theta$ by assigning the
geodesic ball $B_r$ centered at $p$ to chamber $q$. As in the proof of Lemma \ref{s5:vertex}, for almost every sufficiently small $r>0$ we have
\eq{
P_{\mbS^n}(\mcE_r)
\leq\rho^{n-1}P_\theta+\mcH^{n-1}(\p B_r)
=\rho^{n-1}P_\theta+O(r^{n-1}).
}
Since $\mcE_r\ra\widehat{\mcE}_\theta$ in $L^1$ as $r\searrow0$ and $n\ge2$, by lower semicontinuity of perimeter we have
\eq{
\rho^{n-1}P_\theta
=P_{\mbS^n\setminus\{p\}}(\widehat{\mcE}_\theta)
\leq P_{\mbS^n}(\widehat{\mcE}_\theta)
\leq\liminf_{r\searrow0}P_{\mbS^n}(\mcE_r)
\leq\rho^{n-1}P_\theta.
}

Setting $p_\theta(x)=(\rho/Q_\theta)^n$, we obtain from \eqref{s4:spherical-chart} the chamber volumes and first moments
\eq{\label{s5:spherical-chamber-integrals}
\widehat v_i
=\int_{\widehat\mcE(i)}\,\rd V_{\mbS^n}
=\int_{\mcE(i)}p_\theta(x)\,\rd x,\quad
\widehat M_i
=\int_{\mcE(i)}\iota_\theta(x)p_\theta(x)\,\rd x,
\quad \forall 1\leq i\leq q.
}
With the profile $I_{\ast,\kappa}$ defined before Lemma~\ref{s4:flat-limit}, we have the scaling relations
\eq{\label{s4:round-scaling}
P_{\mbS^n}(\widehat{\mcE}_\theta)
=\int_{\mbR^n}(\frac\rho{Q_\theta})^{n-1}\,\rd P
=\rho^{n-1}P_\theta,\quad
I_{\ast,\rho^2}(\mfv(\theta))
=\rho^{1-n}I_{\ast,\mbS^n}(\widehat{\mfv}).
}

\subsection{The Laplacian of the deficit}\label{sec:laplacian}

\begin{proposition}\label{s4:density-id}
Let $\De_\theta$ denote the Euclidean Laplacian in $\mbR^{2n}$. For a cluster there holds
\eq{\label{s4:P-harmonic}
\De_\theta P_\theta
=0
}
near $\theta_+$ in the spherical case and near $0$ in the Euclidean case if the finite-volume chambers are bounded. For $\rho>0$ and positive chamber volumes,
\eq{\label{s5:scaled-profile-laplacian}
\De_\theta\!\left[\rho^{1-n}I_{\ast,\mbS^n}(\widehat{\mfv})\right]
=\rho^{-n-1}\!\big[(n-1)I_{\ast,\mbS^n}(\widehat{\mfv})-n^2\sum_{i,j}B_{ij}(\widehat{\mfv})\big\langle \widehat M_i,\widehat M_j\big].
}
\end{proposition}
\begin{proof}
By differentiating \eqref{s5:conformal-metric} in $\theta$, we obtain
\eq{\label{s5:Q-derivatives}
\abs{\na_\theta Q_\theta}^2
=\abs{x}^2Q_\theta,\quad
\De_\theta Q_\theta
=n\abs{x}^2.
}
For $p>0$ and $Q_\theta>0$, by the chain rule we compute
\eq{\label{s4:harmonic}
\De_\theta Q_\theta^{-p}
=pQ_\theta^{-p-2}\left((p+1)\abs{\na_\theta Q_\theta}^2-Q_\theta\De_\theta Q_\theta\right)
=p(p+1-n)\abs{x}^2Q_\theta^{-p-1}.
}
In the Euclidean case, by assumption there exists a sufficiently large ball $B_R\subset\mbR^n$ containing the finite-volume chambers up to null sets and the support of $\rd P$, and for any $x\in B_R$ we have
\eq{
Q_\theta(x)
\geq1+\big\langle a,x\big\rangle
\geq1-\abs{a}R.
}
Since $Q_\theta=1$ at $\theta=0$, there must exist some $\eta>0$ such that
\eq{\label{s5:compact-support-bound}
\inf_{x\in\overline{B_R}, \abs{\theta}<\eta}Q_\theta
>0.
}
In the fixed spherical chart $\iota_{\theta_+}$, the coordinate $u=2x/\abs{x}^2$ near $N$ sends $N$ to $0$. By \eqref{s5:conformal-metric}, we see that
\eq{\label{s5:inverted-factor}
\frac{Q_\theta}{1+\abs{x}^2/4}
=\frac{\abs{a+u}^2+\rho^2}{1+\abs{u}^2}
\ra\abs{a}^2+\rho^2\text{ as }u
\ra0.
}
The expression extends smoothly across $u=0$ and is positive for $\rho>0$. Hence on compact subsets of $\{\rho>0\}$, in particular near $\theta_+$,
\eq{\label{s5:perimeter-density-bound}
\abs{D_\theta^k Q_\theta^{-s}}
\leq C(1+\abs{x}^2/4)^{-s},
\quad s\in\{n-1,n\},\quad 0\leq k\leq2.
}
Now, evaluating the perimeter $P_\theta$ in \eqref{s5:metric-integrals} at the round metric \eqref{s5:round-base-metric}, we see that
\eq{\label{s5:round-perimeter-integral}
\int_{\mbR^n}(1+\abs{x}^2/4)^{1-n}\,\rd P
=P_{\mbS^n}(\mcE)
<\infty.
}

In view of \eqref{s5:perimeter-density-bound} and \eqref{s5:round-perimeter-integral} (on the sphere), and \eqref{s5:compact-support-bound} (on the compact Euclidean support), we may differentiate the perimeter integral. Thus by \eqref{s4:harmonic} (with $p=n-1$),
\eq{
\De_\theta P_\theta
=\int_{\mbR^n}\De_\theta Q_\theta^{1-n} \,\rd P
=0,
}
which proves \eqref{s4:P-harmonic}.

To proceed, when $\rho>0$, we have by direct computation that $\De_\theta\rho=(n-1)/\rho$ and $\big\langle \na_\theta\rho,\na_\theta Q_\theta\big\rangle=\rho\abs{x}^2/2$. By \eqref{s4:harmonic} (with $p=n$), we can further write
\eq{
2\big\langle \na_\theta\rho,\na_\theta Q_\theta^{-n}\big\rangle
=-n\rho\abs{x}^2Q_\theta^{-n-1}
=-\rho\De_\theta Q_\theta^{-n}.
}
Since $\rho^{1-n}p_\theta=\rho Q_\theta^{-n}$, we compute using product rule that
\eq{\label{s5:density-cancellation}
\De_\theta(\rho^{1-n}p_\theta)
=Q_\theta^{-n}\De_\theta\rho
=(n-1)\rho^{-1}Q_\theta^{-n}
=p_\theta\De_\theta\rho^{1-n}.
}

For $s=n$, \eqref{s5:perimeter-density-bound} and the smoothness of $\rho^n$
on $\{\rho>0\}$ bound the first two derivatives of $p_\theta$ locally in
$\theta$ by $C(1+\abs{x}^2)^{-n}\in L^1(\mbR^n)$. Thus we may differentiate
$\widehat v_i$ in \eqref{s5:spherical-chamber-integrals} twice under the
integral. Integrating \eqref{s5:density-cancellation} over each chamber gives
\eq{\label{s4:cancel}
\rho^{1-n}\De_\theta\widehat v_i+2\big\langle \na_\theta\rho^{1-n},\na_\theta\widehat v_i\big\rangle
=\De_\theta(\rho^{1-n}\widehat v_i)-\widehat v_i\De_\theta\rho^{1-n}
=0.
}

Now we differentiate $p_\theta$ then use \eqref{s4:spherical-chart} to obtain that $D_{(a,\rho)}p_\theta=-\frac n\rho p_\theta\iota_\theta$.
Thus by \eqref{s5:spherical-chamber-integrals},
\eq{
D_{(a,\rho)}\widehat v_i
=\int_{\mcE(i)}D_{(a,\rho)}p_\theta \,\rd x
=-\frac n\rho\int_{\mcE(i)}\iota_\theta p_\theta\,\rd x
=-\frac n\rho\widehat M_i.
}
Since $\na_z\widehat v_i=(z/\rho)\p_\rho\widehat v_i$, we compute directly
\eq{\label{s4:gradient-product}
\big\langle \na_\theta\widehat v_i,\na_\theta\widehat v_j\big\rangle
=\big\langle D_{(a,\rho)}\widehat v_i,D_{(a,\rho)}\widehat v_j\big\rangle
=\frac{n^2}{\rho^2}\big\langle \widehat M_i,\widehat M_j\big\rangle.
}
By the chain rule,
\eq{
\De_\theta\!\left[\rho^{1-n}I_{\ast,\mbS^n}(\widehat{\mfv})\right]
=I_{\ast,\mbS^n}\De_\theta\rho^{1-n}+\rho^{1-n}\sum_{i,j}(\na_{\mfv}^2 I_{\ast,\mbS^n})_{ij}\big\langle \na_\theta\widehat v_i,\na_\theta\widehat v_j\big\rangle,
}
where we have used the fact that
\eq{
\sum_i (\na_{\mfv}I_{\ast,\mbS^n})_i
\left(\rho^{1-n}\De_\theta\widehat v_i+2\big\langle \na_\theta\rho^{1-n},\na_\theta\widehat v_i\big\rangle\right)
\overset{\eqref{s4:cancel}}{=}0.
}
Finally, substituting into above that $\De_\theta\rho^{1-n}=(n-1)\rho^{-n-1}$, \eqref{s4:gradient-product}, and $\na_{\mfv}^2 I_{\ast,\mbS^n}=-B$ (recalling Lemma \ref{s1:param}), we obtain as desired \eqref{s5:scaled-profile-laplacian}.
This completes the proof.
\end{proof}

For $\lambda>0$, we compare the perimeter in $g_\theta$ with the standard perimeter at the same volumes by considering
\eq{\label{s4:comparison}
F(\theta)
=P_\theta-\lambda I_{\ast,\rho^2}(\mfv(\theta)),
}
where $I_{\ast,0}=I_{\ast,\mbR^n}$. We work near $\theta_+$ in the spherical case and near $0$ in the Euclidean case. In the Euclidean case, boundedness of the finite-volume chambers and \eqref{s5:compact-support-bound} give continuity of $P_\theta$ and $\mfv(\theta)$ near $0$ by \eqref{s5:metric-integrals}.
For $\theta=(a,z)\ra\theta_0=(a_0,0)$ in this neighborhood, the volume vectors stay in a fixed bounded set. The uniform limit and continuity in Lemma \ref{s4:flat-limit} imply
\eq{
I_{\ast,\abs{z}^2}(\mfv(\theta))
\ra I_{\ast,\mbR^n}(\mfv(\theta_0)).
}
For $z\ne0$, continuity follows from \eqref{s4:round-scaling} and continuity
of the spherical profile. Consequently,
\eq{\label{s5:flat-continuity}
F\in C^0(B_\eta^{2n}(0))\quad
\text{for some }\eta>0.
}

For $\rho>0$, by \eqref{s4:round-scaling} and \eqref{s4:comparison}, we see that
\eq{\label{s5:scaled-comparison}
\rho^{n-1}F(\theta)
=P_{\mbS^n}(\widehat{\mcE}_\theta)-\lambda I_{\ast,\mbS^n}(\widehat{\mfv}).
}
Now by \eqref{s4:round-scaling}, \eqref{s4:P-harmonic}, and \eqref{s5:scaled-profile-laplacian}, we deduce
\eq{\label{s4:comparison-laplacian}
\De_\theta F
&=\De_\theta P_\theta-\lambda\De_\theta\!\left[\rho^{1-n}I_{\ast,\mbS^n}(\widehat{\mfv})\right]\\
&=-\lambda\rho^{-n-1}\big[(n-1)I_{\ast,\mbS^n}(\widehat{\mfv})-n^2\sum_{i,j}B_{ij}(\widehat{\mfv})\big\langle \widehat M_i,\widehat M_j\big\rangle\big]
\leq0,
}
where the inequality follows from \eqref{s1:integral} of Theorem \ref{s3:sharp} (applying to the partition $\widehat{\mcE}_\theta$ of $\mbS^n$).

\subsection{Contact at positive curvature}\label{sec:contact}

\begin{proposition}\label{s4:contact}
Let $\lambda>0$, $2\leq q\leq n+2$, and let $\mcE$ be a $q$-cluster with admissible volumes in $\mbS^n$ or $\mbR^n$. Let $\theta_0=\theta_+$ in the spherical case. In the Euclidean case, assume that the finite-volume chambers of $\mcE$ are bounded and $\theta_0=0$.

If $F$ in \eqref{s4:comparison} is nonnegative in a neighborhood $U$ of $\theta_0$ and $F(\theta_0)=0$, then $\lambda=1$ and the cluster is standard up to isometries and null sets.
\end{proposition}
\begin{proof}
In the spherical case $F(\theta_+)=0$ and $\rho=1$. In the Euclidean case we first find a point in $U$ where $F=0$ and $\rho>0$.
Choose $r_0>0$ sufficiently small that
$\overline{B_{r_0}^{2n}(0)}\subset U\cap B_\eta^{2n}(0)$, with $\eta$ as in \eqref{s5:flat-continuity}. Let $h\in C^0(\overline{B_{r_0}^{2n}(0)})$ be harmonic in $B_{r_0}^{2n}(0)$ with $h=F$ on $\p B_{r_0}^{2n}(0)$.

Fix $\ep>0$. Since $\rho=\abs{z}$, we have
$\De_\theta\log(2r_0/\rho)=-(n-2)/\rho^2$ for $\rho>0$. By \eqref{s4:comparison-laplacian} and the harmonicity of $h$,
\eq{
\De_\theta\left(F-h+\ep\log(2r_0/\rho)\right)
=\De_\theta F-\ep\frac{n-2}{\rho^2}
\leq0\quad\text{in }B_{r_0}^{2n}(0)\cap\{\rho>0\}.
}
For all sufficiently small $\de>0$, on the two portions of the boundary of $B_{r_0}^{2n}(0)\cap\{\rho>\de\}$ we have
\eq{
h-F
&=0\leq\ep\log(2r_0/\rho)&&\quad\text{on }\p B_{r_0}^{2n}(0)\cap\{\rho\ge\de\},\\
h-F
&\leq\norm{h-F}_{L^\infty(B_{r_0}^{2n}(0))}\leq\ep\log(2r_0/\de)
&&\quad\text{on }\overline{B_{r_0}^{2n}(0)}\cap\{\rho=\de\}.
}
The maximum principle therefore gives
\eq{
F-h+\ep\log(2r_0/\rho)
\geq0\quad\text{in }B_{r_0}^{2n}(0)\cap\{\rho>\de\}.
}
Letting $\de\searrow0$ and then $\ep\searrow0$ at each fixed point of
$B_{r_0}^{2n}(0)\cap\{\rho>0\}$, we obtain $F\geq h$ there. By \eqref{s5:flat-continuity}, this inequality extends to all of $B_{r_0}^{2n}(0)$. The mean-value formula for $h$ gives
\eq{
0
=F(0)\geq h(0)
=\frac1{\abs{\p B_{r_0}^{2n}(0)}}\int_{\p B_{r_0}^{2n}(0)}F\,\rd S
\geq0.
}
Since $F$ is continuous and nonnegative on $\p B_{r_0}^{2n}(0)$, it vanishes there. In particular, $(0,r_0e_1)\in\p B_{r_0}^{2n}(0)\subset U$ satisfies $F(0,r_0e_1)=0$ and $\rho=r_0>0$.

Let $\theta=\theta_+$ in the spherical case and $\theta=(0,r_0e_1)$ in the Euclidean case. In either case $\rho>0$ and $F$ has a local minimum at $\theta$. Thus $0\le\De_\theta F(\theta)\le0$ by \eqref{s4:comparison-laplacian}. Since $\lambda\rho^{-n-1}>0$, the bracket in \eqref{s4:comparison-laplacian} must vanish, which is exactly the equality case in \eqref{s1:integral} for the partition $\widehat{\mcE}_\theta$.
Thus by Theorem \ref{s3:sharp} we conclude that cluster $\widehat{\mcE}_\theta$ must be standard. By \eqref{s5:scaled-comparison}, we have
\eq{
0
=\rho^{n-1}F(\theta)
=(1-\lambda)I_{\ast,\mbS^n}(\widehat{\mfv}),
}
which implies $\lambda=1$, since $I_{\ast,\mbS^n}(\widehat{\mfv})>0$. In the spherical case, by our choice of the chart in \eqref{s5:round-base-metric}, $\widehat{\mcE}_{\theta_+}$ and the original cluster agree on $\mbS^n\setminus\{N\}$.

In the Euclidean case, the chart formula \eqref{s4:spherical-chart} gives
\eq{\label{s5:dilated-chart}
\iota_{(0,r_0e_1)}(x)
=\iota_{\theta_+}(r_0x).
}
Up to null sets, $\widehat{\mcE}_{(0,r_0e_1)}=T(\mcC)$ and the finite chambers of $\mcE$ lie in a ball $B_R(0)\subset\mbR^n$. The image of
$\overline{B_R(0)}$ under $\iota_{(0,r_0e_1)}$ is compact and avoids $N$. Thus some neighborhood of $N$ meets each open set $T(\mcC(i))$, $i<q$, in a null set. These intersections must be empty, so
\eq{\label{s5:pole-exclusion}
N
\notin\overline{T(\mcC(i))},\quad \forall 1
\leq i<q.
}

To locate $N$, we let $y=T^{-1}(N)$ and let $i$ be any index minimizing $\big\langle a_j,y\big\rangle$ over $j$. By the Gram relations in Definition \ref{def:standard-cluster}, we observe that $\big\langle a_i-a_j,y-ta_i\big\rangle=\big\langle a_i-a_j,y\big\rangle-t/2<0$ for $j\ne i$ and $t>0$, and hence $(y-ta_i)/\abs{y-ta_i}\in\mcC(i)$ for small $t>0$ and $y\in\overline{\mcC(i)}$.
By \eqref{s5:pole-exclusion}, $i=q$ is the only minimizing index. Hence $y\in\mcC(q)$ and $N\in T(\mcC(q))$. Now since $\iota_{\theta_+}(x)=\pi_N^{-1}(x/2)$, by \eqref{s5:dilated-chart} we find
\eq{
\mcE(i)
=\tfrac2{r_0}\,\pi_N\left(T(\mcC(i))\setminus\{N\}\right)
}
up to $\mcH^n$-negligible sets. Since the dilation $y\mapsto\tfrac2{r_0}y$ equals $\pi_N\circ S\circ\pi_N^{-1}$ for a M\"obius transformation $S$ of $\mbS^n$ with $S(N)=N$, we therefore deduce that $\mcE(i)=\pi_N\left(ST(\mcC(i))\setminus\{N\}\right)$ with $N\in ST(\mcC(q))$. Hence $\mcE$ is standard by Definition \ref{def:standard-cluster}. The proof is thus completed.
\end{proof}

We are now ready to prove the main result.
\begin{proof}[Proof of Theorem~\ref{s1:main}]
Let $\lambda$ be as in Proposition~\ref{prop:attainment} and let $\mcE$ be any cluster attaining equality in
\eqref{s5:global-comparison}. As in Section \ref{s5:section}, we omit any empty
chambers and the corresponding zero entries of the volume vector. Thus $\mfv=\mfv(\mcE)$ is admissible and \eqref{eq:mmmzer-E-final-proof} holds.
In $\mbR^n$ the finite-volume chambers of this minimizer are bounded up to $\mcH^n$-negligible sets by \cite[Theorem 2.3(ii)]{MN25}. Set $\theta_0=\theta_+$ in the
spherical case and $\theta_0=0$ in the Euclidean case. For $\rho=\abs{z}>0$, by applying \eqref{s5:global-comparison} to the spherical cluster $\widehat{\mcE}_\theta$ and using \eqref{s5:scaled-comparison}, we obtain
\eq{
\rho^{n-1}F(\theta)
=P_{\mbS^n}(\widehat{\mcE}_\theta)-\lambda I_{\ast,\mbS^n}(\widehat{\mfv})
\geq0.
}
Since $\rho=1$ at $\theta_+$, we thus deduce that $F\geq0$ near $\theta_+$. In the Euclidean case, the finite chambers of the minimizer are bounded, so by continuity (recalling \eqref{s5:flat-continuity}) $F\geq0$ extends to $z=0$ near the origin.
Hence in both cases of $M$, \eqref{s4:comparison} yields
\eq{\label{s5:base-contact}
F
\geq0 \text{ near }\theta_0,\quad
F(\theta_0)
\overset{\eqref{eq:mmmzer-E-final-proof}}{=}P_M(\mcE)-\lambda I_{\ast,M}(\mfv)
=0.
}
By Proposition~\ref{s4:contact}, $\lambda=1$ and $\mcE$ is standard up to isometries and null sets.
Taking \eqref{s5:global-comparison} into account, we have thus proved the desired \eqref{s1:perimeter-comparison} on both $\mbS^n$ and $\mbR^n$. Since $\mcE$ was an arbitrary equality case of \eqref{s5:global-comparison}, this also proves uniqueness. Conversely, standard clusters attain equality
by definition.
\end{proof}

\begin{remark}
\normalfont
For $q=2$, one can use \eqref{s4:comparison-laplacian} with $\lambda=1$ to give a direct proof of the classical Euclidean isoperimetric inequality. For a generalization to complete noncompact manifolds with nonnegative Ricci curvature and Euclidean volume growth, see \cite[Theorem 1.3]{LWWXZ26}.
\end{remark}

\bibliographystyle{amsalpha}
\bibliography{BibTemplate}

@article {Almgren76,
    AUTHOR = {Almgren, Jr., F. J.},
     TITLE = {Existence and regularity almost everywhere of solutions to
              elliptic variational problems with constraints},
   JOURNAL = {Mem. Amer. Math. Soc.},
  FJOURNAL = {Memoirs of the American Mathematical Society},
    VOLUME = {4},
      YEAR = {1976},
    NUMBER = {165},
     PAGES = {viii+199},
      ISSN = {0065-9266,1947-6221},
   MRCLASS = {49F22 (58E15)},
  MRNUMBER = {420406},
MRREVIEWER = {Jean\ E.\ Taylor},
       DOI = {10.1090/memo/0165},
       URL = {https://doi.org/10.1090/memo/0165},
}

@article {Amilibia01,
    AUTHOR = {Amilibia, A. Montesinos},
     TITLE = {Existence and uniqueness of standard bubble clusters of given
              volumes in {$\mathbb R^N$}},
   JOURNAL = {Asian J. Math.},
  FJOURNAL = {Asian Journal of Mathematics},
    VOLUME = {5},
      YEAR = {2001},
    NUMBER = {1},
     PAGES = {25--31},
      ISSN = {1093-6106,1945-0036},
   MRCLASS = {53A10 (49Q10)},
  MRNUMBER = {1868162},
MRREVIEWER = {J.\ E.\ Brothers},
       DOI = {10.4310/AJM.2001.v5.n1.a3},
       URL = {https://doi.org/10.4310/AJM.2001.v5.n1.a3},
}

@article {Brendle24,
    AUTHOR = {Brendle, Simon},
     TITLE = {Scalar curvature rigidity of convex polytopes},
   JOURNAL = {Invent. Math.},
  FJOURNAL = {Inventiones Mathematicae},
    VOLUME = {235},
      YEAR = {2024},
    NUMBER = {2},
     PAGES = {669--708},
      ISSN = {0020-9910,1432-1297},
   MRCLASS = {53C24 (52B11 53C27)},
  MRNUMBER = {4689374},
MRREVIEWER = {Vasyl\ Gorkavyy},
       DOI = {10.1007/s00222-023-01229-x},
       URL = {https://doi.org/10.1007/s00222-023-01229-x},
}

@article {CF02,
    AUTHOR = {Cotton, Andrew and Freeman, David},
     TITLE = {The double bubble problem in spherical space and hyperbolic
              space},
   JOURNAL = {Int. J. Math. Math. Sci.},
  FJOURNAL = {International Journal of Mathematics and Mathematical
              Sciences},
    VOLUME = {32},
      YEAR = {2002},
    NUMBER = {11},
     PAGES = {641--699},
      ISSN = {0161-1712,1687-0425},
   MRCLASS = {53A10 (49Q05 49Q10)},
  MRNUMBER = {1949693},
MRREVIEWER = {Fei-Tsen\ Liang},
       DOI = {10.1155/S0161171202207188},
       URL = {https://doi.org/10.1155/S0161171202207188},
}

@article {CHHLLMS07,
    AUTHOR = {Corneli, Joseph and Hoffman, Neil and Holt, Paul and Lee,
              George and Leger, Nicholas and Moseley, Stephen and
              Schoenfeld, Eric},
     TITLE = {Double bubbles in {${\bf S}^3$} and {${\bf H}^3$}},
   JOURNAL = {J. Geom. Anal.},
  FJOURNAL = {The Journal of Geometric Analysis},
    VOLUME = {17},
      YEAR = {2007},
    NUMBER = {2},
     PAGES = {189--212},
      ISSN = {1050-6926,1559-002X},
   MRCLASS = {53A10 (49Q10)},
  MRNUMBER = {2320161},
MRREVIEWER = {Fei-Tsen\ Liang},
       DOI = {10.1007/BF02930720},
       URL = {https://doi.org/10.1007/BF02930720},
}

@article {FABHZ93,
    AUTHOR = {Foisy, Joel and Alfaro, Manuel and Brock, Jeffrey and Hodges,
              Nickelous and Zimba, Jason},
     TITLE = {The standard double soap bubble in {${\bf R}^2$} uniquely
              minimizes perimeter},
   JOURNAL = {Pacific J. Math.},
  FJOURNAL = {Pacific Journal of Mathematics},
    VOLUME = {159},
      YEAR = {1993},
    NUMBER = {1},
     PAGES = {47--59},
      ISSN = {0030-8730,1945-5844},
   MRCLASS = {53A10 (49Q05)},
  MRNUMBER = {1211384},
MRREVIEWER = {Gregory\ D.\ Crow},
       URL = {http://projecteuclid.org/euclid.pjm/1102634378},
}

@article {HMRR02,
    AUTHOR = {Hutchings, Michael and Morgan, Frank and Ritor\'e, Manuel and
              Ros, Antonio},
     TITLE = {Proof of the double bubble conjecture},
   JOURNAL = {Ann. of Math. (2)},
  FJOURNAL = {Annals of Mathematics. Second Series},
    VOLUME = {155},
      YEAR = {2002},
    NUMBER = {2},
     PAGES = {459--489},
      ISSN = {0003-486X,1939-8980},
   MRCLASS = {53A10},
  MRNUMBER = {1906593},
MRREVIEWER = {Joel\ Hass},
       DOI = {10.2307/3062123},
       URL = {https://doi.org/10.2307/3062123},
}

@article {HS00,
    AUTHOR = {Hass, Joel and Schlafly, Roger},
     TITLE = {Double bubbles minimize},
   JOURNAL = {Ann. of Math. (2)},
  FJOURNAL = {Annals of Mathematics. Second Series},
    VOLUME = {151},
      YEAR = {2000},
    NUMBER = {2},
     PAGES = {459--515},
      ISSN = {0003-486X,1939-8980},
   MRCLASS = {53A10},
  MRNUMBER = {1765704},
MRREVIEWER = {Rabah\ Souam},
       DOI = {10.2307/121042},
       URL = {https://doi.org/10.2307/121042},
}

@article {Hutchings97,
    AUTHOR = {Hutchings, Michael},
     TITLE = {The structure of area-minimizing double bubbles},
   JOURNAL = {J. Geom. Anal.},
  FJOURNAL = {The Journal of Geometric Analysis},
    VOLUME = {7},
      YEAR = {1997},
    NUMBER = {2},
     PAGES = {285--304},
      ISSN = {1050-6926,1559-002X},
   MRCLASS = {53A10 (49Q05)},
  MRNUMBER = {1646776},
MRREVIEWER = {Rabah\ Souam},
       DOI = {10.1007/BF02921724},
       URL = {https://doi.org/10.1007/BF02921724},
}

@article {Lawlor19,
    AUTHOR = {Lawlor, Gary R.},
     TITLE = {Perimeter-minimizing triple bubbles in the plane and the
              2-sphere},
   JOURNAL = {Anal. Geom. Metr. Spaces},
  FJOURNAL = {Analysis and Geometry in Metric Spaces},
    VOLUME = {7},
      YEAR = {2019},
    NUMBER = {1},
     PAGES = {45--61},
      ISSN = {2299-3274},
   MRCLASS = {49Q10 (49J10)},
  MRNUMBER = {3977469},
MRREVIEWER = {Peter\ McGrath},
       DOI = {10.1515/agms-2019-0004},
       URL = {https://doi.org/10.1515/agms-2019-0004},
}

@misc{LWWXZ26,
  AUTHOR = {Lu, Chenghang and Wang, Gaoming and Wang, Guofang and Xia, Chao and Zhang, Xuwen},
  TITLE = {L{\'e}vy--{G}romov isoperimetric inequalities for clusters},
  YEAR = {2026},
  NOTE = {{arXiv:2612.38858}},
}

@book {Maggi12,
    AUTHOR = {Maggi, Francesco},
     TITLE = {Sets of finite perimeter and geometric variational problems},
    SERIES = {Cambridge Studies in Advanced Mathematics},
    VOLUME = {135},
      NOTE = {An introduction to geometric measure theory},
 PUBLISHER = {Cambridge University Press, Cambridge},
      YEAR = {2012},
     PAGES = {xx+454},
      ISBN = {978-1-107-02103-7},
   MRCLASS = {49-01 (26B20 28-02 49-02 49Q05 49Q20)},
  MRNUMBER = {2976521},
MRREVIEWER = {Giovanni\ Alberti},
       DOI = {10.1017/CBO9781139108133},
       URL = {https://doi.org/10.1017/CBO9781139108133},
}

@article {Masters97,
    AUTHOR = {Masters, Joseph D.},
     TITLE = {The perimeter-minimizing enclosure of two areas in {$S^2$}},
   JOURNAL = {Real Anal. Exchange},
  FJOURNAL = {Real Analysis Exchange},
    VOLUME = {22},
      YEAR = {1996/97},
    NUMBER = {2},
     PAGES = {645--654},
      ISSN = {0147-1937,1930-1219},
   MRCLASS = {52A40 (49Q15 53A10)},
  MRNUMBER = {1460978},
MRREVIEWER = {J.\ E.\ Brothers},
}

@incollection {Milman26,
    AUTHOR = {Milman, Emanuel},
     TITLE = {Multi-bubble isoperimetric problems},
 BOOKTITLE = {Proceedings of the {International Congress of Mathematicians}
              2026},
    VOLUME = {4},
 PUBLISHER = {Society for Industrial and Applied Mathematics},
   ADDRESS = {Philadelphia, PA},
      YEAR = {2026},
     PAGES = {678--697},
       DOI = {10.1137/25M1804224},
       URL = {https://doi.org/10.1137/25M1804224},
      NOTE = {\href{https://doi.org/10.1137/25M1804224}{doi:10.1137/25M1804224}},
}

@article {MN22,
    AUTHOR = {Milman, Emanuel and Neeman, Joe},
     TITLE = {The {G}aussian double-bubble and multi-bubble conjectures},
   JOURNAL = {Ann. of Math. (2)},
  FJOURNAL = {Annals of Mathematics. Second Series},
    VOLUME = {195},
      YEAR = {2022},
    NUMBER = {1},
     PAGES = {89--206},
      ISSN = {0003-486X,1939-8980},
   MRCLASS = {49Q05 (49Q20 53A10)},
  MRNUMBER = {4358414},
MRREVIEWER = {S\l awomir\ Kolasi\'nski},
       DOI = {10.4007/annals.2022.195.1.2},
       URL = {https://doi.org/10.4007/annals.2022.195.1.2},
}

@misc{MN23,
  AUTHOR = {Milman, Emanuel and Neeman, Joe},
  TITLE = {{P}lateau bubbles and the quintuple bubble theorem on {$\mbS^n$}},
  YEAR = {2023},
  NOTE = {{arXiv:2307.08164}},
}

@article {MN25,
    AUTHOR = {Milman, Emanuel and Neeman, Joe},
     TITLE = {The structure of isoperimetric bubbles on {$\mathbb R^n$} and
              {$\mathbb S ^n$}},
   JOURNAL = {Acta Math.},
  FJOURNAL = {Acta Mathematica},
    VOLUME = {234},
      YEAR = {2025},
    NUMBER = {1},
     PAGES = {71--188},
      ISSN = {0001-5962,1871-2509},
   MRCLASS = {53A10 (49Q05 49Q20 53A31)},
  MRNUMBER = {4877375},
MRREVIEWER = {Annalisa\ Cesaroni},
       DOI = {10.4310/acta.2025.v234.n1.a2},
       URL = {https://doi.org/10.4310/acta.2025.v234.n1.a2},
}

@misc{MX25,
  AUTHOR = {Milman, Emanuel and Xu, Botong},
  TITLE = {Standard bubbles (and other {M\"obius}-flat partitions) on model spaces are stable},
  YEAR = {2025},
  NOTE = {{arXiv:2504.11185}},
}

@article {PT18,
    AUTHOR = {Paolini, Emanuele and Tamagnini, Andrea},
     TITLE = {Minimal clusters of four planar regions with the same area},
   JOURNAL = {ESAIM Control Optim. Calc. Var.},
  FJOURNAL = {ESAIM. Control, Optimisation and Calculus of Variations},
    VOLUME = {24},
      YEAR = {2018},
    NUMBER = {3},
     PAGES = {1303--1331},
      ISSN = {1292-8119,1262-3377},
   MRCLASS = {53A10 (49Q05 58E12)},
  MRNUMBER = {3877203},
MRREVIEWER = {Peter\ McGrath},
       DOI = {10.1051/cocv/2017066},
       URL = {https://doi.org/10.1051/cocv/2017066},
}

@article {PT20,
    AUTHOR = {Paolini, E. and Tortorelli, V. M.},
     TITLE = {The quadruple planar bubble enclosing equal areas is
              symmetric},
   JOURNAL = {Calc. Var. Partial Differential Equations},
  FJOURNAL = {Calculus of Variations and Partial Differential Equations},
    VOLUME = {59},
      YEAR = {2020},
    NUMBER = {1},
     PAGES = {Paper No. 20, 9},
      ISSN = {0944-2669,1432-0835},
   MRCLASS = {49Q20 (53A10)},
  MRNUMBER = {4048329},
MRREVIEWER = {Andrew\ Bucki},
       DOI = {10.1007/s00526-019-1687-9},
       URL = {https://doi.org/10.1007/s00526-019-1687-9},
}

@article {QX15,
    AUTHOR = {Qiu, Guohuan and Xia, Chao},
     TITLE = {A generalization of {R}eilly's formula and its applications to
              a new {H}eintze-{K}archer type inequality},
   JOURNAL = {Int. Math. Res. Not. IMRN},
  FJOURNAL = {International Mathematics Research Notices. IMRN},
      YEAR = {2015},
    NUMBER = {17},
     PAGES = {7608--7619},
      ISSN = {1073-7928,1687-0247},
   MRCLASS = {53C20 (53C42)},
  MRNUMBER = {3403995},
MRREVIEWER = {Yijun\ He},
       DOI = {10.1093/imrn/rnu184},
       URL = {https://doi.org/10.1093/imrn/rnu184},
}

@article {Reichardt08,
    AUTHOR = {Reichardt, Ben W.},
     TITLE = {Proof of the double bubble conjecture in {$\mathbf R^n$}},
   JOURNAL = {J. Geom. Anal.},
  FJOURNAL = {Journal of Geometric Analysis},
    VOLUME = {18},
      YEAR = {2008},
    NUMBER = {1},
     PAGES = {172--191},
      ISSN = {1050-6926,1559-002X},
   MRCLASS = {53A10 (49Q10)},
  MRNUMBER = {2365672},
MRREVIEWER = {Fei-Tsen\ Liang},
       DOI = {10.1007/s12220-007-9002-y},
       URL = {https://doi.org/10.1007/s12220-007-9002-y},
}

@article {Reilly77,
    AUTHOR = {Reilly, Robert C.},
     TITLE = {Applications of the {H}essian operator in a {R}iemannian
              manifold},
   JOURNAL = {Indiana Univ. Math. J.},
  FJOURNAL = {Indiana University Mathematics Journal},
    VOLUME = {26},
      YEAR = {1977},
    NUMBER = {3},
     PAGES = {459--472},
      ISSN = {0022-2518,1943-5258},
   MRCLASS = {53C40},
  MRNUMBER = {474149},
MRREVIEWER = {N.\ J.\ Hicks},
       DOI = {10.1512/iumj.1977.26.26036},
       URL = {https://doi.org/10.1512/iumj.1977.26.26036},
}

@article {ResendeDeOliveira23,
    AUTHOR = {Resende de Oliveira, Reinaldo},
     TITLE = {On clusters and the multi-isoperimetric profile in
              {R}iemannian manifolds with bounded geometry},
   JOURNAL = {J. Dyn. Control Syst.},
  FJOURNAL = {Journal of Dynamical and Control Systems},
    VOLUME = {29},
      YEAR = {2023},
    NUMBER = {2},
     PAGES = {419--441},
      ISSN = {1079-2724,1573-8698},
   MRCLASS = {49Q05 (28A75 49Q15 49Q20 53A10 58E12)},
  MRNUMBER = {4588150},
MRREVIEWER = {Giandomenico\ Orlandi},
       DOI = {10.1007/s10883-022-09592-3},
       URL = {https://doi.org/10.1007/s10883-022-09592-3},
}

@article {RHLS03,
    AUTHOR = {Reichardt, Ben W. and Heilmann, Cory and Lai, Yuan Y. and
              Spielman, Anita},
     TITLE = {Proof of the double bubble conjecture in {${\bf R}^4$} and
              certain higher dimensional cases},
   JOURNAL = {Pacific J. Math.},
  FJOURNAL = {Pacific Journal of Mathematics},
    VOLUME = {208},
      YEAR = {2003},
    NUMBER = {2},
     PAGES = {347--366},
      ISSN = {0030-8730,1945-5844},
   MRCLASS = {53A10 (53A07)},
  MRNUMBER = {1971669},
MRREVIEWER = {Marc\ Michel\ Soret},
       DOI = {10.2140/pjm.2003.208.347},
       URL = {https://doi.org/10.2140/pjm.2003.208.347},
}

@article {SM96,
    AUTHOR = {Sullivan, John M. and Morgan, Frank},
     TITLE = {Open problems in soap bubble geometry},
   JOURNAL = {Internat. J. Math.},
  FJOURNAL = {International Journal of Mathematics},
    VOLUME = {7},
      YEAR = {1996},
    NUMBER = {6},
     PAGES = {833--842},
      ISSN = {0129-167X,1793-6519},
   MRCLASS = {53A10 (53-02)},
  MRNUMBER = {1417788},
MRREVIEWER = {Ricardo\ Sa Earp},
       DOI = {10.1142/S0129167X9600044X},
       URL = {https://doi.org/10.1142/S0129167X9600044X},
}

@article {Taylor76,
    AUTHOR = {Taylor, Jean E.},
     TITLE = {The structure of singularities in soap-bubble-like and
              soap-film-like minimal surfaces},
   JOURNAL = {Ann. of Math. (2)},
  FJOURNAL = {Annals of Mathematics. Second Series},
    VOLUME = {103},
      YEAR = {1976},
    NUMBER = {3},
     PAGES = {489--539},
      ISSN = {0003-486X},
   MRCLASS = {49F22 (58A99)},
  MRNUMBER = {428181},
MRREVIEWER = {Klaus\ Steffen},
       DOI = {10.2307/1970949},
       URL = {https://doi.org/10.2307/1970949},
}

@misc{Wang26a,
  AUTHOR = {Wang, Zihao},
  TITLE = {Noncritical multi-bubbles and hyperbolic double bubbles},
  YEAR = {2026},
  NOTE = {{arXiv:2611.00252}},
}

@misc{Wang26b,
  AUTHOR = {Wang, Zihao},
  TITLE = {{S}ullivan's multi-bubble isoperimetric conjecture and its spherical analogue},
  YEAR = {2026},
  NOTE = {{arXiv:2612.10723}},
}

@article {Wichiramala04,
    AUTHOR = {Wichiramala, Wacharin},
     TITLE = {Proof of the planar triple bubble conjecture},
   JOURNAL = {J. Reine Angew. Math.},
  FJOURNAL = {Journal f\"ur die Reine und Angewandte Mathematik. [Crelle's
              Journal]},
    VOLUME = {567},
      YEAR = {2004},
     PAGES = {1--49},
      ISSN = {0075-4102,1435-5345},
   MRCLASS = {53A10},
  MRNUMBER = {2038304},
MRREVIEWER = {Joel\ Hass},
       DOI = {10.1515/crll.2004.011},
       URL = {https://doi.org/10.1515/crll.2004.011},
}

@article {WX19,
    AUTHOR = {Wang, Guofang and Xia, Chao},
     TITLE = {Uniqueness of stable capillary hypersurfaces in a ball},
   JOURNAL = {Math. Ann.},
  FJOURNAL = {Mathematische Annalen},
    VOLUME = {374},
      YEAR = {2019},
    NUMBER = {3-4},
     PAGES = {1845--1882},
      ISSN = {0025-5831,1432-1807},
   MRCLASS = {53C42},
  MRNUMBER = {3985125},
MRREVIEWER = {Fei-Tsen\ Liang},
       DOI = {10.1007/s00208-019-01845-0},
       URL = {https://doi.org/10.1007/s00208-019-01845-0},
}

@misc{Xu26,
  AUTHOR = {Xu, Zhe-Feng},
  TITLE = {The critical case of the spherical and {E}uclidean multi-bubble inequalities},
  YEAR = {2026},
  NOTE = {{arXiv:2612.13811}},
}

@article {XX24,
    AUTHOR = {Xia, Chao and Xiong, Changwei},
     TITLE = {Escobar's conjecture on a sharp lower bound for the first
              nonzero {S}teklov eigenvalue},
   JOURNAL = {Peking Math. J.},
  FJOURNAL = {Peking Mathematical Journal},
    VOLUME = {7},
      YEAR = {2024},
    NUMBER = {2},
     PAGES = {759--778},
      ISSN = {2096-6075,2524-7182},
   MRCLASS = {35P15 (35J05 35P20 35R01 35S05 47A75)},
  MRNUMBER = {4792989},
MRREVIEWER = {Leo\ Morin},
       DOI = {10.1007/s42543-023-00068-2},
       URL = {https://doi.org/10.1007/s42543-023-00068-2},
}
\end{document}